\documentclass[final,3p,times,number,nopreprintline]{elsarticle}
\usepackage{amsmath,amsthm,mathtools}
\ifdefined\pdfglyphtounicode\pdfglyphtounicode{colonequal}{003A 003D}\fi
\usepackage{microtype}
\usepackage{etoolbox,needspace}

\usepackage[hidelinks]{hyperref}
\hypersetup{pdftitle={Index, nullity and period forms for harmonic maps of finite uniton number into compact symmetric spaces},pdfauthor={Qing Chen, Shuping Huang, Xiaowei Xu},pdfkeywords={harmonic map, finite uniton number, Morse index, period form, symmetric space, Gauss map}}
\DeclareSymbolFont{amsblackboard}{U}{msb}{m}{n}
\DeclareSymbolFontAlphabet{\mathbb}{amsblackboard}
\newcommand{\R}{\mathbb R}
\newcommand{\C}{\mathbb C}
\newcommand{\HP}{\mathbb{HP}}
\newcommand{\CP}{\mathbb{CP}}
\newcommand{\RP}{\mathbb{RP}}
\newcommand{\Ind}{\operatorname{Ind}}
\newcommand{\Nul}{\operatorname{Nul}}
\newcommand{\sign}{\operatorname{sign}}
\newcommand{\Ric}{\operatorname{Ric}}
\newcommand{\Area}{\operatorname{Area}}
\newcommand{\rank}{\operatorname{rank}}
\newcommand{\tr}{\operatorname{tr}}
\newcommand{\F}{\mathcal F}
\newcommand{\HH}{\mathcal H}
\DeclareMathOperator{\Per}{Per}
\newcommand{\X}{\mathcal X}
\newcommand{\Ad}{\operatorname{Ad}}
\newcommand{\im}{\operatorname{im}}
\newcommand{\bp}{\bar\partial}

\newtheorem{theorem}{Theorem}[section]
\newtheorem{corollary}[theorem]{Corollary}
\newtheorem{lemma}[theorem]{Lemma}
\newtheorem{proposition}[theorem]{Proposition}
\theoremstyle{definition}
\newtheorem{definition}[theorem]{Definition}

\newtheorem{example}[theorem]{Example}
\newtheorem{remark}[theorem]{Remark}
\numberwithin{equation}{section}
\allowdisplaybreaks[1]
\makeatletter
\patchcmd{\MaketitleBox}{\elsaddress\par\vskip36pt}
  {\elsaddress\par\vskip24pt}{}{}
\makeatother

\newcommand{\paperdisplays}{%
  \setlength{\abovedisplayskip}{9pt plus 1pt minus 3pt}%
  \setlength{\belowdisplayskip}{9pt plus 1pt minus 3pt}%
  \setlength{\abovedisplayshortskip}{9pt plus 1pt minus 3pt}%
  \setlength{\belowdisplayshortskip}{9pt plus 1pt minus 3pt}%
}
\begin{document}
\begin{frontmatter}
\title{Index, nullity and period forms for harmonic maps\texorpdfstring{\\}{ }of finite uniton number into compact symmetric spaces}
\author[igp,hnl]{Qing Chen}
\ead{qchen@ustc.edu.cn}
\author[sms]{Shuping Huang}
\ead{hsp@mail.ustc.edu.cn}
\author[sms]{Xiaowei Xu\corref{cor}}
\ead{xwxu09@ustc.edu.cn}
\address[igp]{School of Mathematical Sciences and Institute of Geometry and Physics, University of Science and Technology of China, 96~Jinzhai~Road, Hefei, 230026, Anhui Province, China}
\address[hnl]{Hefei National Laboratory, Hefei 230088, China}
\address[sms]{School of Mathematical Sciences, University of Science and Technology of China, Hefei, Anhui 230026, China}
\cortext[cor]{Corresponding author.}
\begin{abstract}
\fontsize{10}{13}\selectfont
\paperdisplays
Let $f:(\Sigma,h)\to M$ be a harmonic map of finite uniton number from a closed Riemann surface into a symmetric space of compact type. Using the method of moving frames, we prove that
\[
 \Ind_E(f)+\tfrac12\Nul_E(f)
 =\frac1{4\pi}\int_\Sigma\tr_h(f^*\Ric_M)\,dA_h
 +\frac{\dim M}{4}\chi(\Sigma)+\tfrac12\sigma_f,
\]
where $\sigma_f$ is a geometric invariant of $f$ which vanishes when $\Sigma=S^2$. As applications, we resolve several questions concerning harmonic maps into spheres and complete minimal surfaces in $\R^3$.
\end{abstract}
\end{frontmatter}
\fontsize{10}{13}\selectfont
\paperdisplays
\setlength{\footskip}{23pt}
\flushbottom
\clubpenalty=10000 \widowpenalty=10000 \displaywidowpenalty=10000
\emergencystretch=1.5em

\section{Introduction}\label{sec:intro}

Minimal two-spheres of constant Gauss curvature $K$ have been studied in several symmetric spaces. \mbox{Calabi}~\cite{calabi} classified the linearly full examples in round spheres. Bando and Ohnita~\cite{bo} and Bolton~et~al.~\cite{bjrw} obtained the corresponding classification in complex projective spaces. Homogeneous minimal two-spheres were classified in the complex Grassmannian $G(2,n)$ by Peng and Xu~\cite{px}, in the complex quadric $Q_n$ by Peng, Wang and Xu~\cite{pwx}, and in the quaternionic projective space $\HP^n$ by Fei, Peng and Xu~\cite{fpx}. \mbox{See Xu~\cite{xu} for a survey.}

Ball and Madnick~\cite{bm} and Cui and Huang~\cite{cui} computed the Morse index and normal nullity of the constant-curvature examples in spheres and complex projective spaces, respectively. Chen, Huang and Yi studied the same problem for linearly full homogeneous minimal two-spheres in $Q_n$~\cite{chy} and the five proper homogeneous families in $\HP^n$~\cite{chyhp}.

Our starting point was a pattern in these calculations. In each of the four Einstein targets, the area $4\pi/K$ determines the Morse index plus half the normal nullity of the unbranched examples. Does the area still determine this sum for unbranched minimal two-spheres of variable Gauss curvature in a fixed Einstein symmetric space of compact type?

We first obtained an identity for the index $\Ind_E$ and nullity $\Nul_E$ of the Dirichlet energy. For every harmonic map $f:(S^2,h)\to M$ into a symmetric space of compact type,
\begin{equation}\label{eq:energy}
 \Ind_E(f)+\tfrac12\Nul_E(f)
 =\frac{\dim M}{2}+\frac1{4\pi}\int_{S^2}\tr_h(f^*\Ric_M)\,dA_h .
\end{equation}
This answers the question affirmatively. For an unbranched conformal minimal two-sphere $f$ in $M$ with $\Ric_M=\lambda g_M$, the area index and normal nullity satisfy (Corollary~\ref{cor:area})
\[
 \Ind_A(f)+\tfrac12\Nul_A(f)=\frac{\dim M-6}{2}+\frac{\lambda\Area(f)}{2\pi}.
\]

Formula \eqref{eq:energy} does not extend to all compact homogeneous Einstein manifolds. For a totally geodesic two-sphere in the full flag manifold $\mathrm{SU}(3)/T^2$, the two sides are $5$ and $11/2$, respectively (Proposition~\ref{prop:flag-fiber}).

We then asked how \eqref{eq:energy} changes when the domain has positive genus. In Example~\ref{ex:scale} we construct a family of harmonic maps $f$ from a fixed torus into $S^3(1)$. All maps in this family have the same energy and the same four ramification points, yet the sum $\Ind_E(f)+\tfrac12\Nul_E(f)$ varies.

For a harmonic map $f:\Sigma\to M$ of finite uniton number (Definition~\ref{def:uniton}), we use a moving frame to construct a \emph{period space} $\Lambda_f$ in the first de Rham cohomology of $\Sigma$ with coefficients in a Hermitian vector space. Restricting the Hermitian intersection form to $\Lambda_f$ gives the \emph{period form}. A related period form was studied by Ejiri and Shoda~\cite{es18,es24} for minimal surfaces in flat tori.

\begin{theorem}\label{thm:identity}
Let $f:(\Sigma,h)\to(M,g_M)$ be a harmonic map of finite uniton number from a closed connected Riemann surface into a symmetric space of compact type. Then
\begin{equation}\label{eq:main-identity}
 \Ind_E(f)+\tfrac12\Nul_E(f)
 =\frac1{4\pi}\int_\Sigma\tr_h(f^*\Ric_M)\,dA_h
 +\frac{\dim M}{4}\chi(\Sigma)+\tfrac12\sigma_f ,
\end{equation}
where $\sigma_f$ is the signature of the period form in Definition~\ref{def:period}.
\end{theorem}

Every harmonic two-sphere in $M$ has finite uniton number (Lemma~\ref{frame:sphere}), and its period space vanishes. Thus \eqref{eq:main-identity} recovers \eqref{eq:energy}. For the torus family above, the variation comes entirely from $\sigma_f$.

Every real Jacobi field along $f$ admits a conjugate on the universal cover (Proposition~\ref{prop:conjugate}). The real codimension of those admitting a single-valued conjugate on $\Sigma$ equals the complex nullity of the period form (Lemma~\ref{period:dw}). The form itself can be recovered from conjugate Jacobi fields (Proposition~\ref{prop:intrinsic-period}).

We next apply \eqref{eq:main-identity} to the spectrum of a linearly full branched minimal immersion $x:\Sigma\to S^{2m}(1)$. For the Friedrichs Laplacian of the induced metric, the \emph{spectral index} $i_x$ counts the eigenvalues below $2$ with multiplicity, and the \emph{spectral nullity} $n_x$ is the multiplicity of $2$.

Let $\iota:S^{2m}(1)\hookrightarrow S^{2m+1}(1)$ be the equatorial inclusion. The spectral index and nullity of $x$ are precisely the additional energy index and nullity arising from the normal direction of this inclusion. If $\iota\circ x$ has finite uniton number, then so does $x$. Applying \eqref{eq:main-identity} to both maps gives
\begin{equation}\label{eq:equator-period}
 i_x+\tfrac12n_x=\frac{\Area(x)}{2\pi}+\frac{\chi(\Sigma)}4
 +\tfrac12(\sigma_{\iota\circ x}-\sigma_x).
\end{equation}
The difference $\sigma_{\iota\circ x}-\sigma_x$ is the signature of the period form on the normal summand (Proposition~\ref{prop:normal-estimate}).

\Needspace*{4\baselineskip}
On $S^2$, formula~\eqref{eq:equator-period} answers Ejiri's question on the spectral index~\cite{ejiri}.

\begin{theorem}\label{thm:ejiri}
Let $x:S^2\to S^{2m}(1)$ be a linearly full branched minimal immersion of area $4\pi d$. Then
\begin{equation}\label{eq:ejiri-answer}
 i_x+\tfrac12n_x=2d+\tfrac12 .
\end{equation}
\end{theorem}

Lifting harmonic maps from $\RP^2$ to $S^2$ gives another application of \eqref{eq:energy}. For linearly full maps, the resulting restriction on the harmonic degree, obtained using antipodal symmetry, confirms the completeness of Li's list of areas~\cite{li-rp} and answers Karpukhin's parity question~\cite{kar}.

\begin{theorem}\label{thm:rp-two}
Let $f$ be a linearly full harmonic map from $\RP^2$ into $\RP^{2m}$ or $S^{2m}(1)$,
where $m\ge2$ and the target has sectional curvature $1$. Let $d\coloneqq E(f)/(2\pi)$ be the harmonic degree of $f$. Then
\begin{equation}\label{eq:rp-energy}
 \Ind_E(f)+\tfrac12\Nul_E(f)=\tfrac m2+(2m-1)d,\qquad
 d=\frac{m(m+1)}2+2p,\quad p\in\mathbb Z_{\ge0}.
\end{equation}
For a sphere target, $m$ is necessarily even. For each allowed target, every degree in \eqref{eq:rp-energy} is realized by a linearly full minimal immersion.
\end{theorem}

We now return to \eqref{eq:equator-period} for meromorphic maps $x:\Sigma\to S^2(1)$ of degree $d>0$ on a closed Riemann surface of genus $g$. In this case $\iota\circ x$ always has finite uniton number (Lemma~\ref{lem:equator-blocks}). The weighted sum in \eqref{eq:equator-period} need not determine $i_x$ and $n_x$ separately. \vadjust pre{\penalty10000}For the torus family $f=\iota\circ x$ in Example~\ref{ex:scale}, the double covers $x$ realize both pairs $(3,3)$~and~$(2,5)$. In Section~\ref{sec:meromorphic} we recover both counts by studying the periods of certain $\C^3$-valued meromorphic differentials \mbox{associated with~$x$.}

The three coordinate functions of $x$ are linearly independent eigenfunctions with eigenvalue $2$. Ejiri~\cite{ejiri94} asked whether the existence of extra eigenfunctions ($n_x>3$) suffices for a deformation through linearly full minimal maps into a higher-dimensional sphere. With the conformal structure fixed and branch points allowed, double covers are locally rigid in the following sense.

\begin{theorem}\label{thm:nodeform}
Let $x:\Sigma\to S^2(1)$ be a holomorphic double cover by a closed connected Riemann surface of positive genus. For $N\ge3$, let $\iota:S^2(1)\hookrightarrow S^N(1)$ be an equatorial inclusion. Every harmonic map $F:\Sigma\to S^N(1)$ sufficiently close to $\iota\circ x$ in $C^2$ has the form
\[
 F=R\circ\iota\circ y,
\]
where $R\in\mathrm{SO}(N+1)$ and $y:\Sigma\to S^2(1)$ is a holomorphic double cover.
\end{theorem}

Proposition~\ref{prop:double-existence} gives double covers with $n_x=4$ on every complex torus and with $n_x>3$ on some surface of each positive genus. Thus Theorem~\ref{thm:nodeform} answers Ejiri's deformation question in the negative.

Under the hypotheses of Theorem~\ref{thm:nodeform}, a real Jacobi field along $\iota\circ x$ is tangent to a harmonic deformation precisely when it admits a single-valued conjugate (Corollary~\ref{cor:double-integrable}).

Montiel and Ros~\cite{mr} asked whether $i_x\le2d-1$ for every nonconstant meromorphic map. Counterexamples are known on tori~\cite{nay,saren}. We show that the largest possible excess in genus $g$ is $g$. More precisely, Theorem~\ref{thm:spectral-sharp} gives
\[
 i_x+\tfrac12(n_x-3)\le 2d+g-1 .
\]
For each $g\ge1$, some closed Riemann surface of genus $g$ admits maps of infinitely many degrees $d$ with $i_x=2d+g-1$.

\Needspace*{6\baselineskip}
Let $X:\Sigma^\circ\to\R^3$ be a complete nonflat minimal immersion of finite total curvature, where $\Sigma^\circ$ is connected, oriented and without boundary. Its Gauss map $x$ extends meromorphically to the conformal compactification $\Sigma$. Write $d=\deg x$ and let $\Nul_b(X)$ denote the dimension of the space of bounded normal Jacobi fields. By Lemmas~\ref{lem:osserman} and~\ref{lem:gauss-comparison},
\[
 \int_{\Sigma^\circ}K\,dA=-4\pi d,\qquad \Ind(X)=i_x,\qquad \Nul_b(X)=n_x .
\]

We realize the maps constructed to prove sharpness in Theorem~\ref{thm:spectral-sharp} as Gauss maps of complete minimal immersions. Their indices exceed Choe's conjectured bound $2d-1$~\cite{Choe90} by $g$.

\begin{theorem}\label{thm:choe}
Let $X$ be a complete nonflat minimal immersion of a connected oriented surface without boundary into $\R^3$. Suppose $X$ has genus $g$ and total curvature $-4\pi d$. Then
\[
 \Ind(X)+\tfrac12\bigl(\Nul_b(X)-3\bigr)\le 2d+g-1.
\]
For each $g\ge1$ there are such immersions of infinitely many degrees $d$ satisfying
\[
 \Ind(X)=2d+g-1,\qquad \Nul_b(X)=3 .
\]
If $X$ is an embedding and $g\ge1$, then $\Nul_b(X)\ge4$ and
\[
 \Ind(X)+\tfrac12\bigl(\Nul_b(X)-4\bigr)\le 2d+g-2 .
\]
\end{theorem}

In genus one the improved bound for embeddings implies Choe's inequality.

Chodosh and Maximo~\cite{CM}, following a suggestion of Hoffman, asked whether a complete embedded minimal surface in $\R^3$ can have positive even index. We answer this question using Traizet's construction~\cite{traizet} to join four parallel planes by small necks. For our examples the period term in \eqref{eq:equator-period} cancels the Euler characteristic term.

\begin{theorem}\label{thm:even}
For every integer $g\ge4$ there exists a complete connected embedded minimal surface $X$ in $\R^3$ of genus $g$ with four ends and total curvature $-4\pi(g+3)$ such that
\[
 \Ind(X)=2g+4,\qquad \Nul_b(X)=4 .
\]
In particular, every even integer at least $12$ occurs as the index of such a surface.
\end{theorem}

Section~\ref{sec:prelim} proves Theorem~\ref{thm:identity}. Sections~\ref{sec:ejiri} and~\ref{sec:meromorphic} treat the spectral applications, and Section~\ref{sec:choe} studies Gauss maps of complete minimal surfaces.

\section{Moving frames, periods and the index formula}\label{sec:prelim}

\subsection{The frame decomposition and the Jacobi operator}\label{subsec:frame}

Let $f:(\Sigma,h)\to M$ be a harmonic map from a closed connected Riemann surface $(\Sigma,j)$ of genus $g$ with compatible metric $h$ into an $m$-dimensional symmetric space $M=G/H$ of compact type. We use the right action $xa\coloneqq a^{-1}(x)$ of $G\coloneqq\operatorname{Isom}(M)$, with $H$ the isotropy subgroup at a base point. For the geodesic symmetry $s_x$ put
\[
 C_x(a)\coloneqq s_xas_x^{-1},\qquad \theta_x\coloneqq(dC_x)_e=\Ad(s_x),\qquad
 \mathfrak g\coloneqq\operatorname{Lie}(G)=\mathfrak h_x\oplus\mathfrak m_x ,
\]
where $\mathfrak h_x$ and $\mathfrak m_x$ are the $+1$ and $-1$ eigenspaces of $\theta_x$. On the isometry algebra of \looseness=-1\relax each irreducible factor of the universal Riemannian cover of $M$, scale the negative Killing form so that $X\mapsto\left.\tfrac{d}{dt}\right|_0 x\exp(tX)$ identifies $\mathfrak m_x$ isometrically with $T_xM$.

Along $f$ put $\theta(p)\coloneqq\theta_{f(p)}$ and suppress the point subscripts on $\mathfrak h$ and $\mathfrak m$. Write $P_E$ for orthogonal projection onto $E$. For $u=V+A$ with $V\in\Gamma(\mathfrak m)$ and $A\in\Gamma(\mathfrak h)$ put
\[
 Du\coloneqq P_{\mathfrak m}dV+P_{\mathfrak h}dA .
\]

\begin{lemma}\label{frame:bracket}
For $X,Y,V\in\mathfrak m_x$, the symmetric space identities \cite{helg,dpw} give
\[
 [\mathfrak m_x,\mathfrak m_x]\subset\mathfrak h_x,\qquad
 R^M(X,Y)V=-[[X,Y],V],\qquad
 \langle R^M(V,X)X,V\rangle=|[V,X]|^2 .
\]
The restriction of $D$ to $\mathfrak m\simeq f^*TM$ is the pullback Levi-Civita connection. Along $f$,
\[
 \tfrac12\theta^{-1}d\theta=\operatorname{ad}_{df},\qquad
 Du=\tfrac12\bigl(du+\theta\,d(\theta u)\bigr)=du+[df,u].
\]
\end{lemma}
\begin{proof}
Differentiating $s_{x\exp(tX)}=s_x\exp(2tX)$ gives $(d\theta)_x(X)=2\theta_x\operatorname{ad}_X$. The formula for $D$ follows from $P_{\mathfrak h}=\tfrac12(I+\theta)$ and $P_{\mathfrak m}=\tfrac12(I-\theta)$.
\end{proof}

After complexification, let $u\cdot v$ denote the complex bilinear extension of the real inner product and put $(u,v)\coloneqq u\cdot\bar v$.

In a local holomorphic coordinate $z$, write $f_z\coloneqq df(\partial_z)$, $D_z\coloneqq D_{\partial_z}$ and $D=D^{1,0}+D^{0,1}=dz\otimes D_z+d\bar z\otimes D_{\bar z}$.

To separate the three terms of $dV=[V,\bp f]+DV+[V,\partial f]$, we use the associated family \cite{uhl,ef,bp}.

\begin{lemma}\label{lem:flat}
For $\lambda\in S^1$ the following connection is flat and has a real orthogonal frame on the universal cover, normalized at a lift of $p_*\in\Sigma$.
\[
 \nabla^\lambda u\coloneqq Du+\lambda[u,\partial f]+\lambda^{-1}[u,\bp f],\qquad
 d(\Phi u)=\Phi\nabla^\lambda u,\qquad \Phi_{p_*}(\lambda)=I .
\]
In particular $\Phi_p(1)=I$ and $\Phi_p(-1)=\theta(p_*)\theta(p)$.
\end{lemma}
\begin{proof}
By Lemma~\ref{frame:bracket}, $D$ preserves brackets and $\nabla^1=d$. The double brackets have weight $\lambda\lambda^{-1}=1$. Hence
\[
 [\nabla_z^\lambda,\nabla_{\bar z}^\lambda]u-[\nabla_z^1,\nabla_{\bar z}^1]u
 =(\lambda^{-1}-1)[u,D_zf_{\bar z}]-(\lambda-1)[u,D_{\bar z}f_z]=0
\]
since harmonicity gives $D_zf_{\bar z}=D_{\bar z}f_z=0$. Thus $\nabla^\lambda$ is flat, real and metric for $\lambda\in S^1$. By Lemma~\ref{frame:bracket},
\[
 d^*(\theta^{-1}d\theta)=2\operatorname{ad}_{D^*df}=0,\qquad
 \nabla^\lambda=d+\tfrac{1-\lambda}{2}\theta^{-1}\partial\theta
                    +\tfrac{1-\lambda^{-1}}2\theta^{-1}\bp\theta .
\]
This gives the values at $\lambda=\pm1$ and identifies $\Phi$ as the normalized extended solution for $\theta(p_*)\theta$ at \mbox{parameter}~$\lambda^{-1}$~\cite{uhl}.\nobreak\hfill\mbox{\let\quad\enspace\qedhere}
\end{proof}
\begin{definition}\label{def:uniton}
We say that $f$ has \emph{finite uniton number} (cf.~\cite{bp,apw,emq}) if $\Phi$ is globally defined on $\Sigma$ for every $\lambda\in S^1$ and, for some integer $N\ge0$,
\[
 \Phi_p(\lambda)=\sum_{k=-N}^N\lambda^k\Phi_k(p)\qquad(p\in\Sigma).
\]
\end{definition}

\begin{lemma}\label{frame:sphere}
Every harmonic two-sphere in $M$ has finite uniton number.
\end{lemma}
\begin{proof}
The frame of Lemma~\ref{lem:flat} is global since $S^2$ is simply connected. As a normalized unitary extended solution for $\theta(p_*)\theta$, it is a Laurent polynomial by Uhlenbeck's theorem \cite{uhl}.
\end{proof}

Assume henceforth that $f$ has finite uniton number. Write $\Phi_pv$ for the loop $\lambda\mapsto\Phi_p(\lambda)v$.

\begin{lemma}\label{lem:moving-frame}
Put
\[
 E_0(p)\coloneqq\Phi_p\bigl(\mathfrak m^\C|_p\bigr),\qquad
 \F\coloneqq\operatorname{span}_\C\{E_0(p):p\in\Sigma\},\qquad R\coloneqq\dim_\C\F .
\]
With the $L^2(S^1,dt/(2\pi))$ inner product ($\lambda=e^{\mathrm i t}$) and pointwise conjugation, $\F$ is a finite-dimensional Hermitian space with real form $\F_\R$. It admits a smooth orthogonal splitting
\begin{equation}\label{eq:frenet}
 \F=\overline{E_+}\oplus E_0\oplus E_+,\qquad
 \partial E_+\subset E_+,\qquad \bp E_+\subset E_0\oplus E_+ .
\end{equation}
The three components of $c\in\F$ correspond to the negative, zero and positive powers in $\Phi_p^{-1}c$. For $V\in\Gamma(\mathfrak m^\C)$,
\[
 d(\Phi V)=
 \underbrace{\lambda^{-1}\Phi[V,\bp f]}_{\overline{E_+}}
 +\underbrace{\Phi DV}_{E_0}
 +\underbrace{\lambda\Phi[V,\partial f]}_{E_+}.
\]
\end{lemma}

\begin{proof}
The degree bound gives $R<\infty$. Since $\Phi_p(\lambda)$ is real orthogonal on $S^1$, $v\mapsto\Phi_pv$ is isometric and commutes with conjugation. As $D\theta=0$ and $\nabla^\lambda-D$ interchanges the eigenspaces of $\theta$,
\[
 \nabla^{-\lambda}(\theta u)=\theta\nabla^\lambda u
 \quad\Longrightarrow\quad \Phi_p(-\lambda)\theta(p)=\theta(p_*)\Phi_p(\lambda).
\]
For each generator $c=\Phi_qv\in E_0(q)$, $\theta(q)v=-v$ gives $c(-\lambda)=-\theta(p_*)c(\lambda)$. Hence for any fixed $c\in\F$,
\[
 w\coloneqq\Phi^{-1}c=\Phi^Tc=\sum_{k=-2N}^{2N}\lambda^kw_k,\qquad
 w(-\lambda)=-\theta w(\lambda)
 \quad\Longrightarrow\quad w_{2k}\in\mathfrak m^\C,\quad w_{2k+1}\in\mathfrak h^\C .
\]
Write $c=c_-+c_0+c_+$, where
\[
 c_-\coloneqq\Phi\sum_{k<0}\lambda^kw_k,\qquad
 c_0\coloneqq\Phi w_0\in E_0,\qquad
 c_+\coloneqq\Phi\sum_{k>0}\lambda^kw_k .
\]
We show that $c_\pm$ also take values in $\F$. By $d(\Phi u)=\Phi\nabla^\lambda u$, a Fourier mode $k$ in the frame $\Phi$ contributes only to $k,k+1$ under $\partial$ and to $k-1,k$ under $\bp$. Thus
\[
 \begin{array}{c|ccc}
        & c_- & c_0 & c_+\\ \hline
 \Phi^{-1}\partial & \le 0  & 0,1  & \ge 1\\
 \Phi^{-1}\bp      & \le -1 & -1,0 & \ge 0
 \end{array}
 \qquad dc_-+dc_0+dc_+=0 .
\]
Since $dc=0$, only the zero mode can occur in $\Phi^{-1}\partial c_-$ and $\Phi^{-1}\bp c_+$. Comparing zero modes gives
\[
 \partial c_-=-\Phi D^{1,0}w_0,\qquad \bp c_+=-\Phi D^{0,1}w_0 .
\]
Both take values in $E_0$. Since $dc_0\in\Omega^1(\F)$,
\[
 \partial c_+=-\partial c_0-\partial c_-,\qquad
 \bp c_-=-\bp c_0-\bp c_+
 \quad\Longrightarrow\quad dc_\pm\in\Omega^1(\F).
\]
For $c=\Phi_qv\in E_0(q)$,
\[
 c_\pm(q)=0\quad\Longrightarrow\quad c_\pm(p)=\int_q^p dc_\pm\in\F .
\]
Linearity now gives $c_\pm(p)\in\F$ for all $c\in\F$. Set $E_+(p)\coloneqq\{c_+(p):c\in\F\}$. Since $c_0(p)=c$ for $c\in E_0(p)$, Fourier orthogonality and conjugation give
\[
 \F=\overline{E_+}\oplus E_0\oplus E_+,\qquad
 \rank_\C E_+=\tfrac12(R-\dim M).
\]
The finite Fourier sums give smooth projections. The last column applies to every section of $E_+$, proving the two inclusions in \eqref{eq:frenet}. The frame equation follows from $d(\Phi V)=\Phi\nabla^\lambda V$.
\end{proof}

Let $P_-,P_0,P_+$ denote the orthogonal projections onto $\overline{E_+},E_0,E_+$ in \eqref{eq:frenet}, respectively. We use the same subscripts for the corresponding components of sections and forms. Put
\[
 B\coloneqq E_0\oplus E_+,\qquad \X\coloneqq\Omega^{0,1}(E_0)\oplus\Omega^1(E_+),\qquad
 P\coloneqq P_\X,\qquad\bar P\coloneqq I-P=P_{\overline{\X}} .
\]
Thus $P\eta=\eta_0^{0,1}+\eta_+=\tfrac12(\eta_0+\mathrm i\,\eta_0\circ j)+\eta_+$.
By Lemma~\ref{lem:moving-frame}, $\partial B\subset B$ and $\bp E_+\subset B$. Hence
\begin{equation}\label{eq:frame-derivatives}
 \X=\Omega^{1,0}(E_+)\oplus\Omega^{0,1}(B),\qquad
 \Omega^1(\F)=\X\oplus\overline{\X},\qquad d\X\subset\Omega^2(B).
\end{equation}
Write $U=U_-+U_0+U_+$ with $U_0=\Phi V$ and put $DU_0\coloneqq P_0dU_0$. Since $dU_+\in\X$ and $dU_-\in\overline{\X}$, projecting the frame equation gives
\begin{equation}\label{eq:projected-differential}
 P\,dU=P\,dU_0+dU_+,\qquad
 P\,dU_0=D^{0,1}U_0+(\partial U_0)_+=\Phi\bigl(D^{0,1}V+\lambda[V,\partial f]\bigr).
\end{equation}
Thus $d(P\,dU)=d(P\,dU_0)$ depends only on $U_0$. To compare it with the Jacobi operator, take a local orthonormal frame $(e_1,e_2)$ and put $f_i\coloneqq df(e_i)$. By the second variation formula \cite{moore}, the Jacobi operator and the Hermitian extension of the Hessian of $E(f)\coloneqq\tfrac12\int_\Sigma |df|^2\,dA_h$ are
\begin{equation}\label{eq:classical-jacobi}
 J_fV\coloneqq D^*DV-\sum_iR^M(V,f_i)f_i,\qquad
 q(V)\coloneqq\int_\Sigma(J_fV,V)\,dA_h .
\end{equation}
Since $J_f$ is real, for $\mu\in\R$ we have
\[
 \ker_\C(J_f-\mu I)=\ker_\R(J_f-\mu I)\otimes_\R\C
 \quad\Longrightarrow\quad \Ind_\C q=\Ind_E(f),\qquad \Nul_\C q=\Nul_E(f).
\]
The isometry $V\mapsto\Phi V$ from $(f^*TM)^\C$ onto $E_0$ identifies $D$ with the projected connection. We use it to transport $J_f$ and $q$ as well.
\[
 D(\Phi V)=P_0d(\Phi V)=\Phi DV,\qquad J_f(\Phi V)\coloneqq\Phi(J_fV),\qquad q(\Phi V)\coloneqq q(V).
\]
We use superscripts $a$ for components in a fixed orthonormal basis of $\F_\R$. For $\eta,\zeta\in\Omega^1(\F)$ put
\[
 \HH(\eta,\zeta)\coloneqq-\mathrm i\sum_a\int_\Sigma\eta^a\wedge\overline{\zeta^a},\qquad
 \HH(\eta)\coloneqq\HH(\eta,\eta).
\]

\begin{lemma}\label{frame:pairing}
For $\eta\in\Omega^1(\F)$ and $W\in\Gamma(\F)$,
\[
 \HH(\eta)=\int_\Sigma\bigl(|\eta^{0,1}|^2-|\eta^{1,0}|^2\bigr)\,dA_h,\qquad
 \HH(\bar\eta)=-\HH(\eta),\qquad \X\perp_{\HH}\overline{\X}.
\]
Moreover,
\begin{equation}\label{eq:signature}
 \HH(\eta,dW)=-\mathrm i\int_\Sigma d\eta\cdot\bar W,\qquad
 \HH(\eta,P\,dW)=\HH(\eta,dW)\quad(\eta\in\X).
\end{equation}
In particular, for $\eta\in\X$,
\[
 d\eta=0\iff\HH(\eta,P\,dt)=0\quad\text{for all }t\in\Gamma(B).
\]
\end{lemma}
\begin{proof}
The first identities follow by separating types in \eqref{eq:frame-derivatives}. Stokes' theorem and orthogonality give \eqref{eq:signature}. For the converse in the last assertion take $t=d\eta/dA_h\in\Gamma(B)$ by \eqref{eq:frame-derivatives}.
\end{proof}

\begin{proposition}\label{prop:lift-identities}
For $U=U_-+U_0+U_+\in\Gamma(\F)$,
\begin{equation}\label{eq:squares}
 q(U_0)=2\HH(P\,dU),\qquad (J_fU_0)\,dA_h=-2\mathrm i\,d(P\,dU).
\end{equation}
The second identity holds locally and on the universal cover. In particular,
\[
 J_fU_0=0\iff d(P\,dU)=0 .
\]
\end{proposition}
\begin{proof}
Write $U_0=\Phi V$ and put $\alpha\coloneqq P\,dU_0$. By \eqref{eq:frame-derivatives} and \eqref{eq:projected-differential},
\[
 d(P\,dU)=d\alpha=-d(\bar P\,dU_0)\in\Omega^2(B\cap\bar B)=\Omega^2(E_0).
\]
Since $\Phi(1)=I$, evaluation at $\lambda=1$ inverts $V\mapsto\Phi V$ on $E_0$. By \eqref{eq:projected-differential},
\[
 2\alpha(1)=2D^{0,1}V+2[V,\partial f]=dV+\mathrm i\bigl(DV-[V,df]\bigr)\circ j .
\]
Choose an orthonormal frame $(e_1,e_2)$ geodesic at $p$ with $e_2=je_1$ and put $D_i\coloneqq D_{e_i}$. By Lemma~\ref{frame:bracket}, \mbox{$e_i(W)=D_iW+[W,f_i]$}, so
\[
 e_i(D_iV-[V,f_i])
 =D_iD_iV-[D_iV,f_i]-[V,D_if_i]+[D_iV,f_i]-[[V,f_i],f_i].
\]
At $p$, harmonicity gives $\sum_iD_if_i=0$. Thus by \eqref{eq:classical-jacobi},
\[
 \begin{aligned}
 -2\mathrm i\,(d\alpha)(1)
 &=d\bigl((DV-[V,df])\circ j\bigr)=-\sum_i e_i\bigl(D_iV-[V,f_i]\bigr)\,dA_h\\
 &=-\sum_i\bigl(D_iD_iV-[[V,f_i],f_i]\bigr)\,dA_h=(J_fV)\,dA_h .
 \end{aligned}
\]
Applying $\Phi$ proves the local identity on $\Sigma$ and its universal cover. For global $U$ on $\Sigma$, \eqref{eq:signature} gives
\[
 q(U_0)=-2\mathrm i\int_\Sigma d\alpha\cdot\bar U_0=-2\mathrm i\int_\Sigma d(P\,dU)\cdot\bar U=2\HH(P\,dU).\qedhere
\]
\end{proof}

For closed $\eta$, \eqref{eq:signature} gives $\HH(\eta,dW)=0$, so $\HH$ descends to cohomology. For a single-valued $U$ with $J_fU_0=0$,
\[
 \HH(\eta,P\,dU)=\HH(\eta,dU)=0\quad(\eta\in\X,\ d\eta=0).
\]
To obtain the full period space we take all closed forms in $\X$.
\begin{definition}\label{def:period}
The \emph{period space}, \emph{period form} and its signature are
\[
 \Lambda_f\coloneqq\{[\eta]:\eta\in\X,\ d\eta=0\}\subset H^1_{\mathrm{dR}}(\Sigma,\F),\qquad
 \HH|_{\Lambda_f},\qquad
 \sigma_f\coloneqq\sign_\C(\HH|_{\Lambda_f}),
\]
where the signature is the positive index minus the negative index.
\end{definition}

\begin{lemma}\label{lem:invariance}
A fixed real orthogonal change of frame or a change of base point preserves the splitting and the period form up to isometry. Target isometries and biholomorphic reparametrizations preserve its positive index, negative index~and~nullity.
\end{lemma}
\begin{proof}
For a fixed orthogonal loop $A$, $(A\Phi_p)^{-1}Ac=\Phi_p^{-1}c$. Thus Lemma~\ref{lem:moving-frame} identifies the splittings, and $d(A\eta)=A\,d\eta$ and $\HH(A\eta,A\zeta)=\HH(\eta,\zeta)$ identify the period forms. For a new base point $q$, take $A=\Phi_q^{-1}$, so $(A\Phi)_q=I$.
Target isometries identify the symmetric decompositions and connections. Biholomorphic pullback preserves both types and the intersection form.
\end{proof}

Let $\alpha_j,\beta_j$ be a symplectic basis of $H_1(\Sigma,\mathbb Z)$ with $\alpha_j\cdot\beta_k=\delta_{jk}$. For every closed $\F$-valued one-form $\eta$, the Riemann bilinear relations \cite{bost} give
\begin{equation}\label{eq:period-sum}
 \HH(\eta)=-2\sum_{j=1}^g\operatorname{Im}\left(
 \overline{\int_{\alpha_j}\eta}\cdot\int_{\beta_j}\eta\right).
\end{equation}

\subsection{The index and nullity formulas}\label{subsec:index-formulas}

In this subsection, dimensions of vector spaces are taken over $\C$ unless otherwise indicated.

\begin{lemma}\label{lem:hodge}
For a holomorphic Hermitian bundle $E$ on $\Sigma$, Hodge decomposition and Riemann--Roch \cite{demailly,ms} give
\[
 \begin{gathered}
 \Omega^{0,1}(E)=\im\bp_E\oplus\ker\bp_E^*,\qquad
 \Gamma(E)=\ker\bp_E\oplus\im\bp_E^*,\\
 \chi(E)\coloneqq\dim_\C\ker\bp_E-\dim_\C\ker\bp_E^*=(1-g)\rank_\C E+\deg E .
 \end{gathered}
\]
Here $\oplus$ is $L^2$-orthogonal.
\end{lemma}
For a unitary connection $D_E$, write $D_Ee_i=\sum_j(\omega_E)_{ij}e_j$ in a local unitary frame $(e_i)$. Set $\Omega_E\coloneqq d\omega_E-\omega_E\wedge\omega_E$ and $\deg E\coloneqq\tfrac{\mathrm i}{2\pi}\int_\Sigma\tr\Omega_E$ \cite{cw83}.
By \eqref{eq:frenet}, $\overline{E_+}$ is holomorphic in $\F$. Equip $B=E_0\oplus E_+$ with the quotient holomorphic structure. Then
\[
 B\simeq\F/\overline{E_+},\qquad D_B=P_Bd,\qquad \bp_B=P_B\bp .
\]
By \eqref{eq:projected-differential}, $P\,dW=P\,d(P_BW)$. We therefore restrict $P\,d$ to $\Gamma(B)$. For $s=s_0+s_+$ with $s_0\in\Gamma(E_0)$ and $s_+\in\Gamma(E_+)$, put
\[
 \mathcal D s\coloneqq P\,ds=(\partial s)_++\bp_Bs=\mathcal D s_0+ds_+ .
\]
In terms of $L^2$ norms, \eqref{eq:squares} gives
\[
 \tfrac12 q(s_0)=\HH(\mathcal D s)
 =\|\bp_Bs\|^2-\|(\partial s)_+\|^2 .
\]
To compare the negative term with the period form, we seek a closed extension $\eta=\mu+\nu\in\X$ of a prescribed $(1,0)$-part $\mu$. By \eqref{eq:signature},
\[
 d\eta=0\quad\Longrightarrow\quad \HH(\eta,\mathcal D s)=0
 \quad\Longrightarrow\quad \HH(\mathcal D s-\eta)=\tfrac12q(s_0)+\HH(\eta).
\]

\begin{lemma}\label{lem:extension}
For $\mu\in\Omega^{1,0}(E_+)$,
\[
 \exists\,\nu\in\Omega^{0,1}(B)\ \text{with }d(\mu+\nu)=0
 \quad\Longleftrightarrow\quad
 \mu\perp\mathcal L,\qquad \mathcal L\coloneqq\mathcal D(\ker\bp_B).
\]
When this holds, there is a unique such $\nu$ in $\im\bp_B$, and all solutions differ from it by elements of $\ker\bp_B^*$.
\end{lemma}
\begin{proof}
By Lemma~\ref{frame:pairing},
\[
 d(\mu+\nu)=0 \iff \langle\nu,\bp_Bt\rangle_{L^2} =\langle\mu,(\partial t)_+\rangle_{L^2} =\mathrm i\int_\Sigma d\mu\cdot\bar t\quad(t\in\Gamma(B))
 \iff (\bp_B^*\nu)\,dA_h=\mathrm i\,d\mu .
\]
Since $d\mu$ takes values in $B$, Lemma~\ref{lem:hodge} gives solvability precisely when the right side annihilates $\ker\bp_B$, i.e. when $\mu\perp\mathcal L$ (cf.~\cite{oliver}). The orthogonal splitting of $\Omega^{0,1}(B)$ gives the asserted uniqueness.
\end{proof}

For $U_+\in\Gamma(E_+)$, $dU_+\in\X$ is a closed extension of $\partial U_+$, so $\partial\Gamma(E_+)\perp\mathcal L$ by Lemma~\ref{lem:extension}.

Put $\mathcal M\coloneqq\bigl(\partial\Gamma(E_+)+\mathcal L\bigr)^\perp$. Conjugating the Hodge decomposition in Lemma~\ref{lem:hodge} gives
\begin{equation}\label{eq:three-terms}
 \Omega^{1,0}(E_+)=
 \underbrace{\partial\Gamma(E_+)}_{(1,0)\text{-part of }dU_+}
 \ \oplus\
 \underbrace{\mathcal L}_{\text{obstruction to closed extension}}
 \ \oplus\
 \underbrace{\mathcal M}_{\text{free component}} .
\end{equation}
In particular,
\[
 \mathcal L\oplus\mathcal M
 =\bigl(\partial\Gamma(E_+)\bigr)^\perp
 =\overline{\ker\bp_{\overline{E_+}}^*}.
\]
Every holomorphic section of $\overline{E_+}$ is constant in $\F$ and orthogonal to every $E_0(p)$. Since these fibers span $\F$,
\[
 \ker\bp_{\overline{E_+}}=0\qquad\Longrightarrow\qquad
 \ker\bigl(\partial|_{\Gamma(E_+)}\bigr)=0
\]
by conjugation. Riemann--Roch and $B\simeq\F/\overline{E_+}$ now give
\begin{equation}\label{eq:period-dimensions}
 \dim\mathcal L+\dim\mathcal M
 =\dim\ker\bp_{\overline{E_+}}^*
 =-\chi(\overline{E_+})=\deg B+(g-1)\rank_\C E_+ .
\end{equation}

For $\mu\in\mathcal M$, let $\nu_\mu\in\im\bp_B$ be the unique solution in Lemma~\ref{lem:extension} and put $\eta_\mu\coloneqq\mu+\nu_\mu$.

\begin{lemma}\label{lem:representatives}
Every closed $\eta\in\X$ has a unique decomposition
\[
 \eta=dU_++\eta_\mu+\tau,\qquad
 U_+\in\Gamma(E_+),\quad\mu\in\mathcal M,\quad\tau\in\ker\bp_B^* .
\]
In particular,
\[
 [\eta]=[\eta_\mu+\tau],\qquad
 \HH(\eta)=\HH(\eta_\mu)+\|\tau\|^2 .
\]
\end{lemma}
\begin{proof}
By Lemma~\ref{lem:extension}, $\eta^{1,0}\perp\mathcal L$. Thus \eqref{eq:three-terms} and injectivity of $\partial$ on $\Gamma(E_+)$ determine $U_+,\mu$ by $\eta^{1,0}=\partial U_++\mu$. Then $\tau\coloneqq\eta-dU_+-\eta_\mu\in\ker\bp_B^*$. The last identities follow from $\nu_\mu\perp\tau$ and the fact that $\HH$ descends to cohomology.
\end{proof}

Subtracting $dU_+$ leaves the $E_0$-component of a primitive unchanged. We quotient by these corrections and pass to the conjugate space to use meromorphic $(1,0)$-forms in Section~\ref{sec:meromorphic}. Put
\begin{equation}\label{eq:zero-periods}
 \Per:\frac{\{\xi\in\overline{\X}:d\xi=0\}}{d\Gamma(\overline{E_+})}
 \longrightarrow\overline{\Lambda_f},\qquad
 \xi+d\Gamma(\overline{E_+})\longmapsto[\xi],\qquad k\coloneqq\dim_\C\ker\Per .
\end{equation}
We write $\xi$ for its class modulo $d\Gamma(\overline{E_+})$ and reserve $[\xi]$ for its de Rham class. For a Hermitian form $H$ on a complex vector space $E$, write
\[
 \ker H\coloneqq\{u\in E:H(u,v)=0\ \text{for all }v\in E\},\qquad
 \Nul(H)\coloneqq\dim_\C\ker H .
\]
Let $p_+,p_-,p_0$ be the positive index, negative index and nullity of $\HH|_{\Lambda_f}$, so $\sigma_f=p_+-p_-$.

\begin{lemma}\label{lem:period-kernel}
The map $dW\mapsto P_BW$ induces the isomorphism
\[
 \ker\Per=\frac{d\Gamma(\F)\cap\overline{\X}}{d\Gamma(\overline{E_+})}
 \ \xrightarrow{\ \simeq\ }\ \frac{\ker\mathcal D}{P_B\F}.
\]
Moreover,
\begin{equation}\label{eq:kernel-dim}
 \dim\ker\mathcal D=R+k,\qquad
 \dim\mathcal L=\dim\ker\bp_B-\dim\ker\mathcal D .
\end{equation}
\end{lemma}
\begin{proof}
For $W\in\Gamma(\F)$, $P\,dW=\mathcal D(P_BW)$ gives $dW\in\overline{\X}\iff P_BW\in\ker\mathcal D$.
Here $P_B\F$ consists of projected constants. Adding a constant to $W$ adds a projected constant, and adding a section of $\overline{E_+}$ leaves $P_BW$ unchanged. The inverse sends $s$ to the class of $ds$.
Since the fibers of $E_0$ span $\F$, projection is injective on constants. This and $\mathcal L=\mathcal D(\ker\bp_B)$ give \eqref{eq:kernel-dim}.
\end{proof}

\begin{proposition}\label{prop:jacobi-count}
The period space $\Lambda_f$ is Lagrangian for the complex bilinear intersection form and has dimension $gR$. The kernel of the period form consists of the classes $[\mathcal D V]$ associated with single-valued complex Jacobi fields $V$.
\[
 \ker(\HH|_{\Lambda_f})
 =\Lambda_f\cap\overline{\Lambda_f}
 =\{[\mathcal D V]:V\in\Gamma(E_0),\ J_fV=0\}.
\]
\end{proposition}
\begin{proof}
Lemma~\ref{lem:representatives} identifies $\overline{\operatorname{dom}\Per}$ with $\mathcal M\oplus\ker\bp_B^*$. Conjugating \eqref{eq:zero-periods} gives the exact sequence
\[
 0\longrightarrow\overline{\ker\Per}\longrightarrow
 \mathcal M\oplus\ker\bp_B^*\xrightarrow{\ \overline{\Per}\ }\Lambda_f\longrightarrow0,
 \qquad (\mu,\tau)\longmapsto[\eta_\mu+\tau].
\]
Since $B\simeq\F/\overline{E_+}$, \eqref{eq:period-dimensions} and \eqref{eq:kernel-dim} give
\[
 \dim\Lambda_f=\dim\mathcal M+\dim\ker\bp_B^*-k
 =R-\chi(B)-\chi(\overline{E_+})=gR .
\]
Since $\HH(\eta,\bar\zeta)=0$ for $\eta,\zeta\in\X$, $\Lambda_f$ is isotropic of half the ambient dimension, hence Lagrangian for the bilinear intersection form. Thus
\[
 \Lambda_f^{\perp_{\HH}}=\overline{\Lambda_f},\qquad
 \ker(\HH|_{\Lambda_f})=\Lambda_f\cap\overline{\Lambda_f}.
\]
For a class in this intersection choose closed representatives $\eta\in\X$ and $\xi\in\overline{\X}$. Then
\[
 \eta-\xi=dW\quad\Longrightarrow\quad
 \eta=P\,dW=\mathcal D W_0+dW_+,\qquad J_fW_0=0
\]
by \eqref{eq:squares}. Conversely, for a Jacobi field $V$, $\mathcal D V$ and $\mathcal D V-dV$ represent the same class in the two spaces.
\end{proof}

\begin{proposition}\label{prop:representatives}
On the $(gR+k)$-dimensional domain of $\Per$, the form $\Per^*(-\HH)$ has positive index $p_+$, negative index $p_-$ and nullity $p_0+k$. Its signature is $\sigma_f$, and
\begin{equation}\label{eq:period-counts}
 \Ind_E(f)=\deg B+(g-1)\rank_\C E_+-p_--p_0-k,\qquad
 \Nul_E(f)=R+p_0+2k .
\end{equation}
If, in a $\nabla^1$-parallel frame, $\mathfrak m^\C\subset\Sigma\times\mathfrak g^\C$ splits into conjugation-invariant subbundles lying in mutually orthogonal fixed subspaces, these formulas hold on each summand for the restriction of the Hessian.
\end{proposition}
To pass from the two counts to the weighted sum, we compute the degree of $B$.

\begin{lemma}\label{lem:frame-ricci}
For the curvature $\Omega_B$ of $D_B$,
\begin{equation}\label{eq:frame-ricci}
 2\mathrm i\,\tr\Omega_B=\tr_h(f^*\Ric_M)\,dA_h,\qquad
 \deg B=\frac{1}{4\pi}\int_\Sigma\tr_h(f^*\Ric_M)\,dA_h .
\end{equation}
\end{lemma}
\begin{proof}
Choose a local real orthonormal frame $Z_1,\ldots,Z_m$ of $f^*TM$ and complete $(\Phi Z_i)$ to a unitary frame adapted to $B\oplus\overline{E_+}$. By Lemma~\ref{lem:moving-frame},
\[
 \psi_i\coloneqq\bigl(d(\Phi Z_i)\bigr)_-
 =\lambda^{-1}\Phi[Z_i,\bp f],\qquad
 2|\psi_i|^2=|[Z_i,df]|^2,\qquad
 (dU_+)_-=0\quad(U_+\in\Gamma(E_+)).
\]
In the connection matrix, the first $m$ rows of $\Psi$ represent $\psi_1,\ldots,\psi_m$ and the remaining rows vanish. Thus
\[
 \omega=\begin{pmatrix}\omega_B&\Psi\\-\Psi^*&\omega_-\end{pmatrix},
 \qquad d\omega-\omega\wedge\omega=0
 \quad\Longrightarrow\quad
 \Omega_B=-\Psi\wedge\Psi^* .
\]
By Lemma~\ref{frame:bracket},
\[
 2\mathrm i\,\tr\Omega_B
 =2\mathrm i\sum_{i,a}\overline{\Psi_{ia}}\wedge\Psi_{ia}
 =2\sum_i|\psi_i|^2\,dA_h
 =\tr_h(f^*\Ric_M)\,dA_h .
\]
Integration gives the degree formula by Chern--Weil.
\end{proof}
\begin{proof}[Proof of Theorem~\ref{thm:identity} and Proposition~\ref{prop:representatives}]
In the exact sequence of Proposition~\ref{prop:jacobi-count}, $\overline{\Per}^{\,*}\HH$ has the same indices as $\Per^*(-\HH)$ since $\HH(\bar\eta)=-\HH(\eta)$. The map $\overline{\Per}$ is surjective with a $k$-dimensional kernel. Pulling back the form therefore preserves both indices and increases the nullity by $k$. By Lemma~\ref{lem:representatives} the $\tau$-summand is positive definite, so $\mu\mapsto\HH(\eta_\mu)$ has negative index $p_-$ and nullity $p_0+k$.

We complete the square to compare the negative indices and nullities. For $(s,\mu)\in\Gamma(B)\oplus\mathcal M$ write
\[
 (\partial s)_+=a_\parallel+a_\perp,\qquad a_\parallel\in\mathcal L,\quad a_\perp\in\mathcal L^\perp .
\]
Since $d\eta_\mu=0$ and $\mu\perp\mathcal L$, \eqref{eq:signature} and \eqref{eq:squares} give
\[
 \tfrac12q(s_0)+\HH(\eta_\mu)=\HH(\mathcal D s-\eta_\mu)
 =\|\bp_Bs-\nu_\mu\|^2-\|a_\parallel\|^2-\|a_\perp-\mu\|^2 .
\]
Rearranging, we obtain
\[
 \tfrac12q(s_0)+\|a_\perp-\mu\|^2
 =\|\bp_Bs-\nu_\mu\|^2-\|a_\parallel\|^2-\HH(\eta_\mu).
\]
On the left, the map
\[
 (s,\mu)\longmapsto(s_0,a_\perp-\mu)
 \in\Gamma(E_0)\oplus\mathcal L^\perp
\]
is bijective. For fixed $s_0$ the variable part of the second component is
\[
 (s_+,\mu)\longmapsto\partial s_+-\mu
 \in\partial\Gamma(E_+)\oplus\mathcal M=\mathcal L^\perp ,
\]
and $\partial$ is injective on $\Gamma(E_+)$. By \eqref{eq:classical-jacobi} and the reality of $J_f$, the left side has negative index $\Ind_\C q=\Ind_E(f)$ and nullity $\Nul_\C q=\Nul_E(f)$.

On the right, the map
\[
 (s,\mu)\longmapsto(\bp_Bs-\nu_\mu,a_\parallel,\mu)
 \in\im\bp_B\oplus\mathcal L\oplus\mathcal M
\]
is surjective. For prescribed $(\xi,b,\mu)$ solve $\bp_Bs=\xi+\nu_\mu$, then add $t\in\ker\bp_B$ with $\mathcal D t=b-a_\parallel$. Since $\bp_Bs=0$ implies $a_\parallel=\mathcal D s$, the kernel is $\ker\mathcal D\times\{0\}$.

The negative index on the right is $\dim\mathcal L$ plus the positive index of $\mu\mapsto\HH(\eta_\mu)$. By \eqref{eq:kernel-dim}, the kernel of this surjection contributes $R+k$ to the nullity. Hence
\[
 \Ind_E(f)=\dim\mathcal L+(\dim\mathcal M-p_--p_0-k),
 \qquad \Nul_E(f)=\underbrace{\dim\ker\mathcal D}_{R+k}+(p_0+k)=R+p_0+2k .
\]
Substitution of \eqref{eq:period-dimensions} proves \eqref{eq:period-counts}. The terms in $k$ cancel in $2\Ind_E(f)+\Nul_E(f)$. Since $2p_-+p_0=gR-\sigma_f$ by Proposition~\ref{prop:jacobi-count} and $2\rank_\C E_+=R-\dim M$,
\[
 2\Ind_E(f)+\Nul_E(f) =2\deg B+2(g-1)\rank_\C E_++R-(2p_-+p_0)
 =2\deg B+(1-g)\dim M+\sigma_f .
\]

Substituting \eqref{eq:frame-ricci} and using $\chi(\Sigma)=2-2g$ proves Theorem~\ref{thm:identity}. On $S^2$, Lemma~\ref{frame:sphere} and $\Lambda_f=0$ give~\eqref{eq:energy}.

For the splitting in Proposition~\ref{prop:representatives}, $P_{\mathfrak m}$ and $d$ preserve the fixed subspaces. By Lemma~\ref{frame:bracket}, so do
\[
 \theta=I-2P_{\mathfrak m},\qquad \operatorname{ad}_{df}=\tfrac12\theta^{-1}d\theta .
\]
Hence $\nabla^\lambda$, its normalized frame $\Phi$ and the projections in Lemma~\ref{lem:moving-frame} preserve these subspaces. The Hermitian form $q$ in \eqref{eq:squares} and the period map \eqref{eq:zero-periods} therefore split. Applying the same comparison to each summand gives \eqref{eq:period-counts} on that summand. In particular, $p_+,p_-,p_0$, $k$ and $\sigma_f$ are additive.
\end{proof}

\subsection{Conjugate Jacobi fields and their periods}\label{subsec:conjugate}

We recover the period form from the increments of conjugate Jacobi fields and show that $p_0$ in \eqref{eq:period-counts} counts the independent obstructions to single-valued conjugates.

Let $\pi:\widetilde\Sigma\to\Sigma$ be the universal cover and $\tau_\gamma$ the deck transformation associated with a loop $\gamma$. Put $\delta_\gamma U\coloneqq U\circ\tau_\gamma-U$. We use the same notation for a field or form and its pullback. For a closed $\F$-valued one-form $\eta$ on $\Sigma$, choose $F$ with $dF=\pi^*\eta$. Then
\[
 \delta_\gamma F=\int_\gamma\eta,\qquad
 F\ \text{descends to }\Sigma\ \Longleftrightarrow\ [\eta]=0 .
\]
A smooth map $U:\widetilde\Sigma\to\F_\R$ has \emph{constant increments} if each $\delta_\gamma U$ is constant, equivalently if $dU$ descends~to~$\Sigma$.

\Needspace*{4\baselineskip}
\begin{lemma}\label{lem:constants}
For $c\in\F$ put $j_c\coloneqq P_0c$. The map $c\mapsto j_c$ is an injection into $\ker_\C J_f$. For $U$ with constant increments, $\delta_\gamma U_0=j_{\delta_\gamma U}$.
\end{lemma}
\begin{proof}
By \eqref{eq:squares} and Lemma~\ref{lem:moving-frame},
\[
 J_fj_c=0,\qquad
 j_c\equiv0\iff c\in\bigcap_{p\in\Sigma}E_0(p)^\perp=\{0\}.
\]
The increment formula follows since $P_0$ descends to $\Sigma$.
\end{proof}

\begin{proposition}\label{prop:conjugate}
Let $U:\widetilde\Sigma\to\F_\R$ have constant increments. Then $U_0=P_0U$ is a
Jacobi field if and only if there is a smooth $W:\widetilde\Sigma\to\F_\R$
with constant increments such that
\[
 \eta\coloneqq2P\,dU=dU-\mathrm i\,dW .
\]
Then $W$ is unique up to a constant and $J_fW_0=0$. We call $(U,W)$ a
\emph{conjugate pair} and $W_0$ a \emph{conjugate Jacobi field} of $U_0$.
For two such pairs,
\[
 U'_0=U_0\quad\Longrightarrow\quad
 [\eta']=[\eta],\qquad W'_0-W_0=j_c\quad(c\in\F_\R).
\]
The period space is
\[
 \Lambda_f=\{[2P\,dU]: U:\widetilde\Sigma\to\F_\R\ \text{has constant increments},\ J_fU_0=0\}.
\]
\end{proposition}

\begin{proof}
For $\eta\in\X$ we have $2P\operatorname{Re}\eta=P(\eta+\bar\eta)=\eta$. Thus for real $U$,
\[
 \eta=2P\,dU\iff\operatorname{Re}\eta=dU,\qquad
 d(2P\,dU)=\mathrm i(J_fU_0)\,dA_h
\]
by Proposition~\ref{prop:lift-identities}. For any closed $\eta\in\X$ take a primitive $F=U-\mathrm iW$ on $\widetilde\Sigma$, with $U,W$ real. If $U$ is prescribed and $\eta=2P\,dU$, choose the real integration constant so that $\operatorname{Re}F=U$. Then $W$ is unique up to a constant, and both fields have constant increments. Since $P\,dF=dF=\eta$,
\[
 2P\,dU=\eta,\qquad J_fU_0-\mathrm iJ_fW_0=J_fF_0=0,\qquad
 \delta_\gamma F_0=j_{\int_\gamma\eta}.
\]
This proves the equivalence and the description of $\Lambda_f$.

If $U'_0=U_0$, then $T\coloneqq U'-U=T_++T_-$ has constant increments. By Lemma~\ref{lem:constants},
\[
 j_{\delta_\gamma T}=\delta_\gamma T_0=0\quad\Longrightarrow\quad\delta_\gamma T=0 .
\]
Thus $T_\pm$ are single-valued. By \eqref{eq:projected-differential},
\[
 \eta'-\eta=2P\,dT=2dT_+,\qquad
 W'-W=\mathrm i(T_+-T_-)+c,\qquad c\in\F_\R .
\]
Take periods in the first identity and apply $P_0$ to the second.
\end{proof}

For a conjugate pair, the formulas for $P$ and $\HH$ give
\[
 dW=\mathrm i(2P-I)dU=-(dU)_0\circ j+\mathrm i\bigl((dU)_+-(dU)_-\bigr),\qquad
 \HH(\eta)=2\sum_a\int_\Sigma dU^a\wedge dW^a .
\]
Here $\mathrm i(2P-I)$ is an orthogonal complex structure on
$T^*\Sigma\otimes_\R\F_\R$. For constant $f$ we recover $dW=-dU\circ j$,
so $U+\mathrm i W$ is holomorphic. By \eqref{eq:period-sum}, the increments of $U$ and $W$ determine the period form.

For $V\in\ker_\R J_f\subset\Gamma(E_0)$, take $U=V$ and put $v\coloneqq V(1)$, so $V=\Phi v$. Evaluating \eqref{eq:projected-differential} at $\lambda=1$ gives
\[
 d(W(1))=-(Dv-[v,df])\circ j=-(dv+2[df,v])\circ j .
\]
Applying $\operatorname{ad}$ recovers the local integration step in Uhlenbeck's recursion \cite{uhl}.

\begin{lemma}\label{period:real}
For a conjugate pair $(U,W)$ in Proposition~\ref{prop:conjugate}, put
\[
 \xi\coloneqq\tfrac12\bar\eta=\tfrac12(dU+\mathrm i\,dW)\in\overline{\X},\qquad
 2\Per(\xi)=[dU]+\mathrm i[dW].
\]
Then
\[
 U_0\ \text{descends}\iff\operatorname{Re}\Per(\xi)=0,
 \qquad W_0\ \text{descends}\iff\operatorname{Im}\Per(\xi)=0 .
\]

On representatives the mutually inverse real-linear maps are
\[
 \ker_\R J_f/\{j_c:c\in\F_\R\}\ \longleftrightarrow\ \ker_\R(\operatorname{Re}\Per),\qquad
 V\longmapsto\overline{\mathcal D V},\quad \xi\longmapsto U_0,\quad dU=\xi+\bar\xi .
\]
\end{lemma}
\begin{proof}
By Lemma~\ref{lem:constants}, $\delta_\gamma U_0=j_{\int_\gamma dU}$ and $\delta_\gamma W_0=j_{\int_\gamma dW}$, giving both descent criteria. For $V\in\ker_\R J_f$, take $U=V$ in Proposition~\ref{prop:conjugate}. Then
\[
 \xi+\bar\xi=dV,\qquad
 \Per(\overline{\mathcal D V})=\tfrac{\mathrm i}{2}[dW],\qquad
 \overline{\mathcal D j_c}=-d(c_-)\quad(c\in\F_\R).
\]
Conversely, $\operatorname{Re}[\xi]=0$ gives a real primitive $U$ of $\xi+\bar\xi$ on $\Sigma$. By \eqref{eq:projected-differential} and \eqref{eq:squares},
\[
 P\,dU=\bar\xi,\qquad J_fU_0=0,\qquad
 \overline{\mathcal D U_0}=\xi-dU_- .
\]
Replacing $\xi$ by $\xi+dA_-$, $A_-\in\Gamma(\overline{E_+})$, replaces $U$ by $U+A_-+\overline{A_-}+c$ and $U_0$ by $U_0+j_c$, where $c\in\F_\R$. Thus the maps are well defined and inverse.
\end{proof}

\begin{lemma}\label{period:dw}
As $V$ ranges over $\ker_\R J_f$, the periods $[dW]$ of its conjugate lifts span $\ker(\HH|_{\Lambda_f})$ over $\C$, and
\[
 \ker(\HH|_{\Lambda_f})\cap H^1_{\mathrm{dR}}(\Sigma,\F_\R)
 =\{[dW]:V\in\ker_\R J_f,\ (V,W)\ \text{a conjugate pair}\}.
\]
The fields in $\ker_\R J_f$ admitting single-valued conjugates form a subspace of real dimension $R+2k$ and codimension $p_0$.
\end{lemma}
\begin{proof}
For $V\in\ker_\R J_f$, Proposition~\ref{prop:conjugate} gives $[\mathcal D V]=-\tfrac{\mathrm i}{2}[dW]$. Since $\ker_\C J_f=\ker_\R J_f\otimes_\R\C$, Proposition~\ref{prop:jacobi-count} gives
\[
 \ker(\HH|_{\Lambda_f})=\{[\mathcal D Z]:Z\in\ker_\C J_f\}
 =\operatorname{span}_\C\{[dW]:V\in\ker_\R J_f\}.
\]
The map $V\mapsto[dW]$ is real-linear, so its image is the real part of this kernel and has real dimension $p_0$. By Lemma~\ref{period:real} and \eqref{eq:period-counts},
\[
 W_0\ \text{is single-valued}\iff [dW]=0,\qquad
 \dim_\R\{V\in\ker_\R J_f:[dW]=0\}=\Nul_E(f)-p_0=R+2k .\qedhere
\]
\end{proof}

We now characterize conjugate Jacobi fields using only $J_f$ and $D$. The increments determine whether a conjugate exists. To test a prescribed pair, we use pure derivatives at one point. Under a holomorphic coordinate change the pure derivatives of each type transform triangularly.

\begin{lemma}\label{lem:pure-derivatives}
A Jacobi field $Z$ on $\Sigma$ or $\widetilde\Sigma$ is determined by its value and its pure covariant derivatives of both types~at~one~point.
\end{lemma}
\begin{proof}
In a local frame \eqref{eq:classical-jacobi} gives, for $a,b\ge1$,
\[
 \partial_z^a\partial_{\bar z}^b Z
 =\partial_z^{a-1}\partial_{\bar z}^{b-1}(A_1 Z_z+A_2 Z_{\bar z}+A_0 Z)
\]
with smooth matrix coefficients. The right side involves only derivatives of order $<a+b$, and pure covariant derivatives differ from ordinary ones by lower-order terms. If the data vanish, induction gives vanishing to infinite order, hence $Z=0$ by strong unique continuation \cite{aronszajn}.
\end{proof}

\begin{proposition}\label{prop:intrinsic-period}
For each $p\in\Sigma$ and $v\in E_0(p)$ there is a unique single-valued complex
Jacobi field $K_{p,v}$ satisfying
\[
 K_{p,v}(p)=v,\qquad D_z^kK_{p,v}(p)=D_{\bar z}^kK_{p,v}(p)=0\quad(k\ge1).
\]
Their complex span $\mathcal K_f$ has a Hermitian inner product determined by
\[
 (J,K_{p,v})_{\mathcal K_f}=(J(p),v)\qquad(J\in\mathcal K_f).
\]
\begin{enumerate}\renewcommand{\labelenumi}{(\arabic{enumi})}
\item A real Jacobi field $V$ on $\widetilde\Sigma$ admits a conjugate if and only if
\[
 \delta_\gamma V\in\pi^*\mathcal K_f\qquad\text{for every }\gamma .
\]
\item Let $V_1,V_2$ be real Jacobi fields on $\widetilde\Sigma$ and suppose that $V_1$ admits a conjugate. Put $Y\coloneqq V_1-\mathrm i V_2$ and fix any $\tilde p$ over $p$. Then $V_2$ is a conjugate of $V_1$ if and only if there exists $J\in\mathcal K_f$ such that
\[
 D_z^kY(\tilde p)=D_z^kJ(p)\qquad\text{for all }k=0,1,2,\ldots .
\]
\end{enumerate}
For conjugate fields $V_1,V_2$ write $\delta_\gamma Y=\pi^*a_\gamma$. The resulting homomorphisms $a:\gamma\mapsto a_\gamma$ form a subspace of $H^1(\Sigma,\mathcal K_f)$ isometric to $\Lambda_f$. In the symplectic basis
of \eqref{eq:period-sum} the period form is
\[
 \HH(a)=2\sum_{j=1}^g\operatorname{Im}(a_{\alpha_j},a_{\beta_j})_{\mathcal K_f}.
\]
\end{proposition}

\begin{proof}
On $\overline{E_+}$ put $A_z\coloneqq P_0\partial_z$. If $\partial_zs\in E_+$, then \eqref{eq:frenet} gives
\[
 P_-\partial_zs_-=0,\qquad D_zs_0=-A_zs_- .
\]
With the induced connection on $\operatorname{Hom}(\overline{E_+},E_0)$, the product rule gives, for $k\ge1$,
\[
 D_z^ks_0=-(D_z^{k-1}A_z)s_-,\qquad
 s_-(p)=0\quad\Longrightarrow\quad D_z^ks_0(p)=0 .
\]
For $v\in E_0(p)$, apply this to the constant section $v$ and conjugate the result for $\bar v$ to obtain
\[
 D_z^kj_v(p)=D_{\bar z}^kj_v(p)=0\quad(k\ge1),\qquad j_v(p)=v .
\]
Thus $K_{p,v}=j_v$ by Lemma~\ref{lem:pure-derivatives}.
The fibers of $E_0$ span $\F$, so
\[
 \mathcal K_f=\{j_c:c\in\F\},\qquad \dim_\C\mathcal K_f=R,\qquad
 (c,v)_\F=(j_c(p),v).
\]
Thus $c\mapsto j_c$ is an isometry for the stated inner product and commutes with conjugation.

\textup{(1)} For a conjugate pair $(U,W)$, $\delta_\gamma U_0=j_{\delta_\gamma U}$. Conversely, suppose $\delta_\gamma V=j_{c_\gamma}$ with $c_\gamma\in\F_\R$. By injectivity, $c_{\gamma\delta}=c_\gamma+c_\delta$. By de Rham's theorem take a closed $\F_\R$-valued one-form with these periods and a primitive $A$ on the cover. Then
\[
 U\coloneqq V+(I-P_0)A,\qquad U_0=V,\qquad
 \delta_\gamma U=j_{c_\gamma}+(I-P_0)c_\gamma=c_\gamma .
\]
Proposition~\ref{prop:conjugate} gives $W$.

\textup{(2)} For a conjugate pair with $U_0=V_1$ and $W_0=V_2$, put $F\coloneqq U-\mathrm iW$ and $c\coloneqq F(\tilde p)$. Then $dF=\eta\in\X$ and $Y=P_0F$. Applying the preceding derivative calculation to $F-c$ gives
\[
 \partial_zF\in E_+,\qquad (F-c)(\tilde p)=0
 \quad\Longrightarrow\quad D_z^kY(\tilde p)=D_z^kj_c(p)\quad(k\ge0).
\]
Conversely, suppose the equalities hold for $J=j_c$. At $k=0$ we have $P_0(p)\operatorname{Re}c=V_1(\tilde p)$. In the construction in \textup{(1)} for $V_1$, choose
\[
 A(\tilde p)=\operatorname{Re}c,\qquad W(\tilde p)=-\operatorname{Im}c
 \quad\Longrightarrow\quad (U-\mathrm iW)(\tilde p)=c .
\]
The forward implication then gives
\[
 D_z^k(V_2-W_0)(\tilde p)=0
 \quad\Longrightarrow\quad D_{\bar z}^k(V_2-W_0)(\tilde p)=0\qquad(k\ge0)
\]
since $V_2-W_0$ is real. Lemma~\ref{lem:pure-derivatives} gives $V_2=W_0$.

Finally, $\delta_\gamma Y=j_{\int_\gamma\eta}$ identifies the two period spaces by Proposition~\ref{prop:conjugate}. The isometry $c\mapsto j_c$ and \eqref{eq:period-sum} give the formula for $\HH(a)$.
\end{proof}

This description applies to each fixed summand of Proposition~\ref{prop:representatives}.

\subsection{Holomorphic maps and a flag manifold counterexample}\label{subsec:period-examples}

Holomorphic maps from $\Sigma$ to a K\"ahler manifold are harmonic \cite{lich}. We compute the signature of the period form for holomorphic maps to $S^2$ and use the degree-one case to test \eqref{eq:energy} on a flag manifold.
\begin{lemma}\label{hol:duality}
Let $K$ be the canonical bundle of $\Sigma$. For a Hermitian holomorphic line bundle $L$ and a nonzero meromorphic section $s$, the degree formula and Serre duality \cite{bost,demailly} give
\[
 \deg L=\sum_p\operatorname{ord}_p(s),\qquad
 \deg K=2g-2,\qquad
 \ker\bp_L^*\simeq\overline{\ker\bp_{K\otimes L^*}} .
\]
\end{lemma}

\begin{lemma}\label{ex:torus-periods}
Let $x:\Sigma\to S^2(1)$ be holomorphic of degree $d>0$ and put $L\coloneqq x^*T^{1,0}S^2$. Then $x$ has finite uniton number with frame
\[
 T\coloneqq\lambda P_{\bar L}+P_{\C x}+\lambda^{-1}P_L,\qquad
 \Phi_p=T_{p_*}^{-1}T_p .
\]
A real field $V$ is a Jacobi field if and only if $V=Z+\bar Z$ with $Z\in\ker\bp_L$. For each such $V$, the form $\mathcal D(\Phi V)$ is exact. The period form is nondegenerate, and
\[
 \Ind_E(x)=0,\qquad \Nul_E(x)=2\dim_\C\ker\bp_L,\qquad
 \sigma_x=2\dim_\C\ker\bp_L^* .
\]
In particular, $\sigma_x=0$ for $d\ge g$. The same conclusions hold for $\CP^1$ of curvature $4$.
\end{lemma}
\begin{proof}
For row vectors $u,v$, put $u\wedge v\coloneqq u^Tv-v^Tu$. The linear isomorphism $\mathfrak{so}(3)^\C\simeq\C^3$, $u\wedge v\mapsto u\times v$, identifies $\mathfrak h^\C$ with $\C x$ and $\mathfrak m^\C$ with $L\oplus\bar L$. Since $D_zx=0$ and $x\cdot v_z=-x_z\cdot v$ for $v\perp x$, Lemma~\ref{lem:flat} gives
\[
 \nabla_z^\lambda x=\lambda x_z,\qquad
 \nabla_z^\lambda v=D_zv-\lambda(x_z\cdot v)x.
\]
Put $A\coloneqq\partial_z-D_z$. Since $x_z\in L$ and $L\cdot L=0$, $A$ lowers the weights $1,0,-1$ of $T$ by one. As $D$ preserves the three lines,
\[
 \bar L\xrightarrow{\ A\ }\C x\xrightarrow{\ A\ }L\xrightarrow{\ A\ }0,\qquad
 DT=0,\qquad AT=\lambda TA .
\]
Hence $\partial_z(Ts)=T(D_z+\lambda A)s$. Since $T$ is real on $S^1$, conjugation gives the other component of $d(Ts)=T\nabla^\lambda s$. Thus $x$ has finite uniton number.

For $V=Z+\bar Z$ with $Z\in\Gamma(L)$, isotropy of $L$ and \eqref{eq:projected-differential} give
\[
 P\,d(\Phi Z)=\Phi\bp_L Z,\qquad
 P\,d(\Phi\bar Z)=\Phi\bigl(D^{0,1}\bar Z+\lambda[\bar Z,\partial x]\bigr).
\]
These forms are $\HH$-orthogonal since $L\perp\bar L$ in the Hermitian metric and the two types are orthogonal. Thus \eqref{eq:squares} and the reality of $J_x$ give
\[
 q(V)=q(Z)+q(\bar Z)=2q(Z)=4\|\bp_L Z\|^2 .
\]
This gives the index and nullity. For a real Jacobi field $V$,
\[
 \bp_L Z=0\quad\Longrightarrow\quad P\,d(\Phi Z)=\bar P\,d(\Phi\bar Z)=0
 \quad\Longrightarrow\quad \mathcal D(\Phi V)=d(\Phi\bar Z).
\]
Thus $[\mathcal D(\Phi V)]=0$ for every real Jacobi field $V$ along $x$. By Proposition~\ref{prop:jacobi-count}, the period form is nondegenerate. Since $E(x)=4\pi d$ and $\deg L=2d$, Theorem~\ref{thm:identity} and Lemmas~\ref{lem:hodge} and~\ref{hol:duality} give
\[
 \tfrac12\sigma_x=\dim_\C\ker\bp_L-(2d+1-g)=\dim_\C\ker\bp_L^*
 =\dim_\C\ker\bp_{K\otimes L^*}.
\]
In particular, $d\ge g$ gives $\deg(K\otimes L^*)=2g-2-2d<0$ and hence $\sigma_x=0$. These conclusions also hold for $\CP^1$ of curvature $4$, since constant rescaling preserves $D$ and the splitting and multiplies both Hessian and period form by a positive constant.
\end{proof}

Consider the full flag manifold
\[
 F(3)\coloneqq\mathrm{SU}(3)/T^2
 =\{(L_1,L_2,L_3)\in(\CP^2)^3:L_i\perp L_j\ \text{for }i\ne j\}
\]
with the metric $g$ induced by the product of Fubini--Study metrics of holomorphic sectional curvature $4$.

\begin{proposition}\label{prop:flag-fiber}
The metric $g$ is Einstein with $\Ric_g=\tfrac52g$. The map
\[
 f:\CP^1\longrightarrow F(3),\qquad
 f([z:w])\coloneqq\bigl([z:w:0],\,[-\bar w:\bar z:0],\,[0:0:1]\bigr)
\]
is a totally geodesic two-sphere satisfying
\[
 E(f)=2\pi,\qquad \Ind_E(f)=0,\qquad \Nul_E(f)=10 .
\]
Thus \eqref{eq:energy} fails even for a totally geodesic sphere in a compact homogeneous Einstein manifold.
\end{proposition}

\begin{proof}
Write $f=(f_1,f_2,f_3)$ and $\ell\coloneqq[0:0:1]$. The image is the fiber over $\ell$ of $(L_1,L_2,L_3)\mapsto L_3$ \cite{chxflag}.

The first two components are isometries onto the same projective line, one holomorphic and the other antiholomorphic. The line is totally geodesic as a component of the fixed set of the reflection in its defining plane. Since $f_3$ is constant, $f$ is totally geodesic in the product and hence in $F(3)$. In this normalization a projective line has area $\pi$ and a holomorphic map of degree $d$ has energy $\pi d$. With $h\coloneqq g_{\mathrm{FS}}$ on $\CP^1$,
\[
 f^*g=2h,\qquad E(f)=2\Area(\CP^1,h)=2\pi .
\]
Let $\omega(X,Y)\coloneqq\langle JX,Y\rangle$ be the Fubini--Study form on $\CP^2$. For $u:\CP^1\to\CP^2$ and a local oriented orthonormal frame $(e_1,e_2)$ on $\CP^1$, the energy identity \cite{lich} gives
\[
 E(u)\mp\int_{\CP^1}u^*\omega
 =\tfrac12\int_{\CP^1}|du(e_2)\mp Jdu(e_1)|^2\,dA_h .
\]
The square vanishes with the minus sign for $f_1$ and the plus sign for $f_2$. Since $d\omega=0$, each map minimizes energy in its homotopy class. All three components are harmonic, so for a real field $V=(V_1,V_2,V_3)$ along $f$,
\[
 \operatorname{Hess}_f E(V,V)
 =\sum_{i=1}^3\operatorname{Hess}_{f_i}E(V_i,V_i)
 \ge\int_{\CP^1}|dV_3|^2\,dA_h .
\]
Thus $\Ind_E(f)=0$ and $V_3$ is constant for every Jacobi field.

Let $\mathrm{id}$ denote the identity on $\CP^1$. Since the fiber is totally geodesic and its metric is $2h$,
\[
 V_3=0\iff V=df(Z),\qquad J_f(df(Z))=df(J_{\mathrm{id}}Z).
\]
The isometric $\mathrm{SU}(3)$ action moves $\ell$ in every direction. Its infinitesimal action therefore gives the last surjection in the exact sequence
\[
 0\longrightarrow\ker_\R J_{\mathrm{id}}
 \xrightarrow{\,df\,}\ker_\R J_f
 \xrightarrow{\,V\mapsto V_3\,}T_\ell\CP^2\longrightarrow0 .
\]
By Lemma~\ref{ex:torus-periods} with $d=1$,
\[
 \Nul_E(f)=\Nul_E(\mathrm{id})+\dim_\R T_\ell\CP^2=6+4=10 .
\]

To compute the Ricci curvature, we use the equivalent right-action model $T^2\backslash\mathrm{SU}(3)$, with the rows of a lift $a$ spanning the three lines. At the standard flag $o$,
\[
 T_oF(3)\simeq\mathfrak m\coloneqq\{A\in\mathfrak{su}(3):A_{\mathrm{diag}}=0\},\qquad
 |A|^2=\sum_{i\ne j}|A_{ij}|^2=-\tr(A^2).
\]
For the matrix units $E_{ij}$ put
\[
 X_{ij}(z)\coloneqq\frac{zE_{ij}-\bar zE_{ji}}{\sqrt2},\qquad i\ne j,\quad |z|=1 .
\]
The vectors $X_{ij}(1),X_{ij}(\mathrm i)$ with $i<j$ form an orthonormal frame at $o$. For distinct $i,j,k$ and $|z|=|w|=1$,
\[
 [X_{ij}(1),X_{ij}(\mathrm i)]=\mathrm i(E_{ii}-E_{jj}),\qquad
 [X_{ij}(z),X_{jk}(w)]=\tfrac1{\sqrt2}X_{ik}(zw)\in\mathfrak m\setminus\{0\}.
\]
Thus $[\mathfrak m,\mathfrak m]\not\subset\mathfrak t^2$ for the reductive decomposition $\mathfrak{su}(3)=\mathfrak t^2\oplus\mathfrak m$.

The diagonal torus acts on the three coordinate two-planes by inequivalent rotations. Conjugation by permutation matrices preserves the metric and permutes these planes transitively, so $\Ric_g$ is a multiple of $g$. The metric is induced by the bi-invariant inner product $-\tr(AB)$ on $\mathfrak{su}(3)$. Thus O'Neill's submersion formula \cite{oneill} gives, for $X=X_{12}(1)$,
\[
 \Ric_g(X,X)=\sum_Y\left(|[X,Y]_{\mathrm{diag}}|^2+\tfrac14|[X,Y]_{\mathrm{off}}|^2\right)
 =2+4\cdot\tfrac14\cdot\tfrac12=\tfrac52 .
\]
The two sides of \eqref{eq:energy} are therefore
\[
 \Ind_E(f)+\tfrac12\Nul_E(f)=5,\qquad
 \tfrac12\dim F(3)+\frac1{4\pi}\int_{S^2}\tr_h(f^*\Ric_g)\,dA_h
 =3+\frac{5}{4\pi}E(f)=\frac{11}{2}.\qedhere
\]
\end{proof}

\section{Standard inclusions and spectral estimates}\label{sec:ejiri}

For a branched minimal immersion $f:\Sigma\to M$ and a totally geodesic isometric inclusion $\iota:M\hookrightarrow\widehat M$,
\[
 (\iota\circ f)^*T\widehat M=f^*TM\oplus f^*N_\iota .
\]
On $S^2$ we compare the energy Hessian on the first summand with the normal area Hessian of $f$. The second summand gives the additional index and nullity under standard inclusions, in particular the spectral counts in \eqref{eq:equator-period} for the equator. The derivative bundle of the spherical lift then determines the parity of the harmonic degree on $\RP^2$.

\subsection{The normal area index and nullity}\label{subsec:normal-area}

\begin{lemma}\label{lem:hopf}
Every nonconstant harmonic map $f:(S^2,h)\to M$ is a branched conformal minimal immersion. Its $(1,0)$ tangent line $T$ extends across the branch points and $\deg T=b+2$, where $b$ is the total branching~order.
\end{lemma}
\begin{proof}
Since $D^{0,1}\partial f=0$, the Hopf differential is holomorphic. Thus
\[
 \deg K^2=-4\ \Longrightarrow\ (f_z\cdot f_z)\,dz^2=0 .
\]
The zeros of $\partial f$ are isolated (see also \cite{su} for $\dim M\ge3$). At a zero $p$ of order $b_p$ write $\partial f=z^{b_p}e\,dz$ with $e$ holomorphic and $e(0)\ne0$. Then $T\coloneqq\C e$ extends the tangent line and Lemma~\ref{hol:duality} gives
\[
 \deg(K\otimes T)=b,\qquad \deg T=b+2 .\qedhere
\]
\end{proof}

Write $N^\C\coloneqq(T\oplus\bar T)^\perp$ and let $\bp_T$ be the $(0,1)$ part of the induced connection on $T$. We take $\Ind_A$ and $\Nul_A$ on sections of the extended real normal bundle $N$.

For $f$ as in Lemma~\ref{lem:hopf} and a real field $V=s+Z+\bar Z$ with $s\in\Gamma(N)$ and $Z\in\Gamma(T)$, the second variation formula of Ejiri and Micallef \cite{em} gives
\begin{equation}\label{eq:em-hessian}
 \operatorname{Hess}_f E(V,V)=\operatorname{Hess}_f A(s,s)
       +4\bigl\|(D^{0,1}s)_T+\bp_T Z\bigr\|_{L^2}^2 .
\end{equation}
Here $|d\bar z|_h^2\,dA_h=2\,dx\,dy$ for $z=x+\mathrm i y$.

\begin{lemma}\label{lem:area-comparison}
If the branched conformal minimal immersion $f:S^2\to M$ has total branching order $b$, then
\[
 \Ind_A(f)=\Ind_E(f),\qquad \Nul_E(f)-\Nul_A(f)=2(b+3).
\]
\end{lemma}
\begin{proof}
By Lemma~\ref{lem:hopf}, $\deg(K\otimes T^*)=-b-4<0$. Lemmas~\ref{lem:hodge} and~\ref{hol:duality} give
\[
 \ker\bp_T^*=0,\qquad \im\bp_T=\Omega^{0,1}(T),\qquad \dim_\C\ker\bp_T=b+3 .
\]
For each $s\in\Gamma(N)$ take the unique $Z_s\perp\ker\bp_T$ with $\bp_T Z_s=-(D^{0,1}s)_T$. The real-linear isomorphism $(s,Z)\mapsto(s,Z_s+Z)$ reduces \eqref{eq:em-hessian} to
\[
 V=s+(Z_s+Z)+\overline{Z_s+Z},\qquad
 \operatorname{Hess}_f E(V,V)=\operatorname{Hess}_f A(s,s)+4\|\bp_T Z\|_{L^2}^2 .
\]
On $\Gamma(T)$ the last term has index zero and real nullity $2\dim_\C\ker\bp_T=2(b+3)$.
\end{proof}

The six infinitesimal conformal reparametrizations come from holomorphic vector fields on $S^2$. The additional $2b$ real directions arise by allowing these vector fields to have poles at the branch points. Indeed,~locally
\[
 Z=a e=df(a z^{-b_p}\partial_z)\quad(z\ne0),\qquad
 \bp_T Z=0\ \Longleftrightarrow\ \bp a=0 .
\]

For linearly full branched minimal two-spheres in $S^{2m}(1)$ with $m\geq2$, Ball and Madnick \cite{bm-general} obtained two-sided bounds for $\Ind_A$ and $\Nul_A$. For the same class of maps, Maeda \cite{maeda} obtained exact formulas for the indices and nullities of both energy and area. The following identity for $\Ind_A+\tfrac12\Nul_A$ holds for all symmetric spaces of compact type.

\begin{corollary}\label{cor:area}
Let $f:(S^2,h)\to M$ be a nonconstant branched conformal minimal immersion of total branching order $b$, with $M$ as in Theorem~\ref{thm:identity}. Then
\begin{equation}\label{eq:area}
 \Ind_A(f)+\tfrac12\Nul_A(f)
 =\frac{\dim M}{2}-3-b+\frac1{4\pi}\int_{S^2}\tr_h(f^*\Ric_M)\,dA_h .
\end{equation}
If $\Ric_M=\lambda g_M$ and $\Area(f)$ counts area with multiplicity, then
\begin{equation}\label{eq:einstein}
 \Ind_A(f)+\tfrac12\Nul_A(f)=\frac{\dim M}{2}-3-b+\frac{\lambda\Area(f)}{2\pi}.
\end{equation}
\end{corollary}
\begin{proof}
By Lemma~\ref{lem:area-comparison} we subtract $b+3$ from \eqref{eq:energy}. In the Einstein case the integral in \eqref{eq:area} equals
\[
 2\lambda E(f)=2\lambda\Area(f).\qedhere
\]
\end{proof}

For unbranched two-spheres of constant Gauss curvature $K$, substituting $\Area(f)=4\pi/K$ in \eqref{eq:einstein} recovers the weighted sums in $S^n$, $\CP^n$, $Q_n$ and $\HP^n$ \cite{bm,cui,chy,chyhp} with the normalizations of \cite{besse,klein} and the metric in~\cite{cui} rescaled to holomorphic sectional curvature $4$.

\subsection{Standard inclusions and the spectral index}\label{subsec:inclusions}

The area Hessian acts on $N\subset f^*TM$. We now study $f^*N_\iota$ for arbitrary harmonic maps into $M$. For the equator and the two projective hyperplanes, take
\[
 (\mathbb F,M,\widehat M)\in
 \bigl\{(\R,S^n(1),S^{n+1}(1)),\ (\C,\CP^n,\CP^{n+1}),\ (\mathbb H,\HP^n,\HP^{n+1})\bigr\}.
\]
Take $n\ge2$ for spheres and $n\ge1$ otherwise. We normalize the holomorphic and quaternionic sectional curvatures to $4$. In each case
\[
 \rank_{\mathbb F}N_\iota=1,\qquad r\coloneqq\dim_\R\mathbb F=\rank_\R N_\iota .
\]

\begin{proposition}\label{prop:standard-inclusions}
Let $\iota:M\hookrightarrow\widehat M$ be one of the standard inclusions above and $f:(\Sigma,h)\to M$ a harmonic map from a closed Riemann surface. Write $D$, $\widehat D$ and $D^\perp$ for the pullback connections on $f^*TM$, $(\iota\circ f)^*T\widehat M$ and $f^*N_\iota$, respectively.~Then
\begin{equation}\label{eq:standard-normal}
 J_{\iota\circ f}=J_f\oplus J^\perp,\qquad
 J^\perp\coloneqq(D^\perp)^*D^\perp-|df|_h^2 .
\end{equation}
The operator $J^\perp$ is right $\mathbb F$-linear. Let $n_-$ and $n_0$ be the dimensions over $\mathbb F$ of its negative spectral subspace and its kernel, respectively. If $f$ and $\iota\circ f$ have finite uniton number, then
\begin{equation}\label{eq:standard-period}
 n_-+\tfrac12 n_0=\frac{E(f)}{2\pi}+\frac{\chi(\Sigma)}4
 +\frac{\sigma_{\iota\circ f}-\sigma_f}{2r}.
\end{equation}
In particular, for every harmonic two-sphere,
\begin{equation}\label{eq:standard-sphere}
 2n_-+n_0=1+\frac{E(f)}{\pi}.
\end{equation}
\end{proposition}

\begin{lemma}\label{lem:mixed-curvature}
For $X\in TM$ and $Y\in N_\iota$,
\[
 R^{\widehat M}(Y,X)X=|X|^2Y,\qquad
 \iota^*\Ric_{\widehat M}-\Ric_{M}=r\,g_{M}.
\]
\end{lemma}
\begin{proof}
For a row $X$ put $A_X\coloneqq\left(\begin{smallmatrix}0&X\\-X^*&0\end{smallmatrix}\right)$. For $X$ tangent and $Y$ normal, $XY^*=YX^*=0$. Thus by Lemma~\ref{frame:bracket},
\[
 [A_Y,A_X]=\begin{pmatrix}0&0\\0&X^*Y-Y^*X\end{pmatrix},\qquad
 R(Y,X)X=X(X^*Y-Y^*X)=|X|^2Y .
\]
Since $\iota$ is totally geodesic, taking the trace over a real orthonormal frame $(\nu_\alpha)$ of $N_\iota$ gives
\[
 (\iota^*\Ric_{\widehat M}-\Ric_{M})(X,X)
 =\sum_{\alpha=1}^r\langle R(\nu_\alpha,X)X,\nu_\alpha\rangle=r|X|^2 .\qedhere
\]
\end{proof}

\begin{proof}[Proof of Proposition~\ref{prop:standard-inclusions}]
Since $\iota$ is totally geodesic, $F\coloneqq\iota\circ f$ is harmonic. Let $u$ be the position vector of $F$ in the spherical case or a local unit lift of $F$ in the projective cases. Complete $u$ and the constant row $e\coloneqq e_{n+2}$ to a local adapted orthonormal row frame
\[
 U=\begin{pmatrix}u\\ V\\ e\end{pmatrix},\qquad
 dU\,U^*=\begin{pmatrix}\omega&\beta&0\\ -\beta^*&\psi&0\\ 0&0&0\end{pmatrix},
 \qquad \omega\coloneqq du\,u^*,\quad \beta\coloneqq du\,V^*,\quad \psi\coloneqq dV\,V^* .
\]
For $Z=(X,y)$ with normal component $y$, Lemma~\ref{frame:bracket} identifies $\widehat D Z$ with the upper right $1\times(n+1)$ block of $U\,d(U^*A_ZU)U^*=dA_Z-[dU\,U^*,A_Z]$. Thus
\[
 \widehat D Z=dZ-\omega Z+Z\operatorname{diag}(\psi,0)
 =(dX-\omega X+X\psi,\,dy-\omega y)=(DX,D^\perp y).
\]
In the projective cases, changing the lift to $u'=au$ gives $y'=ay$, so $y'q=a(yq)$ makes right multiplication independent of the lift. Hence
\[
 \widehat D=D\oplus D^\perp,\qquad D^\perp(yq)=d(yq)-\omega(yq)=(D^\perp y)q\quad(q\in\mathbb F\text{ constant}).
\]
By Lemma~\ref{lem:mixed-curvature}, $\sum_j R^{\widehat M}(Y,df(e_j))df(e_j)=|df|_h^2Y$ for $Y\in\Gamma(f^*N_\iota)$. Thus \eqref{eq:classical-jacobi} gives \eqref{eq:standard-normal} with $J^\perp$ right $\mathbb F$-linear, and
\[
 \Ind_E(F)-\Ind_E(f)=rn_-,\qquad \Nul_E(F)-\Nul_E(f)=rn_0 .
\]
If both maps have finite uniton number, subtracting \eqref{eq:main-identity} for $f$ from that for $F$ and using Lemma~\ref{lem:mixed-curvature} gives
\[
 r\bigl(n_-+\tfrac12 n_0\bigr)
 =\frac{rE(f)}{2\pi}+\frac{r\chi(\Sigma)}4+\tfrac12(\sigma_F-\sigma_f).
\]
Dividing by $r$ gives \eqref{eq:standard-period}. On $S^2$, Lemma~\ref{frame:sphere} applies to both maps and both period spaces vanish, giving~\eqref{eq:standard-sphere}.
\end{proof}

For the equatorial inclusion $\iota:S^n(1)\hookrightarrow S^{n+1}(1)$, the unit normal $e\coloneqq e_{n+2}$ is parallel. Hence \mbox{$D^\perp(ue)=du\,e$} for $u\in C^\infty(\Sigma,\R)$. For a harmonic map $x:\Sigma\to S^n(1)$, \eqref{eq:standard-normal} reduces to
\begin{equation}\label{eq:equatorial-normal}
 J_{\iota\circ x}=J_x\oplus L_x,\qquad L_x\coloneqq\Delta_h-|dx|_h^2,\qquad \Delta_h\coloneqq d_h^*d.
\end{equation}
Since $\Delta_h x=|dx|_h^2x$, the coordinate functions $x_1,\ldots,x_{n+1}$ lie in $\ker_\R L_x$ and are linearly independent if $x$ is linearly full.

For a branched conformal minimal immersion set $h_x\coloneqq\tfrac12|dx|_h^2h$. Conformal invariance of the Dirichlet~integral~gives
\[
 \int_\Sigma\bigl(|du|_h^2-|dx|_h^2u^2\bigr)\,dA_h
 =\int_\Sigma\bigl(|du|_{h_x}^2-2u^2\bigr)\,dA_{h_x}.
\]

\begin{lemma}\label{lem:spectral-comparison}
Let $x:(\Sigma,h)\to S^n(1)$ be a branched conformal minimal immersion of a closed Riemann surface. Take the Friedrichs extension of $\Delta_{h_x}$ at the branch points. By the spectral comparison in Karpukhin \cite{kar}, the negative index and nullity of $L_x$ equal, respectively, the number $i_x$ of eigenvalues of $\Delta_{h_x}$ below $2$, counted with multiplicity, and the multiplicity $n_x$ of $2$.
\end{lemma}

By \eqref{eq:equatorial-normal} and Lemma~\ref{lem:spectral-comparison}, $(n_-,n_0)=(i_x,n_x)$ for the equator. If $\iota\circ x$ has finite uniton number, so does $x$ by Lemma~\ref{lem:equator-blocks}. Thus \eqref{eq:standard-period} with $r=1$ gives \eqref{eq:equator-period} in every dimension.

Ejiri posed the spectral index problem in 1994 for holomorphic maps between two-spheres \cite{ejiri94}. In 1998 Ejiri~\cite{ejiri} asked whether, for a linearly full branched minimal two-sphere of area $4\pi d$ in $S^{2m}(1)$, $n_x=2m+1+2\nu$ implies $i_x=2d-m-\nu$. He proved the formula for $m=2$ and $n_x=5$.

\begin{proof}[Proof of Theorem~\ref{thm:ejiri}]
Lemma~\ref{lem:spectral-comparison} and \eqref{eq:standard-sphere} give \eqref{eq:ejiri-answer} in the form
\[
 2i_x+n_x=1+\frac{E(x)}{\pi}=4d+1,\qquad
 n_x=2m+1+2\nu\ \Longrightarrow\ i_x=2d-m-\nu .\qedhere
\]
\end{proof}

\begin{remark}\label{rem:kar-bound}
By \eqref{eq:ejiri-answer}, Karpukhin's bound~\cite{kar} $i_x\ge 2d-n_x+2$ is attained if and only if $n_x=3$.
\end{remark}

\subsection{The normal period form of the equatorial inclusion}\label{subsec:equator-form}

Formula \eqref{eq:equator-period} gives the weighted sum $i_x+\tfrac12 n_x$. To separate the two counts by \eqref{eq:period-counts}, we determine $R$, \mbox{$\rank_\C E_+$}~and $\deg B$ on the normal summand.

\begin{lemma}\label{lem:equator-blocks}
Let $x:\Sigma\to S^n(1)$ be harmonic. For $\iota:S^n(1)\hookrightarrow S^{n+1}(1)$ and $e\coloneqq e_{n+2}$ the fixed and moving~splittings~are
\[
 \mathfrak{so}(n+2)^\C=\mathfrak{so}(n+1)^\C\oplus(\C^{n+1}\wedge e),
 \qquad \mathfrak m_{\iota\circ x}^\C=\mathfrak m_x^\C\oplus(\C x\wedge e).
\]
With the same base point, the normalized frames satisfy $\Phi_{\iota\circ x}|_{\mathfrak{so}(n+1)^\C}=\Phi_x$. Thus $x$ has finite uniton number whenever $\iota\circ x$ does. Under $v\wedge e\mapsto v$, the connections on the normal summand satisfy, for $v\perp x$,
\[
 D(ux+v)=x\,du+P_{x^\perp}\,dv,\qquad
 \nabla_z^\lambda=D_z+\lambda A,\qquad A(ux+v)\coloneqq u x_z-(x_z\cdot v)x .
\]
For an equatorial inclusion $S^n(1)\hookrightarrow S^N(1)$, $N>n$, there are $N-n$ identical normal summands. If $\iota\circ x$ has finite uniton number, so does $x$ composed with any such inclusion. For every holomorphic map $x:\Sigma\to S^2(1)$ and every equatorial inclusion $\iota:S^2(1)\hookrightarrow S^N(1)$ with $N\ge3$, the map $\iota\circ x$ has finite uniton number.
\end{lemma}
\begin{proof}
With the inner product $-\tfrac12\tr(AB)$, $V\mapsto x\wedge V$ is isometric on $x^\perp$. Separating the last row and column gives the splittings. On the first summand the associated connection is that of $x$, so the normalized frames agree by uniqueness. On the normal summand, projection onto $\C x$ and $x^\perp\otimes\C$ gives $D$ by Lemma~\ref{frame:bracket}. Since $x\cdot\partial_z v=-x_z\cdot v$, we~have~\mbox{$\partial_z-D_z=A$}, so Lemma~\ref{lem:flat} gives $\nabla_z^\lambda$. Each additional coordinate gives a copy of this summand, and the normalized frame on $\mathfrak{so}(N-n)^\C$ is the identity.

For $n=2$, interchanging the roles of $\C x$ and $x^\perp\otimes\C$ preserves $D$ and $d-D$. For nonconstant holomorphic $x$, both summands therefore have the Laurent frame $T$ of Lemma~\ref{ex:torus-periods}. By Lemma~\ref{lem:invariance} we may omit the fixed factor $T_{p_*}^{-1}$. Writing $L\coloneqq x^*T^{1,0}S^2$, we obtain
\[
 E_0^{\mathrm{tan}}=T(x^\perp\otimes\C)=\lambda\bar L\oplus\lambda^{-1}L,\qquad
 E_0^{\mathrm{nor}}=T(\C x)=\C x .
\]
For constant $x$ the normalized frame is the identity.
\end{proof}

To identify $E_+$ we extend the span of the pure $z$-derivatives across the points where its rank drops.

\begin{lemma}\label{lem:sphere-derivatives}
Let $x:\Sigma\to S^{2m}(1)$ be a linearly full branched minimal immersion of a closed connected Riemann surface. Suppose $\iota\circ x$ has finite uniton number. Put
\[
 W_j\coloneqq (x_z\wedge x_{zz}\wedge\cdots\wedge\partial_z^j x)(dz)^{j(j+1)/2}.
\]
The span of $x_z,\ldots,\partial_z^m x$ extends across the zeros of $W_m$ to a $D$-parallel isotropic bundle $\mathcal V$ of rank $m$, with
\[
 \C^{2m+1}=\C x\oplus\mathcal V\oplus\overline{\mathcal V},\qquad
 0\ne W_m\in H^0(\Sigma,K^{m(m+1)/2}\otimes\det\mathcal V).
\]
\end{lemma}
\begin{proof}
On a coordinate disc put $b_j\coloneqq x_z\cdot D_z^j x_z$ for $j\ge0$. Suppose $s$ is the least index with $b_s\not\equiv0$. On the normal summand, Lemma~\ref{lem:equator-blocks} and the product rule give, for any smooth function $u$,
\[
 A D_z^j A(ux)=-\sum_{k=0}^j\binom jk(\partial_z^{j-k}u)b_kx
 =\begin{cases}0&j<s,\\-u b_s x&j=s.\end{cases}
\]
For $r\ge1$, consider a term with $2r$ factors $A$ in the expansion of $(D_z+\lambda A)^{r(s+2)}x$. Pair these factors consecutively from the right. Since $D_z$ preserves the radial and tangential summands, each pair needs at least $s$ intervening factors $D_z$ to give a nonzero term. This accounts for all $rs$ such factors. Hence the coefficient of $\lambda^{2r}$ is
\[
 (A D_z^s A)^r x=(-b_s)^r x .
\]
Let $\Phi$ be the normalized frame of $\iota\circ x$ restricted to the normal summand. By Lemma~\ref{lem:flat} and Definition~\ref{def:uniton},
\[
 (D_z+\lambda A)^n x=\Phi^{-1}\partial_z^n(\Phi x),\qquad \Phi^{-1}=\Phi^T ,
\]
so the Laurent powers lie between $-2N$ and $2N$ for every $n$, where $N$ bounds the Laurent degree of $\Phi$. Taking $r>N$ gives a contradiction. Thus all $b_j$ vanish.
Since $\partial_z(D_z^j x_z)$ has radial component $-b_jx=0$, induction gives
\[
 \partial_z^{j+1}x=D_z^j x_z,\qquad x_z\cdot\partial_z^{j+1}x=0\quad(j\ge0).
\]
Successive differentiation gives $\partial_z^i x\cdot\partial_z^j x=0$ for all $i,j\ge1$.

A change of coordinate acts triangularly on the derivatives, so $W_j$ is a section of $K^{j(j+1)/2}\otimes\bigwedge^j(x^\perp\otimes\C)$. The harmonic map equation gives
\[
 x_{z\bar z}=-|x_z|^2x
 \ \Longrightarrow\
 D_{\bar z}\partial_z^j x\in\operatorname{span}_\C\{\partial_z^i x:1\le i<j\}
 \ \Longrightarrow\ D^{0,1}W_j=0 .
\]
Put $j_0\coloneqq\max\{j:W_j\not\equiv0\}$. At each zero of $W_{j_0}$, divide its components in a local holomorphic frame by their common vanishing factor. The resulting wedge is nonzero and remains decomposable by continuity. It defines the extension~of~$\mathcal V$.

Off these zeros, $W_{j_0+1}=0$ and the harmonic map equation give
\[
 \partial\mathcal V\subset\mathcal V,\qquad
 \bp\mathcal V\subset\C x\oplus\mathcal V .
\]
These inclusions extend by continuity. Thus $D$ preserves $\mathcal V$ and $W_{j_0}$ is holomorphic in $K^{j_0(j_0+1)/2}\otimes\det\mathcal V$.

Since $x_z\in\mathcal V$, the sum $\C x\oplus\mathcal V\oplus\overline{\mathcal V}$ is preserved by $d$. This fixed subspace contains $x(\Sigma)$, so linear fullness gives $\C^{2m+1}=\C x\oplus\mathcal V\oplus\overline{\mathcal V}$ and $j_0=m$.
\end{proof}

\begin{proposition}\label{prop:normal-estimate}
Under the hypotheses of Lemma~\ref{lem:sphere-derivatives}, let $g$ be the genus of $\Sigma$. The normal period space has complex dimension $(2m+1)g$ and its form has signature $\sigma_{\iota\circ x}-\sigma_x$. With $p_-,p_0$ and $k$ as in Proposition~\ref{prop:representatives} for the normal~summand,
\begin{equation}\label{eq:normal-counts}
 \frac{\Area(x)}{2\pi}+m(g-1)-i_x=p_-+p_0+k,\qquad
 n_x-(2m+1)=p_0+2k .
\end{equation}
Consequently,
\[
 i_x+\tfrac12(n_x-2m-1)\le\frac{\Area(x)}{2\pi}+m(g-1),
\]
with equality precisely when the normal period form is positive definite. The index $i_x$ attains the same bound precisely when the normal period form is positive definite and the normal period map is injective.
\end{proposition}

Before proving Proposition~\ref{prop:normal-estimate}, we apply it to the Veronese maps to obtain the following corollary.

\begin{corollary}\label{cor:higher-levels}
Let $x:\Sigma\to S^2(1)$ be a meromorphic map of degree $d>0$ from a closed connected Riemann surface of genus $g$. For each integer $m\ge1$, let $i_m$ and $n_m$ count, with multiplicity, the eigenvalues of the Friedrichs Laplacian $\Delta_{h_x}$ below and at $m(m+1)$, respectively. For the standard Veronese map $V_m:S^2(1)\to S^{2m}(1)$ \cite{calabi}, put $F_m\coloneqq V_m\circ x$.~Then
\[
 i_m+\tfrac12 n_m=m(m+1)d+\tfrac{1-g}{2}+\tfrac12(\sigma_{\iota\circ F_m}-\sigma_{F_m}),\qquad
 \left|i_m+\tfrac12 n_m-m(m+1)d-\tfrac{1-g}{2}\right|\le\left(m+\tfrac12\right)g .
\]
\end{corollary}
\begin{proof}
Since $x$ is surjective, $F_m$ is linearly full. Normalize the frames of $V_m$ and $\iota\circ V_m$ at $x(p_*)$. Their pullbacks by $x$ show that $F_m$ and $\iota\circ F_m$ have finite uniton number (Lemma~\ref{frame:sphere}). Moreover,
\[
 h_{F_m}=\tfrac{m(m+1)}2h_x,\qquad
 \Area(F_m)=2\pi m(m+1)d,\qquad
 \Delta_{h_{F_m}}=\tfrac{2}{m(m+1)}\Delta_{h_x},\qquad (i_{F_m},n_{F_m})=(i_m,n_m).
\]
The identity follows from \eqref{eq:equator-period}. By Proposition~\ref{prop:normal-estimate}, the normal period space has dimension $(2m+1)g$. Hence \mbox{$|\sigma_{\iota\circ F_m}-\sigma_{F_m}|\le(2m+1)g$}.
\end{proof}

\begin{remark}\label{rem:liu-bound}
Liu~\cite{liu} independently obtained the identity \eqref{eq:ejiri-answer} and the inequality in Corollary~\ref{cor:higher-levels}. For $m=1$, the upper estimate gives the bound in Theorem~\ref{thm:spectral-sharp}.
\end{remark}

We return to Proposition~\ref{prop:normal-estimate} by identifying $E_+$ on the normal summand with $\mathcal V$.

\begin{lemma}\label{lem:normal-frame}
\tolerance=950\relax Under the hypotheses of Lemma~\ref{lem:sphere-derivatives}, up to a fixed isometry the normal \mbox{summand satisfies}
\[
 \F=\C^{2m+1},\qquad E_0=\C x,\qquad E_+=\mathcal V,\qquad
 \mathcal D(vx)=x\,\bp v+v\,\partial x .
\]
Thus $R=2m+1$, $\rank_\C E_+=m$ and $B=\C x\oplus\mathcal V$ on this summand. Moreover,
\begin{equation}\label{eq:normal-degree}
 \deg\mathcal V=\deg B(\iota\circ x)-\deg B(x)
 =\frac{1}{4\pi}\int_\Sigma |dx|_h^2\,dA_h
 =\frac{\Area(x)}{2\pi}.
\end{equation}
For holomorphic $x:\Sigma\to S^2(1)$ we have $\mathcal V=x^*T^{1,0}S^2$.
\end{lemma}
\begin{proof}
By Lemmas~\ref{lem:equator-blocks} and~\ref{lem:sphere-derivatives}, $D$ preserves the three summands and
\[
 \overline{\mathcal V}\xrightarrow{\ A\ }\C x\xrightarrow{\ A\ }\mathcal V\xrightarrow{\ A\ }0,\qquad Ax=x_z .
\]
Using the weights $1,0,-1$ of Lemma~\ref{ex:torus-periods} with $\mathcal V$ in place of $L$, we obtain
\[
 T\coloneqq\lambda P_{\overline{\mathcal V}}+P_{\C x}+\lambda^{-1}P_{\mathcal V},\qquad
 d(Ts)=T\nabla^\lambda s,\qquad \Phi_p=T_{p_*}^{-1}T_p .
\]
By Lemma~\ref{lem:invariance} we may omit the fixed change of frame $T_{p_*}^{-1}$. Then $Tx=x$ and linear fullness give $E_0=\C x$ and $\F=\C^{2m+1}$. Since $T^{-1}|_{\mathcal V}=\lambda I$, Lemma~\ref{lem:moving-frame} yields $E_+=\mathcal V$, and \eqref{eq:projected-differential} gives $\mathcal D(vx)$. For $m=1$ and $x$ holomorphic, $\mathcal V$ is the extension of $\C x_z$.

The line $\C x$ is trivial. Subtract \eqref{eq:frame-ricci} for $x$ from the same formula for $\iota\circ x$. Lemma~\ref{lem:mixed-curvature} with $r=1$ gives~\eqref{eq:normal-degree}.
\end{proof}

\begin{proof}[Proof of Proposition~\ref{prop:normal-estimate}]
Lemma~\ref{lem:equator-blocks} and Proposition~\ref{prop:representatives} give the signature difference. Proposition~\ref{prop:jacobi-count} gives the dimension $gR$. By Lemma~\ref{lem:spectral-comparison} the normal counts are $(i_x,n_x)$. Substituting Lemma~\ref{lem:normal-frame} into \eqref{eq:period-counts} gives \eqref{eq:normal-counts}. Subtracting half the second identity from the first gives
\[
 \frac{\Area(x)}{2\pi}+m(g-1)-i_x-\tfrac12(n_x-2m-1)=p_-+\tfrac12p_0\ge0 .
\]
Equality holds if and only if $p_-=p_0=0$. By \eqref{eq:normal-counts}, $i_x$ attains the bound if and only if $p_-=p_0=k=0$.
\end{proof}

On $S^2$, \eqref{eq:normal-counts} identifies Ejiri's parameter $\nu$ with $k=\dim_\C\ker\Per$ on the normal summand.

\subsection{Harmonic maps from the real projective plane}\label{subsec:rp-two}

We use the spherical lift of a map from $\RP^2$ to compare Jacobi eigenspaces and determine the parity of \mbox{the harmonic degree.}

For integers $m\ge2$ and $p\ge0$, Li \cite{li-rp} constructed linearly full minimal immersions $\RP^2\to\RP^{2m}$ of area $[m(m+1)+4p]\pi$ for the metric of sectional curvature one. Li asked whether this list is complete. The equivariant case was settled in~\cite{li-rp}. For $m=2$, Gabdurakhmanov \cite{gab-rp} proved that the degree is odd when the target is the sphere.

Let $f$ be as in Theorem~\ref{thm:rp-two}. For the standard cover $\pi:S^2\to\RP^2$ with $h\coloneqq\pi^*h_{\RP^2}$, $\tau(p)\coloneqq-p$ is an antiholomorphic isometry. Lift $f\circ\pi$ to $x:S^2\to S^{2m}(1)$, taking $x\coloneqq f\circ\pi$ for the sphere target. By Lemma~\ref{lem:hopf},
\[
 x\circ\tau=\varepsilon x,\qquad \varepsilon=\pm1,\qquad
 \Area(x)=E(x)=2E(f)=4\pi d .
\]
Both $x$ and $\iota\circ x$ have finite uniton number by Lemma~\ref{frame:sphere}. Since $\tau$ interchanges the two types of pure derivatives, Lemmas~\ref{lem:sphere-derivatives} and~\ref{lem:normal-frame} give, also at the zeros of $W_m$,
\[
 x^\perp\otimes\C=\mathcal V\oplus\overline{\mathcal V},\qquad
 \mathcal V(\tau p)=\overline{\mathcal V(p)},\qquad \deg\mathcal V=2d .
\]

\begin{lemma}\label{lem:eigenfield-parity}
Using $x(\tau p)^\perp=x(p)^\perp$ in $\R^{2m+1}$, put $\tau^*\xi\coloneqq\xi\circ\tau$. In each real eigenspace of $J_x$ the even and odd parts under $\tau^*$ have equal dimension. In particular,
\[
 \Ind_E(f)=\tfrac12\Ind_E(x),\qquad \Nul_E(f)=\tfrac12\Nul_E(x).
\]
\end{lemma}
\begin{proof}
By Lemma~\ref{lem:sphere-derivatives}, $\mathcal V$ is $D$-parallel and isotropic, with $x_z\in\mathcal V$. Hence
\[
 \xi\in\Gamma(\mathcal V)\quad\Longrightarrow\quad
 dx\,dx^*\xi=|dz|_h^2(\xi\cdot x_{\bar z})x_z\in\mathcal V .
\]
By \eqref{eq:classical-jacobi}, $J_x=D^*D-|dx|_h^2\mathrm{id}+dx\,dx^*$ preserves both summands of $\mathcal V\oplus\overline{\mathcal V}$. Since $\tau$ is an isometry and $x\circ\tau=\varepsilon x$, $[J_x,\tau^*]=0$. As $\mathcal V(\tau p)=\overline{\mathcal V(p)}$, we have for each eigenvalue $\mu$
\[
 H_\mu\coloneqq\ker_\C(J_x-\mu)\cap\Gamma(\mathcal V),\qquad
 \ker_\C(J_x-\mu)=H_\mu\oplus\tau^*H_\mu .
\]
The two isomorphisms
\[
 H_\mu\xrightarrow{\ \simeq\ }\ker_\C(J_x-\mu)\cap\ker_\C(\tau^*\mp\mathrm{id}),\qquad
 \xi\longmapsto\xi\pm\tau^*\xi
\]
\pagebreak[4]
both have inverse $P_{\mathcal V}$. The even and odd spaces are complexifications, so their real counterparts have equal dimension.
Fields along $f$ lift precisely to fields with $\tau^*\xi=\varepsilon\xi$. Summing over $\mu<0$ and taking $\mu=0$ proves the two identities, extending the sphere case of Karpukhin \cite{kar}.
\end{proof}

\begin{proof}[Proof of Theorem~\ref{thm:rp-two}]
By Lemma~\ref{lem:eigenfield-parity} and \eqref{eq:energy},
\[
 \Ind_E(f)+\tfrac12\Nul_E(f)=\tfrac m2+(2m-1)d .
\]

Set $a\coloneqq m(m+1)/2$. By Lemma~\ref{lem:sphere-derivatives},
\[
 \sum_{p\in S^2}\operatorname{ord}_p W_m
 =\deg(K^a\otimes\det\mathcal V)=2(d-a)\ge0 .
\]
This gives the Calabi--Barbosa bound $d\ge a$ \cite{calabi,barbosa}. To determine the parity of $d-a$ we compute a winding number along the equator.

Take a unitary frame $V$ of $\mathcal V$ over the closed northern hemisphere and orient the equator as its boundary, with $\tau(\theta)=\theta+\pi$. Since $\mathrm U(m)$ is connected, choose a unitary frame $W$ on the first semicircle joining $V(0)$ to $\overline{V(0)}$. Put
\[
 W(\theta+\pi)\coloneqq\overline{W(\theta)},\qquad U(\theta)\coloneqq W(\theta)V(\theta)^*,\qquad W(\theta)=U(\theta)V(\theta).
\]
We compute the homotopy class of the real frame determined by $x,W$ in two ways. First, the southern frame $\overline{V\circ\tau}$~satisfies
\[
 \overline{V(\theta+\pi)}=G(\theta)V(\theta),\qquad
 G(\theta)\coloneqq\overline{U(\theta+\pi)}^{-1}U(\theta),\qquad
 \det G(\theta)=\det U(\theta+\pi)\det U(\theta).
\]
Stokes' theorem applied to the connection traces on the two hemispheres gives
\[
 2d=\deg\mathcal V=\operatorname{wind}\det G=2\operatorname{wind}\det U .
\]
Choose the ambient orientation so that the real orthonormal frame
\[
 R_W\coloneqq\begin{pmatrix}x\\ \sqrt2\operatorname{Re}W\\ -\sqrt2\operatorname{Im}W\end{pmatrix}
\]
is positive. Since $R_V$ extends over the hemisphere, $[R_W]$ is the image of $[U]$ under realification. A generator of $\pi_1(\mathrm U(m))$ acts by one full rotation in a real two-plane. Thus
\[
 \pi_1(\mathrm U(m))\simeq\mathbb Z
 \longrightarrow\pi_1(\mathrm{SO}(2m+1))\simeq\mathbb Z/2,\qquad
 [U]\longmapsto [R_W]\equiv\operatorname{wind}\det U\equiv d\pmod2 .
\]

On the other hand, the antipodal symmetry gives
\[
 R_W(\theta+\pi)=A R_W(\theta),\qquad
 A\coloneqq\operatorname{diag}(\varepsilon,I_m,-I_m),\qquad
 1=\det A=\varepsilon(-1)^m .
\]
For a sphere target, $m$ is even, as shown by Ejiri~\cite{ejiri86}. The negative eigenspace of $A$ has dimension $2\ell$ with $\ell\coloneqq\lceil m/2\rceil$. Split it into $\ell$ orthogonal two-planes. Let $P(\theta)$ rotate each through $\theta$ and fix their orthogonal complement. Then
\[
 P(\theta+\pi)=A P(\theta)
 \quad\Longrightarrow\quad (P^{-1}R_W)(\theta+\pi)=(P^{-1}R_W)(\theta).
\]
The latter loop represents twice the same class in $\mathbb Z/2$, hence zero. We conclude that
\[
 d\equiv[R_W]\equiv[P]\equiv\ell\equiv a\pmod2,\qquad
 d=a+2p,\quad p\in\mathbb Z_{\ge0}.
\]
Li's construction \cite{li-rp} realizes every such degree in $\RP^{2m}$. For even $m$ the lifts satisfy $\varepsilon=1$ and descend to immersions of $\RP^2$ into $S^{2m}(1)$.
\end{proof}

For a linearly full harmonic map $f:\RP^2\to S^{4r}(1)$, \eqref{eq:rp-energy} answers Karpukhin's parity question \cite{kar}.
\[
 m=2r\quad\Longrightarrow\quad d=r(2r+1)+2p\equiv r\pmod 2 .
\]

\section{Spectral bounds and rigidity for meromorphic maps}\label{sec:meromorphic}

Let $x:\Sigma\to S^2(1)$ be a meromorphic map of degree $d>0$ on a closed Riemann surface of genus $g$. Then $x$ is surjective and hence linearly full. Unless otherwise specified, $\iota$ denotes the equatorial inclusion $S^2(1)\hookrightarrow S^3(1)$. By Lemma~\ref{lem:equator-blocks}, $\iota\circ x$ has finite uniton number. Taking $m=1$ and $\Area(x)=4\pi d$ in~\eqref{eq:normal-counts}~gives
\begin{equation}\label{eq:spectral-defect}
 2d+g-1-i_x=p_-+p_0+k,\qquad n_x-3=p_0+2k .
\end{equation}
Here $p_-,p_0$ are the negative index and nullity of the normal period form, and $k$ is the complex dimension of the kernel of the normal period map.

In genus zero $p_-=p_0=0$, so $i_x\le 2d-1$ and the extra nullity is $2k$. In positive genus $p_0$ can also contribute. Examples~\ref{ex:scale} and~\ref{ex:cubic} illustrate these two sources of extra nullity. Montiel and Ros \cite{mr} asked whether the same index bound holds in every genus and what conditions on $x$ allow $n_x>3$.

Nayatani \cite{nay} found degree-three maps on a torus with $i_x=6=2d+g-1>2d-1$. Sarenhu \cite{saren} extended this calculation to a family of tori. The calculations of Nayatani~\cite{nay92} and Morabito~\cite{morabito} show that suitable dilations of the Costa--Hoffman--Meeks Gauss maps in stereographic coordinates also give $i_x>2d-1$.

\begin{theorem}\label{thm:spectral-sharp}
Let $x:\Sigma\to S^2(1)$ be a nonconstant holomorphic map of degree $d$ from a closed connected Riemann surface of genus $g$. Then
\[
 i_x+\tfrac12(n_x-3)\le 2d+g-1 .
\]
In particular, $i_x\le 2d+g-1$. For each $g\ge1$ there is a surface of genus $g$ admitting maps of infinitely many degrees~$d$~for~which
\[
 i_x=2d+g-1,\qquad n_x=3 .
\]
\end{theorem}

\begin{proof}[Proof of the bound in Theorem~\ref{thm:spectral-sharp}]
By \eqref{eq:spectral-defect}, $2d+g-1-i_x-\tfrac12(n_x-3)=p_-+\tfrac12p_0\ge0$.
\end{proof}

In Section~\ref{subsec:sharpness} we attain $i_x=2d+g-1$ at the scale fixed by the real period condition~\eqref{eq:cyclic-period}. This choice allows us to realize the extremal maps as Gauss maps in Section~\ref{subsec:realization}.

\subsection{The normal period form}\label{subsec:gauss-form}

Let $G$ denote the stereographic coordinate of $x$. We write
\[
 G\coloneqq\frac{x_1+\mathrm i x_2}{1-x_3},\qquad
 x=\frac{(2\operatorname{Re}G,2\operatorname{Im}G,|G|^2-1)}{1+|G|^2},
 \qquad Z\coloneqq\tfrac12\bigl(G^{-1}-G,\mathrm i(G^{-1}+G),2\bigr).
\]
\begin{lemma}\label{lem:gauss-frame}
For $e_3\coloneqq(0,0,1)$ we have $x\cdot Z=Z\cdot Z=0$ and
\begin{equation}\label{eq:gauss-E}
 \partial x=\frac{2\bar G\,\bar Z}{(1+|G|^2)^2}\,dG,\qquad
 dZ=(x_3 Z-x)\frac{dG}{G}
   =-\mathrm i(e_3\times Z)\frac{dG}{G}.
\end{equation}
On the normal summand, including at ramification points,
\[
 E_0=\C x,\qquad E_+=\C\bar Z,\qquad \deg(\C Z)=-2d .
\]
\end{lemma}
\begin{proof}
Differentiation gives \eqref{eq:gauss-E}. The line $\C Z$ extends across the zeros and poles of $G$ with local frames $GZ$ and $-Z/G$, respectively. In a local holomorphic coordinate $u$, $x_u$ spans $\C\bar Z$ away from ramification, so Lemma~\ref{lem:normal-frame} gives $E_0$ and $E_+$. As $\C Z=\overline{E_+}$, \eqref{eq:normal-degree} gives $\deg(\C Z)=-\deg E_+=-\Area(x)/(2\pi)=-2d$.
\end{proof}

For $A,B\in\C^3$ write $A_\pm\coloneqq A_1\pm\mathrm i A_2$ and similarly for $B$. In these coordinates,
\[
 A\longleftrightarrow(A_-,A_3,A_+),\quad Z\theta\longleftrightarrow(\theta/G,\theta,-G\theta),
 \quad\bar A\longleftrightarrow(\overline{A_+},\bar A_3,\overline{A_-}),\quad 2A\cdot B=A_-B_++2A_3B_3+A_+B_- .
\]

Let $\Theta_G$ consist of the meromorphic differentials $\theta$ for which $Z\theta$ has zero residues, is holomorphic off the ramification points of $G$ and has pole order at most $b_p+1$ at each ramification point $p$ of order $b_p=\deg_p G-1$. In particular, $\theta$ is regular at the zeros and poles of $G$.

For a meromorphic differential $\omega$ with zero residues, choose a local primitive $F_p$ at each pole and disjointly supported cutoffs $\chi_p=1$ near $p$. We define the de Rham class of $\omega$ by
\[
 [\omega]\coloneqq\Bigl[\omega-\sum_p d(\chi_pF_p)\Bigr].
\]

For scalar or vector classes $A,B$, normalize the Hermitian pairing of Lemma~\ref{frame:pairing} and pull it back to $\Theta_G$ by setting
\[
 Q(A,B)\coloneqq-\frac1{4\pi}\HH(A,B),
 \qquad P_G\theta\coloneqq[Z\theta],\qquad Q_G\coloneqq P_G^*Q,\qquad \ker P_G\subseteq\ker Q_G .
\]
The minus sign compensates for the conjugation in \eqref{eq:zero-periods}. Indeed, $4\pi Q(A,A)=-\HH(A)=\HH(\bar A)$. For a differential $\nu$ with zero residues write $Q(\nu)\coloneqq Q([\nu],[\nu])$ and $Q_G(\theta)\coloneqq Q(Z\theta)$.

\begin{lemma}\label{lem:gauss-pairing}
Let $\nu$ be a scalar or vector meromorphic differential with zero residues. Choose cycles $\alpha_j,\beta_j$ avoiding its poles and representing a symplectic basis of $H_1(\Sigma,\mathbb Z)$ with $\alpha_j\cdot\beta_k=\delta_{jk}$. Then
\[
 Q(\nu)=\frac{1}{2\pi}\sum_{j=1}^g\operatorname{Im}\left(
 \overline{\int_{\alpha_j}\nu}\cdot\int_{\beta_j}\nu\right).
\]
For $\theta\in\Theta_G$ we have
\begin{equation}\label{eq:gauss-N}
 2Q_G(\theta)=Q(\theta/G)+2Q(\theta)+Q(G\theta).
\end{equation}
\end{lemma}
\begin{proof}
The first formula follows from \eqref{eq:period-sum}. Applying it to $Z\theta$ and using $2A\cdot\bar A=|A_-|^2+2|A_3|^2+|A_+|^2$ gives~\eqref{eq:gauss-N}.
\end{proof}
For $\nu=Z\theta$ this pairs the translation periods of $\operatorname{Re}\int Z\theta$ with those of its conjugate $\operatorname{Im}\int Z\theta$.

To identify the normal period map in \eqref{eq:zero-periods}, we eliminate the $\C x$-component of a closed representative by adding an exact form. On the regular set of $x$, in a holomorphic coordinate $u$, put
\[
 Y\coloneqq\frac{x_{\bar u}}{x_u\cdot x_{\bar u}}=\frac{GZ}{G_u}.
\]

\begin{lemma}\label{lem:period-correction}
For closed $\xi\in\overline{\X}$ in the normal summand, write $x\cdot\xi=a\,du$. Then
\begin{equation}\label{eq:choe-correct}
 Z\theta\coloneqq\xi+d(aY)
\end{equation}
defines a differential $\theta$ that is unchanged when $\xi$ is replaced by $\xi+dU$ with $U\in\Gamma(\overline{E_+})$. The map $\xi\mapsto\theta$ induces an isomorphism from the normal summand of the domain in \eqref{eq:zero-periods} onto $\Theta_G$. Under this isomorphism $\Per(\xi)=P_G\theta$.
\end{lemma}
\begin{proof}
In the two standard charts of $S^2$ use the local holomorphic frames $R$ of $\overline{E_+}$ given by
\[
 (s,R)\coloneqq(G,GZ)\quad\text{or}\quad (1/G,-Z/G),\qquad Y=R/s_u\quad(s_u\ne0).
\]
In either chart $R$ is polynomial in $s$. Since $R\cdot dR=0$ and $\{w\in\C^3:w\cdot R=0\}=\C x\oplus\C R$, \eqref{eq:gauss-E} gives
\[
 dR\in\Omega^{1,0}(\C x\oplus\C R),\qquad x\cdot dR=-ds .
\]
On the regular set, $\xi$ takes values in $\C x\oplus\C R$. The unique correction eliminating the $\C x$ component is determined by
\[
 x\cdot\bigl(\xi+d(cR)\bigr)=x\cdot\xi-c\,ds=0
 \quad\Longleftrightarrow\quad cR=\frac{x\cdot\xi}{ds}R=aY .
\]
By uniqueness the correction is intrinsic, and adding $d(bR)$ to $\xi$ replaces $c$ by $c-b$. Write $\xi+d(cR)=R\eta$. Then
\[
 0=x\cdot d(R\eta)=-ds\wedge\eta .
\]
Thus $R\eta$ is a closed $(1,0)$-form wherever $ds\ne0$, hence holomorphic there. Write $R\eta=Z\theta$, with $\theta$ its third component. At a ramification point $p$ of order $b_p$, choose $u$ centered at $p$ and write $s_u=u^{b_p}h$ with $h(p)\ne0$. Then $dR=O(u^{b_p})\,du$ and $cR=u^{-b_p}H$ with $H\coloneqq aR/h$ smooth. Hence
\[
 d(cR)=u^{-b_p}dH-b_pu^{-b_p-1}H\,du,\qquad
 \lim_{u\to0}u^{b_p+1}\frac{Z\theta}{du}=-b_p\,\frac{a(p)R(p)}{h(p)} .
\]
Thus $Z\theta$ has pole order at most $b_p+1$ and zero residue since $\oint Z\theta=\oint\xi=0$ on a small circle.

Conversely, for $\theta\in\Theta_G$ the same two frames give
\[
 Z\theta=R\beta,\qquad \beta=\theta/G\quad\text{or}\quad\beta=-G\theta .
\]
Thus $\beta$ has zero residue and its principal part is $dP$ with $P=O(u^{-b_p})$. Since $dR=O(u^{b_p})\,du$,
\[
 Z\theta-d(PR)=R(\beta-dP)-P\,dR
\]
is regular. Subtracting $d(\chi PR)$ at each pole, with $\chi=1$ near the pole, gives a smooth closed $\xi\in\overline{\X}$ since \mbox{$dR\in\Omega^{1,0}(\C x\oplus\C R)$}. By uniqueness on the punctured disc, $aY=\chi PR$ and $\xi+d(aY)=Z\theta$.

If $\theta=0$, then $aY$ extends smoothly as a local primitive of $-\xi$, so $\xi\in d\Gamma(\overline{E_+})$. Integrating \eqref{eq:choe-correct} along cycles avoiding the ramification points gives $[\xi]=[Z\theta]$.
\end{proof}

\begin{proposition}\label{prop:gauss-index}
The image $P_G\Theta_G$ is Lagrangian for the complex bilinear intersection form. With $p_+,p_-,p_0$ the positive index, negative index and nullity of the normal period form, we have
\[
 k=\dim_\C\ker P_G,\qquad \dim_\C\Theta_G=3g+k,\qquad \sign_\C Q_G=p_+-p_-=\sigma_{\iota\circ x}-\sigma_x .
\]
The map $P_G$ induces the isomorphism
\[
 \ker Q_G/\ker P_G\xrightarrow{\ \simeq\ }\ker(Q|_{P_G\Theta_G}),\qquad
 p_0=\dim_\C(\ker Q_G/\ker P_G).
\]
In particular, $\Ind(Q_G)=p_-$ and $\Nul(Q_G)=p_0+k$. The spectral counts satisfy
\begin{equation}\label{eq:choe-count}
 n_x-3=\Nul(Q_G)+\dim_\C\ker P_G,\qquad
 2d+g-1-i_x=\Ind(Q_G)+\Nul(Q_G) ,
\end{equation}
where $\Ind(Q_G)$ and $\Nul(Q_G)$ are the negative index and nullity of $Q_G$ over $\C$. In particular, $i_x=2d+g-1$ if and only if $Q_G$ is positive definite on $\Theta_G$.
\end{proposition}
\begin{proof}
Taking conjugates in Lemma~\ref{lem:period-correction} and using Lemma~\ref{lem:equator-blocks} gives
\[
 \Lambda_{\iota\circ x}=\Lambda_x\oplus\overline{P_G\Theta_G},\qquad
\HH(\overline{P_G\theta})=4\pi Q_G(\theta).
\]
By Propositions~\ref{prop:jacobi-count} and~\ref{prop:normal-estimate}, $P_G\Theta_G$ is Lagrangian of dimension $3g$, and $Q$ on this image has indices $p_+,p_-,p_0$. As in Proposition~\ref{prop:representatives}, pullback preserves the positive and negative indices and adds $k$ to the nullity, since
\[
 \ker Q_G=P_G^{-1}\bigl(\ker(Q|_{P_G\Theta_G})\bigr).
\]
This gives the isomorphism, and \eqref{eq:spectral-defect} gives \eqref{eq:choe-count}.
\end{proof}

The extra nullity $n_x-3=p_0+2k$ has two sources. We first examine how they behave under M\"obius transformations and then relate them to normal Jacobi fields.

\begin{lemma}\label{lem:mobius-periods}
For a M\"obius transformation $F$, put $\widehat G\coloneqq F(G)$. The ramification divisor is unchanged, and the isomorphism $\Theta_G\to\Theta_{\widehat G}$ given by $\theta\mapsto\widehat\theta$ satisfies
\[
 \widehat\theta\coloneqq\frac{F(G)}{GF'(G)}\,\theta,\qquad
 Z(\widehat G)\widehat\theta=Z(G)\theta R_F,\qquad
 P_{\widehat G}\widehat\theta=(P_G\theta)R_F ,
\]
where $R_F$ ranges over $\mathrm{SO}(3,\C)$ in standard Cartesian coordinates. In particular $\dim_\C\ker P_{\widehat G}=\dim_\C\ker P_G$.
\end{lemma}
\begin{proof}
Expanding $r(z)\coloneqq zZ(z)\leftrightarrow(1,z,-z^2)$ gives
\[
 r(F(z))=F'(z)r(z)R_F,\qquad r(z)\cdot r(w)=-\tfrac12(z-w)^2 .
\]
Since $(F(z)-F(w))^2=F'(z)F'(w)(z-w)^2$, $R_F$ preserves the bilinear dot product. Connectedness gives $\det R_F=1$.

Conversely, fix $R\in\mathrm{SO}(3,\C)$ and three distinct points $z_i\in\C$. Via the parametrization $z\mapsto\C r(z)$ of the projective null conic, triple transitivity gives a M\"obius transformation $F$ such that
\[
 r(z_i)R_F=\lambda_i r(z_i)R,\qquad \lambda_i\ne0,\quad i=1,2,3 .
\]
The $r(z_i)$ form a basis and have nonzero pairwise products, so $\lambda_i\lambda_j=1$ for $i\ne j$. Since $\det R_F=\det R=1$, all three factors equal one.

The formula for $r(F(z))$ gives the transformation law. The constant rotation preserves pole orders and zero residues of $Z\theta$, and $F^{-1}$ gives the inverse.
\end{proof}
Since $R_F$ need not be unitary, the signature may change (Example~\ref{ex:scale}).

For $\theta\in\Theta_G$, the real period condition of Montiel--Ros and Ejiri--Kotani \cite{mr,ejiri-kotani} takes the form
\[
 \operatorname{Re}P_G\theta=0
 \quad\Longleftrightarrow\quad
 \operatorname{Re}\int_\gamma(1-G^2,\mathrm i(1+G^2),2G)\,\frac{\theta}{2G}=0
 \quad(\gamma\in H_1(\Sigma,\mathbb Z)).
\]
For $v\in\ker_\R L_x$, let $\theta_v$ correspond under Lemma~\ref{lem:period-correction} to
\[
 \overline{\mathcal D(vx)}=x\,\partial v+v\,\bp x .
\]

\begin{lemma}\label{lem:normal-jacobi-periods}
The map
\[
 \ker_\R L_x/\operatorname{span}_\R\{x_1,x_2,x_3\}\ \xrightarrow{\ \simeq\ }\ \ker_\R(\operatorname{Re}P_G),
 \qquad [v]\longmapsto\theta_v
\]
is a real-linear isomorphism. For a conjugate pair $(vx,W)$,
\[
 P_G\theta_v=\overline{[\mathcal D(vx)]}=\tfrac{\mathrm i}{2}[dW],\qquad \theta_v\in\ker Q_G .
\]
\end{lemma}
\begin{proof}
Since $j_c=(x\cdot c)x$, Lemmas~\ref{period:real} and~\ref{lem:period-correction} give the isomorphism and the period identity. By Proposition~\ref{prop:jacobi-count}, $[\mathcal D(vx)]$ lies in the kernel of the normal period form. Hence, by Proposition~\ref{prop:gauss-index},
\[
 P_G\theta_v=\overline{[\mathcal D(vx)]}\in\ker(Q|_{P_G\Theta_G})
 \quad\Longrightarrow\quad\theta_v\in\ker Q_G .\qedhere
\]
\end{proof}

\begin{corollary}\label{cor:double-periods}
For every nonconstant meromorphic function $G$ on $\Sigma$,
\[
 \dim_\C\ker P_G\le\min_{a\in\CP^1}\bigl(\#G^{-1}(a)-1\bigr),
\]
where each point of the fiber is counted once. For $\theta\in\ker P_G$, write $dV=G\theta$. The differences of $V$ at the zeros of $G$ determine $\theta$, as do the differences of a primitive of $\theta/G$ at the poles of $G$.

For a holomorphic double cover,
\[
 \ker P_G=0,\qquad \dim_\C\Theta_G=3g,\qquad n_x-3=\Nul(Q_G).
\]
For such a cover and $v\in\ker_\R L_x$,
\[
 dv_p=0\ \text{at every ramification point }p
 \quad\Longleftrightarrow\quad v\in\operatorname{span}_{\R}\{x_1,x_2,x_3\}
 \quad\Longleftrightarrow\quad P_G\theta_v=0 .
\]
\end{corollary}
\begin{proof}
By Lemma~\ref{lem:mobius-periods} we may take $a=0$. Let $p_1,\ldots,p_r$ be the distinct zeros of $G$. For $\theta\in\ker P_G$ the forms $\theta/G$, $\theta$ and $G\theta$ have zero residues and periods, hence are exact.

Suppose the $V(p_i)$ coincide and subtract their common value. At a zero $p_i$ of order $m$, $\theta$ is regular, so
\[
 dV=G\theta,\qquad \operatorname{ord}_{p_i}V\ge m+1,\qquad \operatorname{ord}_{p_i}d(1/G)=-m-1 .
\]
At any other ramification point $p$ of order $b_p$, a pole of $V$ has order at most $b_p$ and is canceled by $d(1/G)$. Thus \mbox{$V\,d(1/G)=d(V/G)-\theta$} is holomorphic and exact, so $V=0$ and $\theta=0$. This gives the injection
\[
 \ker P_G\hookrightarrow\C^{r-1},\qquad \theta\longmapsto\bigl(V(p_i)-V(p_1)\bigr)_{i=2}^r .
\]
Applying Lemma~\ref{lem:mobius-periods} to $(G,\theta)\mapsto(1/G,-\theta)$ gives the assertion at the poles.

For a double cover each branch fiber consists of one point. Thus $P_G$ is injective, and the dimension formulas follow from Proposition~\ref{prop:gauss-index}.

At each ramification point $p$, apply the leading coefficient formula in the proof of Lemma~\ref{lem:period-correction} with $b_p=1$ and $a=v_u$. Since the residue vanishes and $v$ is real,
\[
 Z\theta_v\ \text{is regular at }p\quad\Longleftrightarrow\quad v_u(p)=0
 \quad\Longleftrightarrow\quad dv_p=0 .
\]
If this holds at every ramification point, $Z\theta_v$ is holomorphic on $\Sigma$. By Lemmas~\ref{frame:pairing} and~\ref{lem:normal-jacobi-periods},
\[
 0=4\pi Q_G(\theta_v)=-\HH(Z\theta_v)
 =\|Z\theta_v\|_{L^2}^2\quad\Longrightarrow\quad\theta_v=0\quad\Longrightarrow\quad v=x\cdot c\quad(c\in\R^3).
\]
Conversely, $d(x\cdot c)_p=0$ at every ramification point. Since $P_G$ is injective, $P_G\theta_v=0$ if and only if $\theta_v=0$.
\end{proof}

\begin{example}\label{ex:scale}
On the smooth compactification of $y^2=1+z^3$, let $x_c$ have stereographic coordinate $G\coloneqq cz$, $c>0$, and put $f_c\coloneqq\iota\circ x_c$. For $j=0,1,2$ set
\[
 \theta_j\coloneqq G\,\frac{z^j\,dz}{y^3},\qquad
 Z\theta_j\ \longleftrightarrow\ (1,cz,-c^2z^2)\frac{z^j\,dz}{y^3}.
\]
The only possible poles are at the four simple ramification points. Their orders are at most two since $y$ is a coordinate at each finite ramification point and
$\operatorname{ord}_\infty(z^k\,dz/y^3)=6-2k$ for $0\le k\le4$.
Oddness under $y\mapsto-y$ gives zero residues. Thus the three independent $\theta_j$ form a basis of $\Theta_G$ by Corollary~\ref{cor:double-periods}.

Put $\omega\coloneqq dz/y$. Under $(z,y)\mapsto(e^{2\pi\mathrm i/3}z,y)$, the classes $[\omega]$ and $[z\omega]$ have conjugate weights. As $g=1$, $[z\omega]$ is proportional to $\overline{[\omega]}$. Lift the two radial segments from $e^{-\pi\mathrm i/3}$ through $0$ to $e^{\pi\mathrm i/3}$ on the sheet $y(0)=1$ and return on the other sheet. On this cycle $\gamma$,
\[
 \int_\gamma z^k\omega=4\mathrm i\sin(\pi/3)\int_0^1\frac{t^k\,dt}{\sqrt{1-t^3}}\quad(k=0,1).
\]
Hence
\[
 \rho\coloneqq\frac{\int_\gamma z\omega}{\int_\gamma\omega}\in(0,1),\qquad
 [z\omega]=-\rho\,\overline{[\omega]},\qquad Q(z\omega)=-\rho^2 Q(\omega).
\]
Using $d(z^k/y)=kz^{k-1}\omega-\tfrac32z^{k+2}\,dz/y^3$ for $k=0,1,2$ and $y^2=1+z^3$, we obtain in the coordinates $(A_-,A_3,A_+)$
\[
 3\begin{pmatrix} P_G\theta_0\\ P_G\theta_1\\ P_G\theta_2\end{pmatrix}
 =
 \begin{pmatrix}
 [\omega]&-c[z\omega]&0\\
 -[z\omega]&0&-2c^2[\omega]\\
 0&2c[\omega]&-4c^2[z\omega]
 \end{pmatrix}.
\]
The two nonzero entries in each column have opposite types and are $Q$-orthogonal. By Lemma~\ref{lem:gauss-pairing}, the matrix of $Q_G$ in the basis $(3\theta_0,3\theta_1,3\theta_2)$ is
\[
 \frac{Q(\omega)}2\operatorname{diag}
 \bigl(1-2\rho^2c^2,\ 4c^4-\rho^2,\ 8c^2(1-2\rho^2c^2)\bigr),\qquad Q(\omega)>0.
\]
By Lemma~\ref{ex:torus-periods}, Proposition~\ref{prop:gauss-index} and Corollary~\ref{cor:double-periods},
\[
 \sigma_{f_c}=\sign_\C Q_G,\qquad n_{x_c}=3+\Nul(Q_G).
\]
For $c_-\coloneqq\sqrt{\rho/2}$ and $c_+\coloneqq1/(\sqrt2\,\rho)$, \eqref{eq:choe-count} now gives
\[
 \begin{array}{c|ccccc}
  &0<c<c_-&c=c_-&c_-<c<c_+&c=c_+&c>c_+\\ \hline
  \sigma_{f_c}&1&2&3&1&-1\\
  (i_{x_c},n_{x_c})&(3,3)&(3,4)&(4,3)&(2,5)&(2,3)
 \end{array}
\]
\end{example}

\begin{example}\label{ex:cubic}
Let $G\coloneqq(z^3+2)/z$ on $S^2$. Since $H^1(S^2,\C^3)=0$, we have $P_G=0$. The fiber $G^{-1}(\infty)=\{0,\infty\}$ then gives $\dim_\C\Theta_G=\dim_\C\ker P_G\le1$ by Corollary~\ref{cor:double-periods}. Set
\[
 \theta\coloneqq\frac{z(z^3+2)\,dz}{2(z^3-1)^2},\qquad
 (\theta/G,\theta,-G\theta)=-\frac16\,d\left(\frac{(1,3z^2,3z^4-12z)}{z^3-1}\right).
\]
The primitive has simple poles precisely at the four ramification points $z^3=1$ and $\infty$. Hence $\Theta_G=\C\theta$, and \eqref{eq:choe-count} recovers the values $(i_x,n_x)=(4,5)$ obtained by Montiel and Ros~\cite{mr}.
\end{example}

\leavevmode\phantomsection\label{comparison:five}In Examples~\ref{ex:scale} and~\ref{ex:cubic}, \eqref{eq:spectral-defect} gives the same nullity for different reasons,
\[
 n_x=3+p_0+2k=5,\qquad (p_0,k)=(2,0)\ \text{on the torus at }c_+,\qquad (p_0,k)=(0,1)\ \text{on }S^2 .
\]

\subsection{Extra eigenfunctions and local rigidity}\label{subsec:deformation}

Can each of these maps arise as the limit of a smooth family of linearly full minimal maps into some $S^N(1)$, $N\ge3$? Ejiri \cite{ejiri94} asked whether $n_x>3$ suffices for such a deformation. We fix the conformal structure and allow branch points.

\begin{lemma}\label{double:family}
Let $x:\Sigma\to S^2(1)$ be a holomorphic double cover with involution $\tau$ and $g\ge1$. For $g=1$ take a flat coordinate $u$ with origin at a ramification point. The real Jacobi fields along $x$ are precisely the tangent vectors at $x$ to~the~family
\[
 \varphi\circ x\circ T_b,\qquad \varphi\ \text{M\"obius},\qquad
 T_b(u)\coloneqq u+b\quad(g=1),\qquad T_b\coloneqq\mathrm{id}\quad(g\ge2).
\]
\end{lemma}
\begin{proof}
By Lemma~\ref{ex:torus-periods} the real Jacobi fields along $x$ are $s+\bar s$ with $s$ a holomorphic section of $x^*T^{1,0}S^2$. Choose local coordinates at a ramification point and its image with $z\circ x=t^2$. Then
\[
 s^\pm\coloneqq\tfrac12(s\pm\tau^*s),\qquad
 s^+=a_+(t^2)\partial_z,\qquad s^-=t\,a_-(t^2)\partial_z,\qquad dx(\partial_t)=2t\,\partial_z .
\]
Thus $s^+$ descends to $S^2$ and $(dx)^{-1}s^-=\tfrac12 a_-(t^2)\partial_t$ extends holomorphically. This gives the unique \mbox{decomposition}
\[
 s=Y\circ x+dx(Z),\qquad Y\in\ker\bp_{T^{1,0}S^2},\qquad Z\in\ker\bp_{T^{1,0}\Sigma},\qquad \tau_*Z=-Z .
\]
For $g\ge2$, $\deg T^{1,0}\Sigma<0$ forces $Z=0$. For $g=1$, $\tau(u)=-u$ and $Z$ is a constant multiple of $\partial_u$. The real fields generated by $Y$ and $Z$ therefore integrate to M\"obius transformations and translations, respectively.
\end{proof}

\begin{proof}[Proof of Theorem~\ref{thm:nodeform}]
Fix a smooth conformal metric $h$ invariant under the covering involution $\tau$. Suppose that \mbox{harmonic maps} $F_j:\Sigma\to S^N(1)$ converge to $(x,0)$ in $C^2$, but none is of the form $R\circ\iota\circ y$ for a rotation $R$ and a holomorphic double cover $y$. Elliptic regularity for \mbox{$\Delta_h F_j=|dF_j|^2 F_j$} and Feehan's relative energy gap theorem \cite{feehan} give, respectively,
\[
 F_j\longrightarrow(x,0)\ \text{in }C^\infty,\qquad E(F_j)=E(x)=8\pi\quad(j\gg1).
\]

We remove the normal components of infinitesimal rotations and the tangential Jacobi fields separately. The vectors $\int_\Sigma x_iF_j\,dA_h$ tend to a basis of the equatorial $\R^3$. Rotations tending to the identity take their span to $\R^3$, so we may write
\[
 F_j=(a_j,w_j)\in\R^3\oplus\R^{N-2},\qquad
 \int_\Sigma x_iw_j\,dA_h=0\quad(1\le i\le3),\qquad L_{F_j}w_j=0 .
\]
Write $\|\cdot\|_p$ and $\langle\cdot,\cdot\rangle_2$ for the $L^p$ norms and $L^2$ inner product on $(\Sigma,h)$. By the unique decomposition in Lemma~\ref{double:family},~the~map
\[
 (\varphi,b)\longmapsto P_{\ker_\R J_x}(\varphi\circ x\circ T_b-x)\in\ker_\R J_x
\]
has invertible differential at the identity. We project in $L^2(\Sigma,\R^3)$ and omit the translation parameter for $g\ge2$. Since $a_j\to x$, the inverse function theorem gives
\[
 y_j\coloneqq\varphi_j\circ x\circ T_{b_j}\longrightarrow x\ \text{smoothly},\qquad
 a_j-y_j\perp\ker_\R J_x .
\]
Set $r_j\coloneqq\|a_j-y_j\|_2\to0$. Since $a_j=y_j$ would force $w_j=0$, we have $r_j>0$. Since $w_j$ enters the sphere constraint quadratically, we divide $a_j-y_j$ by $r_j$ and $w_j$ by $\sqrt{r_j}$.
\[
 |w_j|^2=(y_j-a_j)\cdot(y_j+a_j)\le2|a_j-y_j|,\qquad
 B_j\coloneqq\frac{a_j-y_j}{r_j},\qquad V_j\coloneqq\frac{w_j}{\sqrt{r_j}} .
\]
Hence
\[
 \|B_j\|_2=1,\qquad \|V_j\|_4^2\le2,\qquad
 B_j\perp \ker_\R J_x,\qquad \int_\Sigma x_iV_j\,dA_h=0 .
\]

Since $L_{F_j}a_j=0$, self-adjointness and $E(y_j)=E(F_j)=8\pi$ give
\begin{equation}\label{eq:double-split}
 r_j^2\langle L_{F_j}B_j,B_j\rangle_2
 =\langle L_{F_j}y_j,y_j\rangle_2
 =2\bigl(E(y_j)-E(F_j)\bigr)=0 .
\end{equation}

The $L^4$ bound and $L_{F_j}V_j=0$ give $V_j\to V$ smoothly along a subsequence by elliptic estimates. Since $L_{y_j}y_j=0$,
\[
 L_{F_j}B_j-\langle d(a_j+y_j),dB_j\rangle y_j=|dV_j|^2y_j .
\]
The principal part is fixed and the lower-order coefficients converge smoothly. Hence, uniformly in $j$,
\[
 \|B_j\|_{W^{k+2,2}}\le C_k\Bigl(\|B_j\|_2+\big\|\,|dV_j|^2y_j\big\|_{W^{k,2}}\Bigr)\le C'_k\qquad(k\ge0).
\]
Passing to a further subsequence gives $B_j\to B$ smoothly and
\[
 L_xV=0,\qquad \int_\Sigma x_iV\,dA_h=0,\qquad
 P_{x^\perp}L_xB=0,\qquad B\perp\ker_\R J_x,\qquad \|B\|_2=1 .
\]

We show that $V$ is odd and $B$ is even under $\tau$, so that $B$ descends to $S^2$. The even part $V^+\coloneqq\tfrac12(V+V\circ\tau)$ satisfies the same equation and orthogonality conditions as $V$. At each ramification point $p$, $d\tau_p=-I$ gives $d(V^+)_p=0$. Applying Corollary~\ref{cor:double-periods} componentwise and using orthogonality gives $V^+=0$. Thus $V\circ\tau=-V$. The sphere constraint gives
\begin{equation}\label{eq:double-forcing}
 2y_j\cdot B_j+r_j|B_j|^2+|V_j|^2=0
 \quad\Longrightarrow\quad x\cdot B=-\tfrac12|V|^2 .
\end{equation}
Since $x\cdot B$ is even, $B^-\coloneqq\tfrac12(B-B\circ\tau)$ is tangent to $S^2$ along $x$. Linearizing $\Delta_h x-|dx|_h^2x=0$ tangentially~gives
\[
 J_xU=P_{x^\perp}\bigl(L_xU-2\langle dx,dU\rangle_h x\bigr)=P_{x^\perp}L_xU\qquad(U\perp x).
\]
Since $L_x$ commutes with $\tau$,
\[
 J_x B^-=P_{x^\perp}L_x B^-=0
 \quad\Longrightarrow\quad \|B^-\|_2^2=\langle B,B^-\rangle_2=0 .
\]
Thus $B=b\circ x$ for some $b:S^2\to\R^3$. At a ramification point write $z=t^2$. Then
\[
 B(t)=B(-t)\quad\Longrightarrow\quad d_tB=O(|t|)\quad\Longrightarrow\quad
 |d_z b|=\frac{|d_tB|}{2|t|}=O(1)\quad(t\ne0).
\]
Since $b(t^2)=B(t)\to b(0)$, the Lipschitz bound extends across $0$.

To remove the mean of $b$ without changing \eqref{eq:double-forcing}, use the tangential fields
\[
 Y_c(q)\coloneqq c-(c\cdot q)q,\qquad
 \int_{S^2}Y_c\,dA=\frac{8\pi}{3}c,\qquad
 L_x(Y_c\circ x)=-2|dx|_h^2(c\cdot x)x .
\]
The last identity follows from $2dx(\nabla(c\cdot x))=|dx|_h^2Y_c\circ x$ by conformality. Set
\[
 c\coloneqq\frac{3}{8\pi}\int_{S^2} b\,dA,\qquad
 \widetilde b\coloneqq b-Y_c,\qquad \int_{S^2}\widetilde b\,dA=0 .
\]
Divide \eqref{eq:double-split} by $r_j^2$ and pass to the limit. Since $L_xB$ and $L_x(Y_c\circ x)$ are radial and $Y_c\circ x$ is tangent, self-adjointness gives
\[
 \langle L_x(Y_c\circ x),B\rangle_2=\langle L_xB,Y_c\circ x\rangle_2=0,\qquad
 \langle L_x(Y_c\circ x),Y_c\circ x\rangle_2=0 .
\]
Thus, using $\deg x=2$, we obtain
\begin{equation}\label{eq:double-energy}
 0=\langle L_xB,B\rangle_2
 =\langle L_x(\widetilde b\circ x),\widetilde b\circ x\rangle_2
 =2\int_{S^2}\bigl(|d\widetilde b|^2-2|\widetilde b|^2\bigr)\,dA .
\end{equation}
By \eqref{eq:double-energy} and $\lambda_1(S^2(1))=2$, equality holds in the Poincar\'e inequality for each component of $\widetilde b$. The first nonconstant eigenfunctions on $S^2(1)$ are restrictions of linear functions on $\R^3$. Hence, for some $A\in\R^{3\times3}$,
\[
 \widetilde b(q)=qA,\qquad -\tfrac12|V|^2=x\cdot B=x\cdot(xA).
\]
At each ramification point $p$, $dx(p)=0$ gives $\Delta_hx(p)=0$, while oddness gives $V(p)=0$. Hence
\[
 0=\Delta_h\bigl(x\cdot(xA)\bigr)(p)
 =\Delta_h\bigl(-\tfrac12|V|^2\bigr)(p)=|dV(p)|_h^2 .
\]
Corollary~\ref{cor:double-periods} and $\int_\Sigma x_iV\,dA_h=0$ now give $V=0$. Thus $B$ is tangent by \eqref{eq:double-forcing}, and
\[
 B\in\ker_\R J_x\cap(\ker_\R J_x)^\perp=\{0\},
\]
contradicting $\|B\|_2=1$.
\end{proof}

A real Jacobi field is called integrable if it is the initial velocity of a smooth family of harmonic maps on the fixed Riemann surface. For double covers the periods in Proposition~\ref{prop:jacobi-count} detect integrability.

\begin{corollary}\label{cor:double-integrable}
Under the hypotheses of Theorem~\ref{thm:nodeform}, a real Jacobi field $V$ along $\iota\circ x$ is integrable if and only if its conjugate is single-valued, equivalently $[\mathcal D(\Phi V)]=0$. The real codimension of the integrable fields in the Jacobi kernel equals the nullity of the period form,
\[
 \dim_\C\ker\bigl(\HH|_{\Lambda_{\iota\circ x}}\bigr)=(N-2)\Nul(Q_G)=(N-2)(n_x-3).
\]
\end{corollary}
\begin{proof}
Let $F_t=(a_t,w_t)$ be a smooth family of harmonic maps with $F_0=(x,0)$. Choose $p_i\in\Sigma$ with $x(p_i)=e_i$ for $1\le i\le3$. For small $t$ the $a_t(p_i)$ form a basis of $\R^3$, so the equations $a_t(p_i)C_t=w_t(p_i)$ determine a smooth family $C_t\in\R^{3\times(N-2)}$. The graph of $C_t$ is spanned by the $F_t(p_i)$ and hence contains $F_t(\Sigma)$ by Theorem~\ref{thm:nodeform}. Thus, by \eqref{eq:equatorial-normal},
\[
 w_t=a_t C_t,\qquad C_0=0\qquad\Longrightarrow\qquad
 \dot w_0=x\dot C_0,\qquad \dot a_0\in\ker_\R J_x .
\]
Conversely, for any real $Y\in\ker_\R J_x$, Lemma~\ref{double:family} gives a smooth family of holomorphic maps $y_t$ with $y_0=x$ and $\dot y_0=Y$. For $C\in\R^{3\times(N-2)}$ the harmonic family
\[
 F_t\coloneqq(y_t,0)\exp\left(t\begin{pmatrix}0&C\\-C^T&0\end{pmatrix}\right)
 \quad\text{satisfies}\quad \dot F_0=(Y,xC).
\]

For a real Jacobi field $V=(Y,v_1,\ldots,v_{N-2})$, Lemmas~\ref{ex:torus-periods}, \ref{lem:equator-blocks}, \ref{lem:normal-jacobi-periods} and Corollary~\ref{cor:double-periods} give
\[
 V\ \text{is integrable}\iff v_j\in\operatorname{span}_\R\{x_1,x_2,x_3\}\ \text{for all }j
 \iff [\mathcal D(\Phi V)]=0 .
\]
By Lemma~\ref{period:dw} these are precisely the fields with single-valued conjugates. Tangential Jacobi fields have zero periods, and each of the $N-2$ normal summands contributes $n_x-3=\Nul(Q_G)$ to the real codimension.
\end{proof}

For the double cover in Example~\ref{ex:scale} at $c=c_+$, Theorem~\ref{thm:nodeform} shows that every harmonic map sufficiently close to $\iota\circ x$ in $C^2$ takes values in an equatorial two-sphere. For the cubic map in Example~\ref{ex:cubic}, Kotani \cite{kotani} gives a smooth deformation into $S^4(1)$ through linearly full harmonic maps of the same harmonic degree.

Nayatani and Shoda \cite{nayatani-shoda} found double covers of $S^2(1)$ by surfaces of genus two with $n_x=5$.

\begin{proposition}\label{prop:double-existence}
\textup{(i)} Every complex torus admits a holomorphic double cover $x:\Sigma\to S^2(1)$ with $n_x=4$.

\textup{(ii)} For each $g\ge1$ there is a closed Riemann surface of genus $g$ admitting a holomorphic double cover $x:\Sigma\to S^2(1)$ with $n_x>3$.
\end{proposition}
\begin{proof}[Proof of Proposition~\ref{prop:double-existence}\textup{(i)}]
By Corollary~\ref{cor:double-periods}, $\dim_\C\Theta_G=3$ and $n_x=3+\Nul(Q_G)$. We seek a period form of~rank~two.

On $\Sigma=\C/(\mathbb Z+\tau\mathbb Z)$ let $h_1,h_2,h_3$ be the nonzero half-periods. Their translations induce three distinct commuting involutions on the quotient sphere. In $\mathrm{SO}(3,\C)$ these are half-turns about mutually orthogonal axes. Taking unit rows along these axes for the bilinear dot product, we obtain $S_0\in\mathrm{SO}(3,\C)$ with
\[
 \frac{\wp Z(\wp)}{\wp'}=(y_1,y_2,y_3)S_0,\qquad
 y_i(u+h_j)=(2\delta_{ij}-1)y_i(u).
\]
For $G\coloneqq F\circ\wp$ with $F$ M\"obius, Lemma~\ref{lem:mobius-periods} gives
\[
 Y=\frac{GZ(G)}{G_u}=(y_1,y_2,y_3)S,\qquad S\coloneqq S_0R_F\in\mathrm{SO}(3,\C),
\]
and every such $S$ occurs. The $y_i$ and hence the components of $Y$ are odd about each ramification point and have at most simple poles there. Thus $Z\theta_i\coloneqq Y\,y_i\,du$ has zero residues and $\theta_i\in\Theta_G$. Translation by $h_i$ acts trivially on cohomology and reverses the sign of $y_i y_j$ for $j\ne i$. Hence, writing $S_i$ for row $i$ of $S$,
\[
 [y_i y_j\,du]=0\ \ (i\ne j),\qquad \alpha_i\coloneqq[y_i^2\,du],\qquad P_G\theta_i=\alpha_i S_i .
\]

For $i\ne j$, suppose $A\alpha_i+B\alpha_j=0$. Then
\[
 dV=(Ay_i^2+By_j^2)\,du
\]
for a meromorphic function $V$ with at most simple poles at $0,h_1,h_2,h_3$. Half-period translations preserve $dV$ and hence change $V$ only by constants. Thus $V\,du$ has equal residues at the four points, so
\[
 0=\sum_{p\in\{0,h_1,h_2,h_3\}}\operatorname{Res}_p(V\,du)=4\operatorname{Res}_0(V\,du).
\]
Thus $V$ is constant and $Ay_i^2+By_j^2=0$. Neither $y_i$ nor $y_j$ vanishes identically since the null conic spans $\C^3$. Their ratio changes sign under translation by $h_i$, so it is nonconstant. Hence $A=B=0$, and $\alpha_i,\alpha_j$ form a basis of $H^1(\Sigma,\C)$. Since $Q$ has one positive and one negative direction on this space,
\[
 a_i\coloneqq Q(\alpha_i,\alpha_i),\qquad
 \Delta_{ij}\coloneqq|Q(\alpha_i,\alpha_j)|^2-a_ia_j>0\qquad(i\ne j).
\]
The rows $S_i$ are independent and $\alpha_i\ne0$, so the three classes $P_G\theta_i=\alpha_i S_i$ are independent. In the resulting basis $(\theta_i)$ of $\Theta_G$ the matrix of $Q_G$ is
\[
 M\coloneqq\bigl(Q(\alpha_i,\alpha_j)(SS^*)_{ij}\bigr)_{i,j=1}^3 .
\]

To vary just the $i,j$ block, order the axes as $i,j,k$ and take
\[
 B(t)\coloneqq\begin{pmatrix}\cosh t&\mathrm i\sinh t\\-\mathrm i\sinh t&\cosh t\end{pmatrix},
 \qquad S=B(t/2)\oplus1,\qquad SS^*=B(t)\oplus1 .
\]
Then $M=M_{\{i,j\}}\oplus a_k$ and
\[
 \det M_{\{i,j\}}=a_i a_j\cosh^2t-|Q(\alpha_i,\alpha_j)|^2\sinh^2t
 =a_i a_j-\Delta_{ij}\sinh^2t .
\]
If some $a_k=0$, fix that axis and take $t$ large so the block is invertible. Otherwise choose $a_i,a_j$ of the same sign and set $\sinh^2t=a_i a_j/\Delta_{ij}$. The block then has rank one since $a_i\cosh t\ne0$. In both cases $\rank M=2$ and $n_x=3+\dim_\C\ker M=4$.
\end{proof}

For part \textup{(ii)} and Section~\ref{subsec:sharpness}, fix $g\ge1$ and consider the smooth compactification of
\[
 y^2=1+z^n,\quad n\coloneqq2g+\delta,\quad\delta\in\{1,2\},\qquad G\coloneqq tz^m,\quad t>0,\quad m\in\mathbb Z_{\ge1}.
\]
Let $R(z,y)\coloneqq(e^{2\pi\mathrm i/n}z,y)$. A differential $\theta$ has weight $r\in n^{-1}\mathbb Z/\mathbb Z$ if
\[
 R^*\theta=e^{2\pi\mathrm i r}\theta .
\]
Write $H_r$ for the weight $r$ subspace of $H^1(\Sigma,\C)$.

\begin{lemma}\label{lem:cyclic-weights}
The curve has genus $g$. Over $0$ and $\infty$ there are two and $\delta$ points, respectively, with
\[
 (\operatorname{ord}_{z=0}z,\operatorname{ord}_{z=0}dy)=(1,n-1),\qquad
 (\operatorname{ord}_{z=\infty}z,\operatorname{ord}_{z=\infty}dy)=(-2/\delta,-n/\delta-1).
\]
Elsewhere $y$ is a local coordinate. For $0<r<1/2$ in $n^{-1}\mathbb Z$,
\[
 H_r=\operatorname{span}_\C\{[z^{nr-1}\,dz/y]\},\quad H_{-r}=\overline{H_r},\quad
 Q|_{H_r}>0,\quad Q|_{H_{-r}}<0,\quad
 H_0=0,\quad H_{1/2}=0\ \text{if $n$ is even}.
\]
For $\alpha\equiv m/n\pmod1$, $R^*$ preserves both $\Theta_G$ and $\ker P_G$. In the coordinates $(A_-,A_3,A_+)$ of Section~\ref{subsec:gauss-form},
\[
 \theta\ \text{of weight }r\quad\Longrightarrow\quad
 P_G\theta\longleftrightarrow\bigl([\theta/G],[\theta],-[G\theta]\bigr)
 \in H_{r-\alpha}\oplus H_r\oplus H_{r+\alpha}.
\]
Distinct weight spaces are $Q_G$-orthogonal. For $r\in n^{-1}\mathbb Z$ with $0\le r\le1/2$, the weight $-r$ occurs at most once in $\Theta_G$.
\end{lemma}
\begin{proof}
Since $\gcd(n,2)=\delta$, there are $\delta$ points over $\infty$. The orders follow from $y^2=1+z^n$ and $2y\,dy=nz^{n-1}dz$. Riemann--Hurwitz for $z$ gives $2g=n-\delta$. The $g$ holomorphic differentials $z^{j-1}dz/y$, $1\le j\le g$, and their conjugates have distinct weights and give a basis of cohomology. The signs follow from the definition of $Q$.

Since $G\circ R=\zeta G$ with $\zeta\coloneqq e^{2\pi\mathrm i\alpha}$, $R^*$ preserves the pole and residue conditions defining $\Theta_G$, and
\[
 P_G(R^*\theta)=(R^*P_G\theta)\operatorname{diag}(\zeta,1,\zeta^{-1}) .
\]
This gives the three weights and the invariance of $\ker P_G$. Orthogonality follows from \eqref{eq:gauss-N} and the $R^*$-invariance of $Q$. For $0\le r\le1/2$, a differential of weight $-r$ in $\Theta_G$ can have poles only on the orbit $y=0$. Each pole has order at most two and zero residue. One principal part determines the others, and no holomorphic differential has this weight.
\end{proof}

\begin{proof}[Proof of Proposition~\ref{prop:double-existence}\textup{(ii)}]
On either curve of Lemma~\ref{lem:cyclic-weights} take $G\coloneqq tz$ and
\[
 \nu_0\coloneqq d(1/y)=-\frac n2\frac{z^{n-1}\,dz}{y^3},\qquad
 Z\nu_0\longleftrightarrow(t^{-1}\nu_0/z,\nu_0,-tz\nu_0).
\]
Since $\operatorname{ord}_{z=0}(\nu_0/z)=n-2$ and $\operatorname{ord}_{z=\infty}(z\nu_0)=(n-2)/\delta-1\ge0$, the only poles are double poles at $y=0$, with zero residues by oddness under $y\mapsto-y$. Thus $\nu_0\in\Theta_G$ and $R^*\nu_0=\nu_0$, so $\nu_0$ spans the weight-zero subspace by Lemma~\ref{lem:cyclic-weights}. Differentiating $1/(zy)$ and $z/y$ gives
\[
 [\nu_0/z]=[dz/(z^2y)]\in H_{-1/n},\qquad [\nu_0]=0,\qquad
 [z\nu_0]=-[dz/y]\in H_{1/n}.
\]
If $dz/(z^2y)=dV$, then $V$ has poles only at $(0,\pm1)$, where $V=\mp1/z+O(1)$. Since $dz/y$ is holomorphic, the residue theorem would give the contradiction
\[
 0=\sum_p\operatorname{Res}_p(V\,dz/y)=-2.
\]
Hence $Q(\nu_0/z)<0<Q(z\nu_0)$ by Lemma~\ref{lem:cyclic-weights}. By \eqref{eq:gauss-N},
\[
 2Q_G(\nu_0)=t^{-2}Q(\nu_0/z)+t^2Q(z\nu_0)=0
 \quad\text{for}\quad t^4=-\frac{Q(\nu_0/z)}{Q(z\nu_0)} .
\]
Orthogonality of distinct weights now gives $0\ne\nu_0\in\ker Q_G$, so $n_x>3$ by Corollary~\ref{cor:double-periods}.
\end{proof}

For $n=3$ this recovers $c_-$ in Example~\ref{ex:scale} since $\nu_0=-3\theta_1/(2c)$. Together with Theorem~\ref{thm:nodeform}, Proposition~\ref{prop:double-existence} gives counterexamples to Ejiri's deformation question in every positive genus.

\subsection{Sharpness of the spectral index bound}\label{subsec:sharpness}

In Proposition~\ref{prop:double-existence}\textup{(ii)} we chose $t$ so that $Q_G(\nu_0)=0$. To attain $i_x=2d+g-1$, \eqref{eq:choe-count} requires positivity on every weight space, including $\C\nu_0$. On the same curves choose the exponent $m$ of $G=tz^m$ so that
\[
 s\coloneqq m/n=\ell+\alpha,\qquad \ell\in\mathbb Z_{\ge1},\qquad 0<\alpha<\tfrac12 .
\]
To realize $x$ as the Gauss map of $X=\operatorname{Re}\int Z\,dh$ in Section~\ref{subsec:realization}, we need a nonzero height differential $dh$ for which $Z\,dh$ has vanishing real periods. If $Q_G>0$, Lemma~\ref{lem:normal-jacobi-periods} rules out such a differential in $\Theta_G$. We take $dh\coloneqq\mathrm i t\,dy$. Every element of $\Theta_G$ is regular at the poles of $G$, but at each point over $\infty$, Lemma~\ref{lem:cyclic-weights} gives
\[
 \operatorname{ord}G=-2m/\delta<0,\qquad \operatorname{ord}dh=-n/\delta-1<0
 \quad\Longrightarrow\quad dh\notin\Theta_G .
\]
Since $s\notin\tfrac12\mathbb Z$, Lemma~\ref{lem:scalar-periods} below shows that $z^{\pm m}\,dy$ have zero residues. As $dh$ is exact, the Weierstrass period condition reduces to
\[
 [dh/G]=\overline{[G\,dh]}\quad\Longleftrightarrow\quad [dy/G]=-\overline{[G\,dy]} .
\]
The latter condition determines $t=t_\ell>0$. For the choices of $n$ and $\alpha$ made below, we prove that $Q_G>0$ at this scale for all sufficiently large $\ell$.

We choose $n$ and $\alpha$ so that for $0<r<1/2$ the next lemma reduces positivity in weight $r$ to a single positive direction in weight $-r$.

\begin{lemma}\label{lem:opposite-weights}
For $r\in n^{-1}\mathbb Z/\mathbb Z$, suppose $P_G$ is injective and $Q$ has negative index one on $H_{r-\alpha}\oplus H_r\oplus H_{r+\alpha}$. If $Q_G(\eta)>0$ for some $\eta\in\Theta_G$ of weight $-r$, then $Q_G$ is positive definite in weight $r$.
\end{lemma}
\begin{proof}
For $\theta\in\Theta_G$ of weight $r$, conjugation reverses the weights and the component order. By Lemma~\ref{lem:cyclic-weights} and the Lagrangian property of Proposition~\ref{prop:gauss-index},
\[
 P_G\theta,\ \overline{P_G\eta}\in H_{r-\alpha}\oplus H_r\oplus H_{r+\alpha},
 \qquad Q(P_G\theta,\overline{P_G\eta})=0,\qquad Q(\overline{P_G\eta})=-Q_G(\eta)<0 .
\]
The direct sum is nondegenerate, so the orthogonal complement of $\overline{P_G\eta}$ in it is positive definite. Now use injectivity.
\end{proof}

To choose $n$ and $\alpha$, take $r\in n^{-1}\mathbb Z$ with $0<r<1/2$. Lemma~\ref{lem:cyclic-weights} gives $Q|_{H_r}>0$ and
\[
 \Ind(Q|_{H_{r-\alpha}})=1\iff r<\alpha,\qquad
 \Ind(Q|_{H_{r+\alpha}})=1\iff r>\tfrac12-\alpha .
\]
If $r=\alpha$, then $H_{r-\alpha}=H_0=0$. If $n$ is even and $r=\tfrac12-\alpha$, then $H_{r+\alpha}=H_{1/2}=0$. Write $\alpha=a/n$ with $a\in\mathbb Z$. Since consecutive weights differ by $1/n$, exactly one inequality holds at each such $r$ if and only if
\[
 \alpha-\frac1n\le\tfrac12-\alpha<\alpha
 \quad\Longleftrightarrow\quad 0<4a-n\le2 .
\]
Since $n=2g+\delta$ with $\delta\in\{1,2\}$, parity gives $4a-n=\delta$, or $2a=g+\delta$. Hence
\[
 \delta=1\ (g\text{ odd}),\quad \delta=2\ (g\text{ even}),\qquad
 \alpha=\frac{g+\delta}{2n}=\frac{n+\delta}{4n},\qquad
 \tfrac14<\alpha\le\tfrac13 .
\]

\begin{proposition}\label{prop:cyclic-periods}
With $n,\delta,\alpha$ chosen as above, let $\Sigma$ be the smooth compactification of $y^2=1+z^n$. For $t>0$ and an integer $\ell\ge1$ consider the map $x:\Sigma\to S^2(1)$ with stereographic coordinate
\begin{equation}\label{eq:cyclic-G}
 G\coloneqq tz^m,\qquad m=ns=n(\ell+\alpha) .
\end{equation}
Then $d=\deg G=2m$. For each $\ell\ge1$, the real period condition
\begin{equation}\label{eq:cyclic-period}
 [z^{-m}\,dy]=-t^2\overline{[z^{m}\,dy]}
\end{equation}
determines a unique $t=t_\ell>0$. At this scale $Q_G>0$ on $\Theta_G$ for all sufficiently large $\ell$.
\end{proposition}

We compute the periods and the values of $Q$ for the following multiples of $\nu_0$. For $u\in n^{-1}\mathbb Z$ put
\[
 \nu_u\coloneqq z^{nu}\nu_0,\qquad
 \operatorname{ord}_{z=0}\nu_u=n(1+u)-1,\qquad
 \operatorname{ord}_{z=\infty}\nu_u=\frac{n(1-2u)}{\delta}-1 .
\]
We take the weights modulo one and keep the subscripts of $\nu_u$ in $n^{-1}\mathbb Z$.

\begin{lemma}\label{lem:scalar-periods}
If $u\in n^{-1}\mathbb Z\setminus\tfrac12\mathbb Z$, all three differentials below have zero residues and
\begin{equation}\label{eq:choe-poly}
 [\nu_u]=-nu[z^{nu-1}dz/y]=(2u+1)[z^{nu}\,dy] .
\end{equation}
For such $u>0$,
\[
 [\nu_{-u}]=c(u)\overline{[\nu_u]}\ne0,\qquad
 c(u)\coloneqq\cot(\pi u)\frac{\beta_{u+1/2}}{\beta_u},\qquad
 \beta_a\coloneqq\int_0^1\frac{q^{a-1}\,dq}{\sqrt{1-q}}\quad(a>0).
\]
For $u\in\mathbb Z_{\ge0}$, and also for $u\in-\tfrac12-\mathbb Z_{\ge0}$ when $n$ is even, $\nu_u$ has zero residues and $[\nu_u]=0$.
\end{lemma}
\begin{proof}
At $y=0$ the poles of $\nu_u$ are double and the residues vanish by oddness under $\tau(z,y)\coloneqq(z,-y)$.
The points over $0$ and $\infty$ are fixed by $R$ and $R\tau$, respectively. For odd $n$ the point over $\infty$ is unique. For even $n$,
\[
 \frac{y}{z^{n/2}}(\infty_\pm)=\pm1,\qquad R(\infty_\pm)=\tau(\infty_\pm)=\infty_\mp,\qquad R\tau(\infty_\pm)=\infty_\pm .
\]
A nonzero residue forces the corresponding multiplier $e^{2\pi\mathrm i u}$ or $-e^{2\pi\mathrm i u}$ to equal one. Thus residues are possible~only~for
\[
 u\in\mathbb Z_{<0}\ \text{over }0,\qquad
 u\in\tfrac12+\mathbb Z_{\ge0}\ \text{over }\infty .
\]
For the exceptional exponents in the statement, $\nu_u$ therefore has zero residues and its class lies in $H_0=0$ or $H_{1/2}=0$ by Lemma~\ref{lem:cyclic-weights}. For $u\notin\tfrac12\mathbb Z$, use $2y\,dy=nz^{n-1}dz$ to write
\[
 \nu_u=d(z^{nu}/y)-nu\,z^{nu-1}dz/y
 =d(z^{nu}/y-z^{nu}y)+(2u+1)z^{nu}\,dy .
\]
The other two differentials in \eqref{eq:choe-poly} therefore have zero residues, and taking classes gives \eqref{eq:choe-poly}.

For such $u>0$ let $C$ be the unit circle arc from $e^{-\pi\mathrm i/n}$ through $1$ to $e^{\pi\mathrm i/n}$. Lift $C$ with $y(1)=\sqrt2$ and return on the other sheet to form $\gamma$. At the endpoints $y=0$, $\nu_{\pm u}$ have double poles. We use the representatives in \eqref{eq:choe-poly}, regular there since $dz/y=(2/n)z^{1-n}dy$.

Choose branches positive on $(0,1]$ in the sector $|\arg z|\le\pi/n$. Both $y$ and the orientation change sign on the return arc. In the second component, $z=1/w$ reverses $C$ and $y(1/w)=w^{-n/2}y(w)$. Thus
\[
 \bigl\langle([\nu_u],[\nu_{-u}]),[\gamma]\bigr\rangle
 =2nu\int_C(-z^{nu},z^{-nu})\frac{dz}{zy}
 =2nu\int_C(-z^{nu},z^{n(u+1/2)})\frac{dz}{zy}.
\]
For $a=u,u+\tfrac12$, deform $C$ to the two radii as in Example~\ref{ex:scale}. The small arcs of radius $\epsilon$ about $0$ and the endpoints contribute $O(\epsilon^{na})$ and $O(\sqrt\epsilon)$, respectively. Taking $z=e^{\pm\pi\mathrm i/n}q^{1/n}$ on the radii gives
\[
 \int_C z^{na-1}\frac{dz}{y}
 =\frac{e^{\pi\mathrm i a}-e^{-\pi\mathrm i a}}{n}\int_0^1\frac{q^{a-1}\,dq}{\sqrt{1-q}}
 =\frac{2\mathrm i}{n}\sin(\pi a)\,\beta_a .
\]
Hence
\[
 \bigl\langle([\nu_u],[\nu_{-u}]),[\gamma]\bigr\rangle
 =4\mathrm i u\bigl(-\sin(\pi u)\beta_u,\cos(\pi u)\beta_{u+1/2}\bigr).
\]
Since $H_{-u}$ is a line and the first period is nonzero, $[\nu_{-u}]$ is a multiple of $\overline{[\nu_u]}$. Dividing the second period by the conjugate of the first gives $c(u)$.
\end{proof}

\begin{lemma}\label{lem:scalar-norms}
For $u>0$ with $nu\in\mathbb Z$, the differentials of Lemma~\ref{lem:scalar-periods} satisfy
\begin{equation}\label{eq:choe-norm}
 \begin{aligned}
 Q(\nu_u)&=nu\tan(\pi u)\frac{\beta_u}{\beta_{u+1/2}}
 &&(u\notin\tfrac12+\mathbb Z),\\
 Q(\nu_{-u})&=-nu\cot(\pi u)\frac{\beta_{u+1/2}}{\beta_u}
 &&(u\notin\mathbb Z).
 \end{aligned}
\end{equation}
\end{lemma}
\begin{proof}
For $u\notin\tfrac12\mathbb Z$, put $\omega\coloneqq-nu\,z^{nu-1}dz/y$ and $\eta\coloneqq nu\,z^{-nu-1}dz/y$. By Lemma~\ref{lem:scalar-periods} and \eqref{eq:choe-poly},
\[
 [\nu_{-u}]=c(u)\overline{[\nu_u]}
 \quad\Longrightarrow\quad c(u)Q(\nu_u)
 =\frac{\mathrm i}{4\pi}\int_\Sigma[\nu_u]\wedge[\nu_{-u}]
 =\frac{\mathrm i}{4\pi}\int_\Sigma[\omega]\wedge[\eta] .
\]
Both differentials have zero residues. Near each point $p$ over $0$ or $\infty$, choose a local primitive $F_p$ of $\omega$ with zero constant term. As in Section~\ref{subsec:gauss-form}, put $\widetilde\omega\coloneqq\omega-\sum_p d(\chi_p F_p)$ and regularize $\eta$ in smaller discs where $\widetilde\omega=0$. Since $\omega\wedge\eta=0$ off the poles, the cutoff annuli $A_p$ with clockwise inner boundaries give
\[
 \int_\Sigma[\omega]\wedge[\eta]
 =-\sum_p\int_{A_p}d(\chi_p F_p\eta)
 =2\pi\mathrm i\sum_p\operatorname{Res}_p(F_p\eta).
\]

At the two points over $0$, $F_p$ starts with $\mp z^{nu}$ and each residue is $-nu$. At each point over $\infty$, 
\[
 \operatorname{ord}_p(F_p\eta)=1+\operatorname{ord}_p\omega+\operatorname{ord}_p\eta=2n/\delta-1\ge0.
\]
Hence
\[
 c(u)Q(\nu_u)=\frac{\mathrm i}{4\pi}\,2\pi\mathrm i(-2nu)=nu,\qquad
 Q(\nu_{-u})=-c(u)^2Q(\nu_u)=-nu\,c(u).
\]
Substituting $c(u)$ gives \eqref{eq:choe-norm}. For $u\in\mathbb Z$ the first identity reduces to $Q(\nu_u)=0$, and for $u\in\tfrac12+\mathbb Z$ the second reduces to $Q(\nu_{-u})=0$, both by Lemma~\ref{lem:scalar-periods}.
\end{proof}

\removelastskip
\Needspace*{4\baselineskip}
\begin{proof}[Proof of Proposition~\ref{prop:cyclic-periods}]
The degree is $2m$ by Lemma~\ref{lem:cyclic-weights}. We have $s>1$ and $\cot(\pi s)=\cot(\pi\alpha)>0$. Apply \eqref{eq:choe-poly} at $u=\pm s$ and use $[\nu_{-s}]=c(s)\overline{[\nu_s]}$ from Lemma~\ref{lem:scalar-periods}. Comparison with \eqref{eq:cyclic-period} then determines the unique~positive~scale.
\[
 (1-2s)[z^{-m}\,dy]=(1+2s)c(s)\overline{[z^{m}\,dy]}\ne0
 \quad\Longrightarrow\quad t_\ell^2=\frac{2s+1}{2s-1}\,c(s)>0 .
\]

For $\theta\in\ker P_G$ write $dV=G\theta$. Since $R$ fixes both zeros of $G$, $V\circ R$ and $V$ agree at these two points. By Lemma~\ref{lem:cyclic-weights} and Corollary~\ref{cor:double-periods},
\[
 d(V\circ R)=e^{2\pi\mathrm i\alpha}G R^*\theta
 \quad\Longrightarrow\quad R^*\theta=e^{-2\pi\mathrm i\alpha}\theta .
\]
Thus $\ker P_G$ is contained in the weight $-\alpha$ subspace.

For $0\le r\le1/2$ in $n^{-1}\mathbb Z$, $\nu_{-r}$ is regular over $0,\infty$, so $Z\nu_{-r}$ satisfies the pole bounds there. Its~components
\[
 Z\nu_{-r}\ \longleftrightarrow\
 (t^{-1}\nu_{-s-r},\nu_{-r},-t\nu_{s-r})
\]
have zero residues by Lemma~\ref{lem:scalar-periods}, since $0<\alpha+r<1$ and $|\alpha-r|<1/2$. Thus $\nu_{-r}\in\Theta_G$ and spans the weight $-r$ subspace by Lemma~\ref{lem:cyclic-weights}.
Taking $r=\alpha$ gives $\ker P_G\subseteq\C\nu_{-\alpha}$. But $P_G\theta=0$ implies $[\theta]=0$, whereas $[\nu_{-\alpha}]\ne0$ by Lemma~\ref{lem:scalar-periods}. Hence $P_G$ is injective.

For $t=t_\ell$, Lemma~\ref{lem:opposite-weights} and our choice of $\alpha$ reduce positivity to
\[
 2Q_G(\nu_{-r})=t_\ell^{-2}Q(\nu_{-s-r})+2Q(\nu_{-r})+t_\ell^2Q(\nu_{s-r})>0
 \quad(0\le r\le1/2,\ nr\in\mathbb Z).
\]

For $r=0$, the period condition gives $t_\ell^2>c(s)$. Since $\nu_0$ is exact, Lemma~\ref{lem:scalar-norms} gives
\[
 2Q_G(\nu_0)
 =ns\left(\frac{t_\ell^2}{c(s)}-\frac{c(s)}{t_\ell^2}\right)
 =\frac{8ns^2}{4s^2-1}>0 .
\]

For $0<r\le1/2$ we have $s-r>0$, $s-r\notin\tfrac12+\mathbb Z$ and $s+r\notin\mathbb Z$. Hence \eqref{eq:choe-norm} applies to all three terms. For fixed $r$, $Q(\nu_{-r})$ is independent of $\ell$. Integration by parts and $q\le\sqrt q\le1$ give
\[
 \frac{2u}{2u+1}=\frac{\beta_{u+1}}{\beta_u}
 \le \frac{\beta_{u+1/2}}{\beta_u}\le1 .
\]
Thus $\beta_{u+1/2}/\beta_u\to1$ as $u\to\infty$ and $t_\ell^2\to\cot(\pi\alpha)$ as $\ell\to\infty$. By \eqref{eq:gauss-N} and \eqref{eq:choe-norm},
\[
 \lim_{\ell\to\infty}\frac2{ns} Q_G(\nu_{-r})
 =\cot(\pi\alpha)\tan\pi(\alpha-r)-\tan(\pi\alpha)\cot\pi(\alpha+r)
 =\frac{-4\cot(2\pi\alpha)\sin^2(\pi r)}{\sin(2\pi\alpha)+\sin(2\pi r)}>0 ,
\]
since $1/4<\alpha\le1/3$.
For fixed $g$, finitely many weights occur, so $Q_G$ is positive definite for all sufficiently~large~$\ell$.
\end{proof}

\begin{proof}[Proof of sharpness in Theorem~\ref{thm:spectral-sharp}]
On the fixed surface of genus $g$ in Proposition~\ref{prop:cyclic-periods}, $d=2m\to\infty$. For all sufficiently large $\ell$,
\[
 Q_G>0\quad\xRightarrow{\ \eqref{eq:choe-count}\ }\quad (i_x,n_x)=(2d+g-1,3).\qedhere
\]
\end{proof}

\section{Gauss maps and the index of complete minimal surfaces}\label{sec:choe}

Let $X:\Sigma^\circ\to\R^3$ be a complete nonflat minimal immersion of finite total curvature as in Theorem~\ref{thm:choe}. Its~Gauss~map extends to a meromorphic map $x:\Sigma\to S^2(1)$ on the conformal compactification $\Sigma$ (Lemma~\ref{lem:osserman}). For $v\in C_c^\infty(\Sigma^\circ)$, the second variation of area along $vx$ is given by the quadratic form of $L_x$ in \eqref{eq:equatorial-normal}, which also governs variations of $\iota\circ x$ normal to the equator in $S^3(1)$. Lemma~\ref{lem:gauss-comparison} identifies the Morse index and bounded nullity of $X$ \mbox{with $i_x$ and $n_x$, respectively.}

At the scale $t_\ell$ fixed by \eqref{eq:cyclic-period}, the Weierstrass representation realizes the maps of Proposition~\ref{prop:cyclic-periods} as Gauss maps of complete minimal immersions. For large $\ell$, these immersions attain the first bound in Theorem~\ref{thm:choe}.

\subsection{Choe's conjecture and the index bound}\label{subsec:realization}

Choe~\cite{Choe90} conjectured that $\Ind(X)\le 2d-1$. In a note added in proof, Choe attributed the bound $\Ind(X)\le 2d+g-1$ to Ejiri and Micallef. Their published result requires a symmetry assumption~\cite[Theorem~4.5]{em}. For the family of degree-three maps studied in~\cite{saren}, Sarenhu states that those of spectral index six occur as extended Gauss maps of complete orientable minimal surfaces.

Equip $\Sigma^\circ$ with the induced conformal structure. Write $G$ for the stereographic coordinate of its Gauss map $x$ and $dh\coloneqq2\partial X_3$.

\begin{lemma}\label{lem:osserman}
By the Huber--Osserman theorem \cite{huber,osserman}, the surface $\Sigma^\circ$ is obtained by deleting $N\ge1$ points from a closed Riemann surface $\Sigma$. Both $G$ and $dh$ extend meromorphically to $\Sigma$.
\end{lemma}

\begin{lemma}\label{lem:gauss-comparison}
For $X$ as above, $\deg G=d$. Fischer-Colbrie's index comparison~\cite{fc} and its bounded nullity \mbox{analogue}~\cite{mr}~give
\begin{equation}\label{eq:gauss-comparison}
 \Ind(X)=i_x,\qquad \Nul_b(X)=n_x .
\end{equation}
More generally, whenever $x$ extends smoothly across the punctures, every bounded solution of $L_xv=0$ on $\Sigma^\circ$ extends smoothly to $\Sigma$.
\end{lemma}
\begin{proof}
By Lemma~\ref{lem:osserman}, $x$ extends smoothly to $\Sigma$. Since the principal curvatures are opposite,
\[
 |dx|^2=-2K,\qquad 4\pi\deg G=-\int_{\Sigma^\circ}K\,dA=4\pi d .
\]
For $v\in C_c^\infty(\Sigma^\circ)$ and any smooth conformal metric $h$ on $\Sigma$, the second variation formula and conformal invariance give
\[
 \operatorname{Hess}_X A(vx,vx)=\int_{\Sigma^\circ}(|dv|^2+2Kv^2)\,dA
 =\int_\Sigma\bigl(|dv|_h^2-|dx|_h^2v^2\bigr)\,dA_h .
\]
Choose $\eta\in C^\infty(\R)$ equal to $0$ on $(-\infty,0]$ and $1$ on $[1,\infty)$. In disjoint coordinate discs $|u|<1$ centered at the~punctures~set
\[
 \chi_\epsilon(u)\coloneqq\eta\left(\frac{\log(|u|/\epsilon^2)}{\log(1/\epsilon)}\right)
 \qquad (0<\epsilon<1),
\]
extending by zero at the centers and by one outside the discs. Radial integration gives
\[
 \|d\chi_\epsilon\|_2^2+\|\Delta_h\chi_\epsilon\|_1
 =O\bigl(1/|\log\epsilon|\bigr).
\]
Thus for every $\varphi\in C^\infty(\Sigma)$ the product rule gives
\[
 \chi_\epsilon\varphi\to\varphi\quad\text{in }W^{1,2},\qquad
 L_x(\chi_\epsilon\varphi)\to L_x\varphi\quad\text{in }L^1 .
\]
The first convergence is uniform on the unit sphere of the negative spectral subspace of $L_x$. For small $\epsilon$, $\varphi\mapsto\chi_\epsilon\varphi$ maps this space onto an $i_x$-dimensional negative subspace (Lemma~\ref{lem:spectral-comparison}). Extension by zero gives $\Ind(X)\le i_x$, hence equality.

For a bounded solution of $L_xv=0$ on $\Sigma^\circ$, the second convergence gives
\[
 \int_\Sigma vL_x\varphi\,dA_h
 =\lim_{\epsilon\to0}\int_{\Sigma^\circ}vL_x(\chi_\epsilon\varphi)\,dA_h=0 .
\]
Elliptic regularity gives a smooth extension. Conversely every smooth solution on $\Sigma$ is bounded, so $\Nul_b(X)=n_x$.
\end{proof}

By \eqref{eq:gauss-comparison}, the equatorial splitting \eqref{eq:equatorial-normal} and Lemma~\ref{lem:spectral-comparison},
\[
 \Ind(X)=i_x=\Ind_E(\iota\circ x)-\Ind_E(x),\qquad
 \Nul_b(X)=n_x=\Nul_E(\iota\circ x)-\Nul_E(x).
\]

\begin{lemma}\label{lem:end-degree}
Let $m_j$ denote the pole order of $2\partial X$ at the $j$-th end. Then \textup{(cf.~\cite{gack,jm})}
\[
 m_j\ge2,\qquad d=g-1+\frac12\sum_{j=1}^N m_j\ge g+N-1 .
\]
If all ends are embedded, then $d=g+N-1$ and $m_j=2$ for every $j$. If $X$ is embedded, the end normals~are~parallel.
\end{lemma}
\begin{proof}
By Lemma~\ref{lem:osserman} and the Weierstrass representation in Lemma~\ref{lem:weierstrass} below, $2\partial X=Z\,dh$ is a meromorphic section of $K_\Sigma\otimes\C Z$ without zeros or poles on $\Sigma^\circ$. Completeness forces a pole at each end. At a simple pole the residue would be real by the period condition and null by conformality, hence zero. Thus $m_j\ge2$, and Lemma~\ref{lem:gauss-frame} gives
\[
 \sum_{j=1}^N m_j=-\deg(K_\Sigma\otimes\C Z)=2d-2g+2 .
\]
Jorge and Meeks~\cite{jm} proved that $d=g+N-1$ if all ends are embedded. In this case $\sum_j(m_j-2)=0$, so every pole is double. They also proved that the end normals are parallel if $X$ is embedded.
\end{proof}

By Lemmas~\ref{lem:end-degree} and~\ref{ex:torus-periods}, $d\ge g+N-1\ge g$ implies $\sigma_x=0$. For the normal summand of $\iota\circ x$ in $S^3(1)$, use the notation of Proposition~\ref{prop:gauss-index}. Combining its signature formula with \eqref{eq:spectral-defect} and \eqref{eq:gauss-comparison} gives
\begin{equation}\label{eq:gauss-signature}
 2d+g-1-\Ind(X)=p_-+p_0+k,\quad \Nul_b(X)-3=p_0+2k,\quad
 \sigma_x=0,\quad \sigma_{\iota\circ x}=p_+-p_- .
\end{equation}
Thus Choe's conjectured bound $\Ind(X)\le 2d-1$ is equivalent to $p_-+p_0+k\ge g$.

To realize $p_-=p_0=k=0$, we use the null vector $Z$ of Lemma~\ref{lem:gauss-frame}.

\begin{lemma}\label{lem:weierstrass}
A nonflat conformal minimal immersion with Gauss map $x$ satisfies $2\partial X=Z\,dh$. Conversely, if $Z\,dh$ is holomorphic and nowhere zero with vanishing real periods, then
\[
 X\coloneqq\operatorname{Re}\int Z\,dh
\]
is a single-valued conformal minimal immersion with unit normal $x$.
\end{lemma}
\begin{proof}
In a conformal coordinate $u$,
\[
 x\cdot X_u=0,\qquad X_{u\bar u}=0
 \quad\Longrightarrow\quad x_{\bar u}\cdot X_u=0 .
\]
Where $0<|G|<\infty$ and $dG\ne0$, \eqref{eq:gauss-E} gives $\C x_{\bar u}=\C Z$. Hence
\[
 X_u\in\{w\in\C^3:x\cdot w=Z\cdot w=0\}=\C Z .
\]
Since $Z_3=1$, taking the third component gives $2\partial X=Z\,dh$. This identity extends meromorphically throughout $\Sigma^\circ$.
Conversely, the vanishing real periods make $X$ single-valued. Since $Z\cdot Z=x\cdot Z=0$, the holomorphic form $2\partial X=Z\,dh$ gives a conformal minimal immersion with unit normal $x$.
\end{proof}

\begin{proof}[Proof of Theorem~\ref{thm:choe} for immersions]
The bound follows from Theorem~\ref{thm:spectral-sharp} and \eqref{eq:gauss-comparison}. For sharpness take $G$ as in \eqref{eq:cyclic-G} with $t=t_\ell$ determined by \eqref{eq:cyclic-period}. Remove the points over $0,\infty$ from $y^2=1+z^n$ and use the height differential from Section~\ref{subsec:sharpness},
\begin{equation}\label{eq:choe-data}
 dh=\mathrm i t\,dy,\qquad
 X\coloneqq\operatorname{Re}\int Z\,dh,\qquad
 Z\,dh\ \longleftrightarrow\ \mathrm i(z^{-m},t,-t^2z^{m})\,dy .
\end{equation}
As shown at the start of Section~\ref{subsec:sharpness}, \eqref{eq:cyclic-period} is the real period condition for \eqref{eq:choe-data}. The residues vanish by Lemma~\ref{lem:scalar-periods}, so the condition also holds around the punctures.

Away from the punctures, $0<|G|<\infty$ and $dy\ne0$. Thus $Z\,dh$ is holomorphic and nowhere zero there. Lemma~\ref{lem:weierstrass} gives the immersion. By Lemma~\ref{lem:cyclic-weights} and \eqref{eq:choe-data}, the pole orders of $Z\,dh$ are
\[
 -\operatorname{ord}_{z=0}(Z\,dh)=m-n+1,\qquad
 -\operatorname{ord}_{z=\infty}(Z\,dh)=(2m+n)/\delta+1 .
\]
Hence the metric $\tfrac12|Z\,dh|^2$ is complete and the total curvature is $-4\pi d$ with $d=2m$. For this family, the sharpness argument in Theorem~\ref{thm:spectral-sharp} and \eqref{eq:gauss-comparison} give, for all sufficiently large $\ell$,
\[
 (\Ind(X),\Nul_b(X))=(i_x,n_x)=(2d+g-1,3).\qedhere
\]
\end{proof}

For embeddings of positive genus we use a rotation to obtain a nonzero Jacobi period. The same rotation supplies the differential used in Section~\ref{subsec:small-necks}.

\begin{proposition}\label{prop:rotation-period}
Let $X:\Sigma^\circ\to\R^3$ be a nonflat conformal minimal immersion of a punctured compact Riemann surface. Suppose that the Gauss map of $X$ extends meromorphically to $x:\Sigma\to S^2(1)$. Choose a positively oriented orthonormal frame $(e_1,e_2,e_3)$. Let $G$ be the stereographic coordinate of $x$ and $dh\coloneqq2\partial X_3$. Put $\mathcal R\coloneqq e_3\times X$ and $v\coloneqq x\cdot\mathcal R$. If $v$ is bounded at the punctures, then $vx$ extends to a Jacobi field in the normal summand and
\begin{equation}\label{eq:choe-flux}
 \int_\gamma\mathcal D(vx)=\tfrac{\mathrm i}2 e_3\times\operatorname{Flux}(\gamma),\qquad
 \operatorname{Flux}(\gamma)\coloneqq\int_\gamma dX\circ j ,
\end{equation}
where $j$ is the complex structure and $\gamma$ any closed curve in $\Sigma^\circ$. Also, $U\coloneqq G\,dh/dG$ extends meromorphically~to~$\Sigma$ and
\[
 dU=2\mathrm i\theta_v\in\ker Q_G,\qquad
 \langle P_G(dU),[\gamma]\rangle=e_3\times\operatorname{Flux}(\gamma).
\]
\end{proposition}
\begin{proof}
The harmonic lift $\mathcal R$ of $vx$ satisfies $d\bp\mathcal R=0$. Where $0<|G|<\infty$ and $dG\ne0$, Lemma~\ref{lem:weierstrass} and~\eqref{eq:gauss-E}~give
\[
 2\partial\mathcal R=(e_3\times Z)\,dh=\mathrm i U\,dZ,\qquad dZ\in\Omega^{1,0}(\C x\oplus\C Z).
\]
Thus $\partial\mathcal R\in\overline{\X}$ on $\Sigma^\circ$ by continuity. By \eqref{eq:projected-differential}, \eqref{eq:squares} and \eqref{eq:equatorial-normal},
\[
 \mathcal D(vx)+d(P_+\mathcal R)=P\,d\mathcal R=\bp\mathcal R
 \quad\Longrightarrow\quad L_xv=0 .
\]
The bounded solution $v$ extends smoothly across the punctures by Lemma~\ref{lem:gauss-comparison}.

Since $\mathcal R$ is single-valued on $\Sigma^\circ$, taking periods gives \eqref{eq:choe-flux},
\[
 \int_\gamma\mathcal D(vx)=\int_\gamma\bp\mathcal R
 =\tfrac{\mathrm i}2\int_\gamma d\mathcal R\circ j
 =\tfrac{\mathrm i}2 e_3\times\operatorname{Flux}(\gamma).
\]

On the same regular set, $\partial\mathcal R=\overline{\mathcal D(vx)}+d(P_-\mathcal R)$ with $P_-\mathcal R\in\C Z$. Since $\partial\mathcal R=\tfrac{\mathrm i}2U\,dZ$, subtracting $\tfrac{\mathrm i}2d(UZ)$ leaves a $\C Z$-valued form. By uniqueness in the proof of Lemma~\ref{lem:period-correction},
\[
 Z\theta_v=\partial\mathcal R-\tfrac{\mathrm i}2d(UZ)
 =-\tfrac{\mathrm i}2 Z\,dU\quad\Longrightarrow\quad dU=2\mathrm i\theta_v .
\]
Thus $U$ extends meromorphically since $\theta_v$ has zero residues. By Lemma~\ref{lem:normal-jacobi-periods} and \eqref{eq:choe-flux}, $dU\in\ker Q_G$ and
\[
 \langle P_G(dU),[\gamma]\rangle
 =2\mathrm i\,\overline{\int_\gamma\mathcal D(vx)}
 =e_3\times\operatorname{Flux}(\gamma).
\]
Since $P_G(dU)$ is a class on $\Sigma$, the horizontal flux vanishes around each puncture.
\end{proof}

\begin{lemma}\label{lem:embedded-rotation}
Suppose that $X$ in Theorem~\ref{thm:choe} is embedded with $g\ge1$ and that $e_3$ is parallel to the end normals. Then $v\coloneqq x\cdot(e_3\times X)$ is bounded. For $U$ in Proposition~\ref{prop:rotation-period},
\begin{equation}\label{eq:rotation}
 [dU]=0,\qquad P_G(dU)=[Z\,dU]=e_3\times\operatorname{Flux}\ne0,\qquad dU\in\ker Q_G .
\end{equation}
In particular,
\[
 p_0\ge1,\qquad \rank_\C Q_G=p_++p_-=3g-p_0\le3g-1 .
\]
\end{lemma}
\begin{proof}
By Lemma~\ref{lem:end-degree}, $2\partial X$ has a double pole at each end. In a coordinate $u$ centered at an end, $x(0)=\pm e_3$,~so
\[
 |v|\le |X|\,|x\times e_3|=O(|u|^{-1})O(|u|)=O(1).
\]
If all fluxes were vertical, the vertical flux theorem \cite{HK97,pr} would imply that $X$ is a plane or a catenoid, contrary to $g\ge1$. Hence for some closed curve $\gamma\subset\Sigma^\circ$, Proposition~\ref{prop:rotation-period} gives
\[
 [dU]=0,\qquad \langle P_G(dU),[\gamma]\rangle=e_3\times\operatorname{Flux}(\gamma)\ne0 .
\]
Thus $dU\in\ker Q_G\setminus\ker P_G$, and Proposition~\ref{prop:gauss-index} yields
\[
 p_0=\dim_\C(\ker Q_G/\ker P_G)\ge1,\qquad
 \rank_\C Q_G=(3g+k)-(p_0+k)=3g-p_0 .\qedhere
\]
\end{proof}

\begin{proof}[Proof of Theorem~\ref{thm:choe} for embeddings]
Choose $e_3$ parallel to the end normals by Lemma~\ref{lem:end-degree}. By Lemma~\ref{lem:embedded-rotation}, $p_0\ge1$, and \eqref{eq:gauss-signature} yields
\[
 \Nul_b(X)=3+p_0+2k\ge4,
 \qquad \Ind(X)+\tfrac12\bigl(\Nul_b(X)-4\bigr) =2d+g-2-p_--\tfrac12(p_0-1)\le 2d+g-2 .\qedhere
\]
\end{proof}

\subsection{Embedded minimal surfaces of even index}\label{subsec:even}

For an embedding of positive genus with four ends, Lemma~\ref{lem:end-degree} gives $d=g+3$, so $2d-2=2g+4$. By \eqref{eq:gauss-signature} and $p_++p_-+p_0=3g$ from Proposition~\ref{prop:gauss-index}, the spectral conditions in Theorem~\ref{thm:even} are equivalent to the following~period~counts.
\[
 \bigl(\Ind(X),\Nul_b(X)\bigr)=(2d-2,4)
 \quad\Longleftrightarrow\quad (p_+,p_-,p_0,k)=(2g-1,g,1,0).
\]
We join parallel planes by small necks as in Traizet's construction.

Consider $N$ horizontal planes, one for each end, joined by $d$ necks. The genus is $g=d-N+1$, which we assume to be positive. The $i$th neck joins sheets $\ell_i$ and $\ell_i+1$ at the limiting position $p_i\in\C$. Every level between successive sheets has at least one neck. Let $J_\alpha$ be the set of necks meeting sheet $\alpha$. Their positions are distinct on that sheet. For a neck of size $c_{\ell_i}>0$, the limiting residues of $dh$ are $q_{\ell_i,i}\coloneqq-c_{\ell_i}$ and $q_{\ell_i+1,i}\coloneqq c_{\ell_i}$. Set $q_{\alpha i}\coloneqq0$ on all other sheets.

The height correction $B_i$ and the force $F_i$ come from the same logarithmic terms. With the neck sizes fixed, Wirtinger differentiation gives
\begin{equation}\label{eq:neck-height}
 B_i\coloneqq\frac1{c_{\ell_i}}
 \sum_{\alpha:\,i\in J_\alpha}\ \sum_{j\in J_\alpha\setminus\{i\}}
 q_{\alpha i}q_{\alpha j}\log|p_i-p_j|,\qquad
 F_i\coloneqq2c_{\ell_i}\frac{\partial B_i}{\partial p_i}
 =\sum_{\alpha:\,i\in J_\alpha}\ \sum_{j\in J_\alpha\setminus\{i\}}
 \frac{q_{\alpha i}q_{\alpha j}}{p_i-p_j}.
\end{equation}
We write all neck data as rows. For $p\coloneqq(p_i)$ and $F\coloneqq(F_i)$ put $D_pF\coloneqq(\partial F_j/\partial p_i)_{ij}$, acting on the right.

\begin{lemma}\label{lem:force-identities}
The matrix $D_pF$ is symmetric and
\[
 \sum_i F_i=0,\qquad
 \mathcal W(c)\coloneqq\sum_\alpha\sum_{i<j}q_{\alpha i}q_{\alpha j}=\sum_i p_iF_i .
\]
\end{lemma}
\begin{proof}
Pairing the $(i,j)$ and $(j,i)$ terms of \eqref{eq:neck-height} gives both identities on each sheet for arbitrary complex residues. Differentiation gives $\partial F_j/\partial p_i=\partial F_i/\partial p_j$ for $i\ne j$.
\end{proof}

We assume balance, nondegeneracy and strictly increasing logarithmic growths, i.e.,
\begin{equation}\label{eq:neck-hyp}
 F=0,\qquad \rank_\C D_pF=d-2,\qquad d\mathcal W_c\ne0,\qquad
 \sum_{i\in J_1}q_{1i}<\cdots<\sum_{i\in J_N}q_{Ni}.
\end{equation}

\begin{theorem}\label{thm:traizet}
Suppose that the neck positions on each sheet are distinct and that \eqref{eq:neck-hyp} holds. Then for all sufficiently small $t>0$ Traizet's construction \cite{traizet} gives a smooth family of complete embedded minimal surfaces $X_t$ of finite total curvature with genus $d-N+1$ and $N$ ends.
\end{theorem}

By Lemma~\ref{lem:end-degree}, the number of necks equals the degree of the Gauss map,
\[
 g=d-N+1,\qquad \deg G=g+N-1=d .
\]
We prove the following proposition in Section~\ref{subsec:small-necks}.

\begin{proposition}\label{prop:neck-inertia}
Suppose that \eqref{eq:neck-hyp} holds and that $B_i\ne B_j$ for two necks on the same level. For all sufficiently small $t>0$, the extended Gauss map $x$ of $X_t$ satisfies
\[
 \sigma_{\iota\circ x}=g-1,\qquad \Nul_b(X_t)=4 .
\]
\end{proposition}

\begin{lemma}\label{lem:four-planes}
For every $g\ge4$, there is a configuration of four planes that satisfies the hypotheses of Proposition~\ref{prop:neck-inertia}. The three successive levels have $3$, $2$ and $g-2$ necks, respectively.
\end{lemma}
\begin{proof}
Take $3,2,m$ necks on the successive levels, where $m\coloneqq g-2\ge2$ and $d=m+5=g+3$. Place the middle pair at $\pm1$ by translation and complex scaling. The outer levels share no sheet, so their force equations decouple. On the first level the orbits $\{0\}$ and $\{\pm a\}$ under $z\mapsto-z$ allow different heights.

Normalize $c_2=1$. The last two growths satisfy $2-mc_3<mc_3$ precisely when $c_3>1/m$. Choose \mbox{$c_3\in(1/m,1/(m-1))$} sufficiently close to $1/m$. By Lemma~\ref{lem:force-identities}, balance requires $\mathcal W(c)=0$, which reads
\begin{equation}\label{eq:neck-balance}
 6c_1(1-c_1)=2-2mc_3+m(m-1)c_3^2 .
\end{equation}
The right side decreases strictly on this interval from $(m-1)/m\in(0,1)$. The first growth inequality $-3c_1<3c_1-2$ selects the larger root $c_1\in(2/3,1)$, which increases strictly with $c_3$. For $c_3>1/m$ sufficiently close to $1/m$, we have
\[
 -3c_1<3c_1-2<2-mc_3<mc_3,\qquad
 \partial_{c_1}\mathcal W=12c_1-6\ne0 .
\]

On each outer level, let $P$ be the monic polynomial whose roots are the positions of the $n$ necks of size $c$. For distinct roots away from $\pm1$, \eqref{eq:neck-height} gives
\[
 F_i=2c^2\sum_{j\ne i}\frac1{p_i-p_j}-\frac{2cp_i}{p_i^2-1}
 =c^2\frac{P''(p_i)}{P'(p_i)}-\frac{2cp_i}{p_i^2-1},
\]
where the sum is over this level. Thus the outer balance equations reduce to
\begin{equation}\label{eq:neck-polynomial}
 \mathcal L P\coloneqq(z^2-1)P''-\frac2c zP'-n\left(n-1-\frac2c\right)P=0 .
\end{equation}
Indeed, $\deg \mathcal L P<n$ and
\[
 (\mathcal L P)(p_i)=\frac{(p_i^2-1)P'(p_i)}{c^2}\,F_i .
\]
On polynomials of degree less than $n$, $\mathcal L$ is triangular in the monomial basis with diagonal entries
\[
 (j-n)(j+n-1-2/c),\qquad 0\le j<n .
\]
They are nonzero since $2<2/c_1<3$ and $2/c_3>2m-2$. Thus there is a unique monic solution of degree $n$. A root of order $l$ at $\pm1$ would give $l-1=1/c$ by the lowest-order term, whereas $1/c_1\in(1,3/2)$ and $1/c_3\in(m-1,m)$. At any other multiple root the lowest-order term of $(z^2-1)P''$ could not cancel.

For the first-level necks at $p_i=a$ and $p_j=0$, \eqref{eq:neck-polynomial} and \eqref{eq:neck-height} give
\[
 P(z)=z(z^2-a^2),\quad a^2=\frac{3c_1}{3c_1-2},
 \qquad B_i-B_j=2c_1\log2-\log(a^2-1) =\log\bigl((3c_1-2)2^{2c_1-1}\bigr).
\]
By \eqref{eq:neck-balance} the difference increases strictly with $c_3$. We can therefore choose $c_3$ as above with $B_i\ne B_j$.

The outer forces vanish by \eqref{eq:neck-polynomial}. For the remaining forces $F_\pm$ at $\pm1$, Lemma~\ref{lem:force-identities} gives
\[
 F_++F_-=\sum_iF_i=0,\qquad F_+-F_-=\sum_i p_iF_i=\mathcal W=0 .
\]

Put $\mathbf1\coloneqq(1,\ldots,1)$. At fixed neck sizes, translation and scaling give
\[
 F(ap+b\mathbf1)=a^{-1}F(p)\quad(a\ne0)
 \quad\Longrightarrow\quad \operatorname{span}_\C\{\mathbf1,p\}\subseteq\ker D_pF
\]
since $F(p)=0$. Given $\dot p\in\ker D_pF$, subtract the unique affine variation making $\dot p_i=0$ at both middle necks. On each outer level, differentiate the identity for $(\mathcal LP)(p_i)$ at $\mathcal LP\equiv0$ to obtain
\[
 (\mathcal L\dot P)(p_i)=\frac{(p_i^2-1)P'(p_i)}{c^2}\,\dot F_i=0 .
\]
Since $P$ is monic, $\deg\dot P<n$. Thus $\mathcal L\dot P$ has degree less than $n$ and vanishes at all $n$ roots. Invertibility of $\mathcal L$ on~this~space~gives
\[
 \mathcal L\dot P=0\quad\Longrightarrow\quad\dot P=0
 \quad\Longrightarrow\quad\dot p_i=-\dot P(p_i)/P'(p_i)=0 .
\]
Hence $\ker D_pF=\operatorname{span}_\C\{\mathbf1,p\}$ and $\rank_\C D_pF=d-2$.
\end{proof}

\subsection{The period form for small necks}\label{subsec:small-necks}

We prove Proposition~\ref{prop:neck-inertia} and then apply it to the four planes of Lemma~\ref{lem:four-planes} to conclude the proof of Theorem~\ref{thm:even}. Choose $e_3$ parallel to the end normals.

By \eqref{eq:gauss-signature} and Lemma~\ref{lem:embedded-rotation} we need $g$ negative directions. The force term has negative index $d-2$. Restriction to the image of the coordinate map below can lower this index by at most $N-2$, so the force term alone guarantees only $(d-2)-(N-2)=g-1$ negative directions. A difference in neck heights supplies the missing negative direction in the limiting form on the ambient coordinate space.\pagebreak[3]

Give sheet $\alpha$ the sign $\varepsilon\coloneqq(-1)^{\alpha-1}$ and place its end at $z=\infty$. Suppressing the sheet index in $z_i(t),\lambda_i(t)$,~write
\begin{equation}\label{eq:neck-model}
 f(z)\coloneqq\sum_{i\in J_\alpha}\frac{\lambda_i}{z-z_i},\qquad
 G=(tf)^\varepsilon,\qquad v_\pm\coloneqq tG^{\mp1}.
\end{equation}
On this sheet $v_\varepsilon=1/f$ is a coordinate at each node. The gluing relation is $v_+v_-=t^2$.

\Needspace*{5\baselineskip}
\begin{lemma}\label{lem:traizet-data}
The surfaces $X_t$ constructed by Traizet~\cite[\S~3]{traizet} admit the model \eqref{eq:neck-model} with $v_+v_-=t^2$. On sheet~$\alpha$,
\begin{equation}\label{eq:neck-core}
 z_i\to\bar p_i\ (\alpha\text{ odd}),\quad z_i\to-p_i\ (\alpha\text{ even}),\quad
 \lambda_i\to q_{\alpha i},\quad
 dh=\left(\sum_{i\in J_\alpha}\frac{q_{\alpha i}}{z-z_i}+o(1)\right)dz .
\end{equation}
Away from the nodes and infinity, $dh/dz$ depends analytically on $z$, $t$ and the auxiliary parameters, including at $t=0$~\mbox{\cite[\S\S~3.3--3.4]{traizet}}. Along the solutions of the period equations, the auxiliary parameters converge to their limiting values as $|\log t|^{-1/2}\to0$. Thus \eqref{eq:neck-core} holds locally uniformly away from the nodes and infinity.
\end{lemma}

The horizontal projection explains the coordinate convention in \eqref{eq:neck-core}. Away from the zeros and poles of \mbox{$f_0\coloneqq\lim_{t\to0}f$}, we have $dh\to f_0\,dz$. By Lemma~\ref{lem:weierstrass},
\[
 2t\,d(X_{t,1}+\mathrm i X_{t,2})
 =t\bigl(\overline{dh/G}-G\,dh\bigr)
 \longrightarrow
 \begin{cases}
 d\bar z & (\alpha\text{ odd}),\\
 -dz & (\alpha\text{ even}).
 \end{cases}
\]

The nodes stay separated and $\lambda_i\to q_{\alpha i}\ne0$. Choose $\rho>0$ independent of $t$ so that the inverse charts $z(v_\varepsilon)$ are defined on $|v_\varepsilon|\le2\rho$ and the closed annuli $t^2/\rho\le |v_\varepsilon|\le\rho$ lie inside the necks. On each sheet join a common base point $o_\alpha$ to each $v_\varepsilon=\rho$ by paths varying continuously with $t$. Choose the paths and circles $|v_\varepsilon|=\rho$ in fixed compact sets away from infinity and the zeros, poles and critical points of $f_0$, with lengths uniformly bounded.

Orient each waist positively in $v_+$ and cross from odd to even along positive radii between the two outer paths. On each level choose a reference neck $i_0$. Crossing at $i\ne i_0$ and returning at $i_0$ gives a cycle dual to the waist at $i$, with positive intersection since the crossing points inward in $v_+$. 

Keeping the reference crossings fixed, we adjust the others in turn by adding $\sum_j n_{ij}(\text{waist }j)$ to crossing $i$. We choose the fixed integers $n_{ij}$ to cancel the intersection numbers with the preceding difference cycles, using only the waists dual to those cycles. This gives $d-(N-1)=g$ symplectic pairs.

For a complex-valued one-form $\nu$ smooth along the chosen waists and crossings, write
\[
 C_i(\nu)\coloneqq\int\limits_{\mathclap{\text{adjusted crossing }i}}\nu
 \qquad\text{and}\qquad
 \mu_i(\nu)\coloneqq\frac1{2\pi\mathrm i}\oint_i\nu .
\]
Let $\pi_0$ subtract the mean on each level and put
\begin{equation}\label{eq:neck-space}
 \mu(\nu)\coloneqq(\mu_i(\nu))_{i=1}^d,\qquad
 \mathcal P(\nu)\coloneqq(C_i(\nu))_{i=1}^d\pi_0,\qquad
 \rank\pi_0=g,\qquad L\coloneqq\log(1/t^2).
\end{equation}
The adjusted crossings on each level have common endpoints. Thus $\mathcal P_i(\nu)$ is the mean of the periods $C_i(\nu)-C_j(\nu)$ over all $j$ with $\ell_j=\ell_i$. This gives the endpoint formula $\mu(dH)=\mathcal P(dH)=0$ for any single-valued $H$ smooth near the crossings and waists. For meromorphic $\nu$ with zero residues, both rows depend only on $[\nu]\in H^1(\Sigma,\C)$, and
\[
 \mathcal P(\bar\nu)=\overline{\mathcal P(\nu)},\qquad \mu(\bar\nu)=-\overline{\mu(\nu)} .
\]

\begin{lemma}\label{lem:neck-pairing}
For a meromorphic differential $\nu$ with zero residues, regular along the chosen waists and crossings, $\mu(\nu)\pi_0=\mu(\nu)$ and
\[
 Q(\nu)=\frac1{2\pi}\operatorname{Im}\sum_i\overline{2\pi\mathrm i\mu_i(\nu)}\,\mathcal P_i(\nu)
 =-\operatorname{Re}\bigl(\mu(\nu)\mathcal P(\nu)^*\bigr).
\]
In particular, for $\theta\in\Theta_G$,
\begin{equation}\label{eq:neck-periods}
 Q_G(\theta)=-\operatorname{Re}\bigl(\mu(\theta)\mathcal P(\theta)^*\bigr)
 -\tfrac12\operatorname{Re}\bigl( \mu(\theta/v_-)\mathcal P(v_+\theta)^* +\mathcal P(v_-\theta)\mu(\theta/v_+)^*\bigr).
\end{equation}
\end{lemma}
\begin{proof}
The waists on each level bound the sheets on one side, so
\[
 \sum_{\ell_i=\ell}\mu_i(\nu)=0\quad\Longrightarrow\quad
 \sum_{\ell_i=\ell}\mu_i(\nu)\overline{C_i(\nu)}
 =\sum_{\ell_i=\ell}\mu_i(\nu)\overline{(C_i(\nu)-b)}
 \quad(b\in\C).
\]
Apply the period formula \eqref{eq:period-sum}, in the normalization of Lemma~\ref{lem:gauss-pairing}, to the period pairs $(2\pi\mathrm i\mu_i(\nu),C_i(\nu)-C_{i_0}(\nu))$, $i\ne i_0$. Replacing $C_{i_0}(\nu)$ by the level mean gives $\mathcal P(\nu)$ as in \eqref{eq:neck-space}. Apply the resulting formula to the three terms of \eqref{eq:gauss-N} and use $v_+v_-=t^2$. Conjugating one horizontal product inside its real part puts both factors involving $v_-$ on the left.
\end{proof}

The height differential $dh$ may have residues at the ends. For $\nu$ holomorphic on the necks and paths, let $H_{\varepsilon,i}$ be its primitive vanishing at $o_\alpha$, continued along the chosen path and then counterclockwise around $|v_\varepsilon|=\rho$. Subtracting $\varepsilon\mu_i(\nu)\log v_\varepsilon$ gives a single-valued function with Laurent constant
\[
 C^0_{\varepsilon,i}(\nu)\coloneqq\frac1{2\pi}\int_0^{2\pi}
 \bigl[H_{\varepsilon,i}(\rho e^{\mathrm i\phi})-\varepsilon\mu_i(\nu)(\log\rho+\mathrm i\phi)\bigr]\,d\phi .
\]

\begin{lemma}\label{lem:height-differences}
For $\nu$ holomorphic on the necks and along the chosen paths, the adjusted \mbox{crossings satisfy}
\[
 C_i(\nu)=C^0_{+,i}(\nu)-C^0_{-,i}(\nu)-L\mu_i(\nu)+2\pi\mathrm i\sum_{j=1}^d n_{ij}\mu_j(\nu).
\]
For the height differential,
\[
 r\coloneqq L\mu(dh)\pi_0\longrightarrow r_0\coloneqq
   \bigl((-1)^{\ell_i}B_i\bigr)_{i=1}^d\pi_0 .
\]
Thus $r_0\ne0$ is precisely the height condition in Proposition~\ref{prop:neck-inertia}.
\end{lemma}
\begin{proof}
After subtracting the logarithmic terms, the two primitives have the same differential on the common annulus under \mbox{$v_-=t^2/v_+$}. Their difference is therefore constant, so the nonconstant Laurent terms cancel. \mbox{The logarithmic terms give}
\[
 \mu_i(\nu)\log t^2=-L\mu_i(\nu).
\]
The added waists contribute $O(|\mu(\nu)|)$, purely imaginary for real $\mu(\nu)$. For $dh$ we have
\[
 \mu(dh)\in\R^d,\qquad \operatorname{Re}\mathcal P(dh)=0,\qquad
 L\mu(dh)\pi_0=\operatorname{Re}\bigl(C^0_{+,i}(dh)-C^0_{-,i}(dh)\bigr)_i\pi_0 .
\]
Integrate \eqref{eq:neck-core} along the chosen paths, subtract $\varepsilon\mu_i(dh)\log v_\varepsilon$ from the primitive and average the real part on $|v_\varepsilon|=\rho$. Applying the mean value property to $\log\bigl|(z(v_\varepsilon)-z_i)/v_\varepsilon\bigr|$ and $\log|z(v_\varepsilon)-z_j|$~$(j\ne i)$, we obtain, up to a constant common to all necks on the sheet,
\[
 \operatorname{Re}C^0_{\varepsilon,i}(dh)=q_{\alpha i}\log c_{\ell_i}
 +\sum_{j\in J_\alpha\setminus\{i\}}q_{\alpha j}\log|p_i-p_j|+o(1).
\]
For each fixed $t$, $\pi_0$ removes the constants on both sheets and the first term, which is constant on each level of a given sheet. Since $q_{\alpha i}=\varepsilon(-1)^{\ell_i}c_{\ell_i}$, \eqref{eq:neck-height} gives the stated limit.
\end{proof}

The horizontal products in \eqref{eq:neck-periods} pair opposite sides of each neck. By \eqref{eq:rotation}, $dU\in\ker Q_G\setminus\ker P_G$. Adding a multiple of $dU$ preserves the scalar periods and the value of $Q_G$ but changes the horizontal periods. For $\theta_-\in\Theta_G$ put $y\coloneqq\sqrt L\,\mu(\theta_-)$. On the odd side,
\[
 U=-v_+\,\frac{dh}{dv_+},\qquad
 C^0_{+,i}(dU)=-\mu_i(dh)-U(o_\alpha),\qquad
 \bigl(C^0_{+,i}(dU)\bigr)_i\pi_0=-\mu(dh)\pi_0=-r/L .
\]
To match the scale of $-L\mu(\theta_-)=-\sqrt L\,y$, take $s\in\C$ and set
\[
 \theta_+\coloneqq\theta_--L^{3/2}s\,dU,\qquad
 \bigl(C^0_{+,i}(\theta_-)-C^0_{+,i}(\theta_+)\bigr)_i\pi_0=-\sqrt L\,sr .
\]
In particular, $\sqrt L\,\mu(\theta_+)=y$ and
\[
 [\theta_+]=[\theta_-],\qquad Q_G(\theta_+)=Q_G(\theta_-),\qquad
 P_G\theta_+-P_G\theta_-=-L^{3/2}s\,P_G(dU)\ne0\quad(s\ne0).
\]
The rotation differential itself is a null direction. The additional negative direction will come from the coupling of $s$ with $y$ through the height difference $r$.

We approximate the horizontal crossing periods by nodal values of rational functions, retaining one integration constant per sheet. We have $v_+\theta_+=t\theta_+/G$ and $v_-\theta_-=tG\theta_-$. On the necks $G=t/v_+=v_-/t$ is unramified. Elsewhere $G$ is a M\"obius transform of $f$, with ramification order $b_p\coloneqq\operatorname{ord}_p(df)$. Thus $\theta_\varepsilon\in\Theta_G$ gives
\[
 \operatorname{Res}_p(\varepsilon v_\varepsilon\theta_\varepsilon)=0,\qquad
 \operatorname{ord}_p(\varepsilon v_\varepsilon\theta_\varepsilon)\ge-b_p-1 .
\]
Integrating the principal parts in $z-z(p)$ at finite poles and in $1/z$ at infinity gives a rational function $u$ on each sheet, unique up to a constant, with
\[
 \varepsilon v_\varepsilon\theta_\varepsilon-du\ \text{regular off the necks},\qquad
 \operatorname{ord}_p u\ge-b_p .
\]
Since $\operatorname{ord}_p u+\operatorname{ord}_p(df)\ge0$, $u\,df$ is regular off the nodes, including at infinity. All poles of $u$ lie outside the nodal discs, so $u$ is holomorphic on $|v_\varepsilon|\le\rho$ at each node. For each $i$, we use the data on the unique sheet $\alpha$ of sign $\varepsilon$ meeting neck $i$. The values $a_{\varepsilon,i}\coloneqq u(z_i)$ define the linear map
\[
 \Theta_G\oplus\C\oplus\C^N \longrightarrow \C^{2d}\oplus\im\pi_0\oplus\C,
 \qquad (\theta_-,s,\text{integration constants})\longmapsto(a_+,a_-,y,s).
\]

For fixed $\theta_-$ and integration constants, $s$ enters $a_+$ through $\theta_+$, while $Q_G(\theta_-)$ is independent of $s$. The second estimate in \eqref{eq:neck-cross} below gives, uniformly for bounded $(a_+,a_-,y,s)$,
\[
 \mathcal P(v_\varepsilon\theta_\varepsilon)=a_\varepsilon\pi_0+O(t)\qquad(t\to0).
\]

\begin{lemma}\label{lem:neck-expansion}
For small $t>0$ the coordinate map is injective. As $t\to0$, uniformly for bounded coordinates,
\begin{equation}\label{eq:neck-vertical}
 Q_G(\theta_-)=|y+sr|^2-|sr|^2-\operatorname{Re}(a_-D_pF\,a_+^*)+o(1).
\end{equation}
\end{lemma}

\begin{proof}[Proof of Proposition~\ref{prop:neck-inertia} assuming Lemma~\ref{lem:neck-expansion}]
Let $E_t$ be the image of the coordinate map. By injectivity and \mbox{Proposition~\ref{prop:gauss-index}},
\[
 \dim_\C\Theta_G=3g+k,\qquad
 \operatorname{codim}_\C E_t=(2d+g+1)-(3g+k+N+1)=N-2-k .
\]
By Lemma~\ref{lem:height-differences}, $r\to r_0\ne0$. In the limiting form $Q_0$ of \eqref{eq:neck-vertical}, the force term has Hermitian matrix
\[
 -\tfrac12\begin{pmatrix}0&D_pF\\ (D_pF)^*&0\end{pmatrix}
 \qquad\text{in the variables }(a_-,a_+).
\]
It has rank $2(d-2)$ by \eqref{eq:neck-hyp}, and $a_+\mapsto-a_+$ reverses the sign of the force term. Its positive and negative indices are therefore equal.

Since $0\ne r_0\in\im\pi_0$, the change $(y,s)\mapsto(y+sr_0,s)$ diagonalizes the remaining block. The positive and negative indices of $Q_0$ are therefore
\[
 (d-2,d-2)+(g,1)=(d-2+g,d-1).
\]
The extra negative line in the ambient space is given by $a_-=a_+=0$ and $y=-sr_0$, with $Q_0=-|sr_0|^2$.

To estimate the indices on $E_t$, we intersect fixed maximal positive and negative subspaces of $Q_0$ with $E_t$. Each dimension drops by at most $N-2-k$, and the uniform $o(1)$ in \eqref{eq:neck-vertical} preserves the strict signs on the unit spheres. Hence the map to $P_G\theta_-$ is injective on each intersection, giving
\[
 p_+\ge g+d-2-(N-2-k)=2g-1+k,
 \qquad p_-\ge 1+d-2-(N-2-k)=g+k .
\]
The rank bound in Lemma~\ref{lem:embedded-rotation} now gives
\[
 3g-1\ge\rank_\C Q_G=p_++p_-\ge(2g-1+k)+(g+k)=3g-1+2k .
\]
Thus $k=0$ and equality holds throughout. Hence $p_+=2g-1$, $p_-=g$ and $p_0=3g-p_+-p_-=1$. By \eqref{eq:gauss-signature}, $\sigma_{\iota\circ x}=g-1$ and $\Nul_b(X_t)=4$.
\end{proof}

\begin{proof}[Proof of Lemma~\ref{lem:neck-expansion}]
Fix a sign $\varepsilon$ and put $v\coloneqq v_\varepsilon$ on each sheet of this sign. For a rational function $u$ regular near the nodes, write
\[
 \begin{aligned}
 z(v)&=z_i+\lambda_i v+F_{\alpha i}v^2+O(v^3),&
 F_{\alpha i}&\coloneqq\sum_{j\in J_\alpha\setminus\{i\}}\frac{\lambda_i\lambda_j}{z_i-z_j},\\
 u(z(v))&=a_i+\xi_i v+\eta_i v^2+O(v^3),&
 a_i&\coloneqq u(z_i).
 \end{aligned}
\]
The first expansion follows from $vf=1$. We will use the same period calculation for $v_\varepsilon\theta_\varepsilon$ and $v_+dh$.

Let $\nu$ be holomorphic on the necks and along the outer paths and circles. On each sheet of sign $\varepsilon$ let $D_i$ be the disc bounded by $|v|=t^2/\rho$. Suppose that
\[
 \begin{aligned}
 &\varepsilon\nu-du\ \text{is holomorphic outside the discs, including at infinity},\\
 &u\ \text{is holomorphic on }|v|\le\rho,\qquad
 \nu=O(\mathcal E)\,d\tilde z\ \text{on the opposite outer paths and circles}.
 \end{aligned}
\]
Here $\tilde z$ is the coordinate on the opposite sheet. Since $v v_{-\varepsilon}=t^2$,
\[
 \oint_{\partial D_i}|\nu|=\oint_{|v_{-\varepsilon}|=\rho}|\nu|=O(\mathcal E).
\]
Since $(\varepsilon\nu-du)/dz=O(z^{-2})$ at infinity, for $z$ on the outer paths and circles, the exterior Cauchy formula gives
\[
 \frac{(\varepsilon\nu-du)(z)}{dz}=\frac1{2\pi\mathrm i}\sum_i\oint_{\partial D_i}\frac{(\varepsilon\nu-du)(w)}{z-w}
 =\frac{\varepsilon}{2\pi\mathrm i}\sum_i\oint_{\partial D_i}\frac{\nu(w)}{z-w}=O(\mathcal E),
\]
where $\partial D_i$ is counterclockwise. The integrals involving $du$ vanish since $u$ is regular in each $D_i$. The outer curves have uniformly bounded length and stay a fixed positive distance from the discs.

Integrating against $1,v^{-1},v^{-2}$ on $|v|=\rho$ with waist orientation $\varepsilon$ gives the first estimate below. The second follows by averaging primitives.
\begin{equation}\label{eq:neck-tails}
 \bigl(\mu_i(\nu),\mu_i(\nu/v),\mu_i(\nu/v^2)\bigr)=(0,\xi_i,2\eta_i)+O(\mathcal E),\qquad
 \mathcal P(\nu)=(a_i)_i\pi_0+O(L\mathcal E).
\end{equation}
Indeed, $\mu_i(\nu)=O(\mathcal E)$ and the mean of $u(z(v))$ is $a_i$. Thus
\[
 C^0_{\varepsilon,i}(\nu)=\varepsilon\bigl(a_i-u(o_\alpha)\bigr)+O(\mathcal E),\qquad
 C^0_{-\varepsilon,i}(\nu)=O(\mathcal E).
\]
In Lemma~\ref{lem:height-differences} the signs cancel in $C^0_{+,i}-C^0_{-,i}$, and $\pi_0$ removes the sheet constants. The logarithmic term is $O(L\mathcal E)$ and the added waists contribute $O(\mathcal E)$.

We first take $\nu=v_\varepsilon\theta_\varepsilon$. The function $u$ in the coordinate construction is regular on $|v|\le\rho$ and satisfies $a_i=a_{\varepsilon,i}$. By construction $\varepsilon v\theta_\varepsilon-du$ is regular off the discs. Let $M$ be the maximum of $|v_\varepsilon\theta_\varepsilon/dz|$ on the outer paths and circles over all sheets, using the sign of each sheet. On fixed neighborhoods of these curves, \eqref{eq:neck-model}, \eqref{eq:neck-core} and Cauchy's estimate give
\[
 |v_\varepsilon|,\,|f'|\ge c>0,\qquad U=\frac{G\,dh}{dG}=\varepsilon f\,\frac{dh}{df},\qquad dU=O(1)\,dz .
\]
On the opposite outer paths and circles the same differential satisfies
\[
 \nu=v_\varepsilon\theta_\varepsilon
 =\frac{t^2}{v_{-\varepsilon}}\bigl(\theta_{-\varepsilon}-\varepsilon L^{3/2}s\,dU\bigr)
 =O(\mathcal E)\,d\tilde z,\qquad \mathcal E\coloneqq t^2(M+L^{3/2}|s|).
\]
In particular, \eqref{eq:neck-tails} gives $\xi_i=\mu_i(\theta_\varepsilon)+O(\mathcal E)=y_i/\sqrt L+O(\mathcal E)$.
To bound $M$ in terms of the coordinates, put $\omega\coloneqq-u\,df$. As noted above, $\omega$ is regular off the nodes. Near each node $v=1/f$~gives
\[
 \omega=u(z(v))\,\frac{dv}{v^2},\qquad
 \operatorname{Res}_{z_i}\omega=\xi_i,\qquad
 \sum_{i\in J_\alpha}\xi_i=0 .
\]
The coefficient of $(z-z_i)^{-2}dz$ is $\lambda_i a_i$. Since the sphere has no holomorphic differentials, matching principal parts gives
\[
 \omega=\sum_{j\in J_\alpha}\left(
      \frac{\lambda_j a_j}{(z-z_j)^2}+\frac{\xi_j}{z-z_j}\right)dz .
\]
On the outer curves $f\to f_0$ in $C^2$ and $|f'|\ge c>0$. Thus $u=-\omega/df$ gives
\[
 \|u\|_{C^1}\le C\sum_{i\in J_\alpha}(|a_i|+|\xi_i|),\qquad
 M\le C\bigl(|a_+|+|a_-|+|y|/\sqrt L+\mathcal E\bigr)
\]
by \eqref{eq:neck-tails} and the exterior Cauchy estimate. For $Ct^2\le\tfrac12$,
\[
 \tfrac12 M\le (1-Ct^2)M\le C\bigl(|a_+|+|a_-|+|y|/\sqrt L+t^2L^{3/2}|s|\bigr).
\]
\tolerance=500\relax Zero coordinates give $M=0$, hence $\theta_\pm=0$ by analytic continuation and all integration constants vanish. \mbox{For bounded coordinates,}
\[
 M=O(1),\qquad \mathcal E=O(t^2L^{3/2})=O(t/L),\qquad L\mathcal E=O(t).
\]

Fix $t$ and vary the parameters $(z_j,\lambda_j)_j$ in \eqref{eq:neck-model} in the direction $(a_j,\xi_j)_j$. The partial fractions above give $\dot f\,dz=\omega$. Since $F_{\alpha i}=\tfrac12\operatorname{Res}_{z_i}(f^2\,dz)$, differentiation on a fixed small circle enclosing only $z_i$ gives
\begin{equation}\label{eq:neck-b}
 \sum_{j\in J_\alpha}\bigl(a_j\partial_{z_j}+\xi_j\partial_{\lambda_j}\bigr)F_{\alpha i}
 =\operatorname{Res}_{z_i}(f\omega)
 =\operatorname{Res}_{v=0}\frac{u(z(v))}{v^3}\,dv=\eta_i .
\end{equation}
For the force term alone, separation of the nodes and $\xi_j=O(L^{-1/2})$ give
\[
 \eta_i=\sum_{j\in J_\alpha}a_j\partial_{z_j}F_{\alpha i}+O(L^{-1/2}).
\]

Since $M=O(1)$, averaging on the outer circles gives $C^0_{-,i}(\theta_-),C^0_{+,i}(\theta_+)=O(1)$. The added waists contribute $O(L^{-1/2})$. Apply Lemma~\ref{lem:height-differences} to $\theta_-$, writing $\theta_-=\theta_++L^{3/2}s\,dU$ on the odd side. This gives
\[
 \mathcal P(\theta_-)=-L\mu(\theta_-)+L^{3/2}s\bigl(C^0_{+,i}(dU)\bigr)_i\pi_0+O(1).
\]
Using $\bigl(C^0_{+,i}(dU)\bigr)_i\pi_0=-r/L$ and \eqref{eq:neck-tails}, we get
\begin{equation}\label{eq:neck-cross}
 \mathcal P(\theta_-)=-\sqrt L(y+sr)+O(1),\qquad
 \mathcal P(v_\varepsilon\theta_\varepsilon)=a_\varepsilon\pi_0+O(t).
\end{equation}
Apply \eqref{eq:neck-periods} to $\theta_+$. Since $\theta_+-\theta_-=-L^{3/2}s\,dU$, the endpoint formula with $H=U$ gives
\[
 -\operatorname{Re}\bigl(\mu(\theta_+)\mathcal P(\theta_+)^*\bigr)
 =-\operatorname{Re}\bigl(\mu(\theta_-)\mathcal P(\theta_-)^*\bigr)
 =|y|^2+\operatorname{Re}(\bar s\,y\cdot r)+o(1).
\]
We use the following three identities. The first follows from the reality of $P_G(dU)$ in \eqref{eq:rotation}.
\[
 [v_-dU]=-\overline{[v_+\,dU]},\qquad
 v_-v_+=t^2,\qquad \mu(\bar\nu)=-\overline{\mu(\nu)} .
\]
Thus substituting $\theta_+=\theta_--L^{3/2}s\,dU$ in the two left factors of the horizontal products gives
\[
 \begin{pmatrix}\mu(\theta_+/v_-)\\ \mathcal P(v_-\theta_+)\end{pmatrix}
 =\begin{pmatrix}\mu(\theta_-/v_-)\\ \mathcal P(v_-\theta_-)\end{pmatrix}
 -L^{3/2}s\begin{pmatrix}
 \overline{\mu(dU/v_+)}\\ -\overline{\mathcal P(v_+\,dU)}
 \end{pmatrix}.
\]
For the terms without the explicit factor $L^{3/2}s$, write $D_pF=D_{\rm even}+D_{\rm odd}$ for the contributions of even and odd sheets. The position derivatives of $F_{\alpha i}$ involve only squared differences, so $z_i\to-p_i$ introduces no sign on the even sheets. By \eqref{eq:neck-core}, \eqref{eq:neck-tails} and \eqref{eq:neck-b},
\[
 \tfrac12\mu(\theta_-/v_-)=a_-D_{\rm even}+o(1),\qquad
 \tfrac12\mu(\theta_+/v_+)=a_+\overline{D_{\rm odd}}+o(1).
\]
Both matrices are symmetric, so $(\overline{D_{\rm odd}})^*=D_{\rm odd}$. The waist rows have zero level sums by Lemma~\ref{lem:neck-pairing}. \mbox{Hence \eqref{eq:neck-cross} gives}
\[
 -\tfrac12\operatorname{Re}\bigl(\mu(\theta_-/v_-)\,a_+^*
       +a_-\,\mu(\theta_+/v_+)^*\bigr)+o(1)
 =-\operatorname{Re}(a_-D_pF\,a_+^*)+o(1).
\]

With the complex bilinear dot product, the contribution proportional to $s$ is
\[
 \tfrac12 L^{3/2}\operatorname{Re}(\bar s\,\mathcal B),\qquad
 \mathcal B\coloneqq\mu(dU/v_+)\cdot\mathcal P(v_+\theta_+)-\mu(\theta_+/v_+)\cdot\mathcal P(v_+\,dU).
\]
The factor $L^{3/2}$ requires an error $o(L^{-3/2})$ in $\mathcal B$, so we retain the exact value of $\eta_i$ in \eqref{eq:neck-b} before taking limits. The force approximation alone would cost $O(L^{-1/2})$. By Lemma~\ref{lem:neck-pairing}, both waist rows have zero level sums, so we can drop $\pi_0$ from the crossing rows before estimating the products.

For $v_+=t/G$ we have
\[
 U=G\,\frac{dh}{dG}=-v_+\,\frac{dh}{dv_+},\qquad \frac{dU}{v_+}=d\left(\frac{U}{v_+}\right)-\frac{dh}{v_+} .
\]
Since $dU\in\Theta_G$ and $v_+\,dU-v_+\,dh=d(v_+U)$, the endpoint formula with $H=v_+U$ gives
\[
 \operatorname{Res}_p(v_+\,dh)=\operatorname{Res}_p(v_+\,dU)=0,\qquad
 \mathcal P(v_+\,dU)=\mathcal P(v_+\,dh).
\]
On each odd sheet $G(\infty)=0$, so $dh/G$ has the largest pole order among the components of $Z\,dh$. By Lemma~\ref{lem:end-degree}, $v_+dh=t\,dh/G$ has a double pole there, with principal part $b_\alpha\,dz$ since its residue vanishes. Thus
\[
 v_+dh-b_\alpha\,dz\ \text{is regular off the discs},\qquad
 v_+dh=(t^2/v_-)\,dh=O(t^2)\,d\tilde z\ \text{on the opposite outer curves}.
\]
Apply \eqref{eq:neck-tails} to $v_+dh$ with $b_\alpha z$ in place of $u$. On the odd outer curves the Cauchy estimate and \eqref{eq:neck-core} give \mbox{$b_\alpha=v_+\,dh/dz+O(t/L)=O(1)$}. Since $t^2=O(t/L)$, both applications give the same error bounds. Using the identities for $dU$, we obtain
\[
 \begin{aligned}
 (\mu_i(\theta_+),\mu_i(\theta_+/v_+))&=(\xi_i,2\eta_i)+O(t/L),&
 \mathcal P(v_+\theta_+)&=a_+\pi_0+O(t),\\
 (\mu_i(dh),\mu_i(dU/v_+))&=b_\alpha(\lambda_i,-2F_{\alpha i})+O(t/L),&
 \mathcal P(v_+dU)&=(b_\alpha z_i)_i\pi_0+O(t).
 \end{aligned}
\]

Each neck meets one odd sheet. Substitution gives
\[
 \mathcal B=-2\sum_{\alpha\ {\rm odd}}b_\alpha\sum_{i\in J_\alpha}
 (F_{\alpha i}a_i+z_i\eta_i)+O(t).
\]
On each odd sheet take $\omega=-u\,df$ for the function $u$ associated with $\theta_+$. Since $\omega$ is regular off the nodes and $zf=O(1)$ at infinity, the residue theorem and the expansions of $z(v)$ and $u(z(v))$ give
\begin{equation}\label{eq:neck-projection}
 0=\sum_{i\in J_\alpha}\operatorname{Res}_{z_i}(zf\omega)
 =\sum_{i\in J_\alpha}\operatorname{Res}_{v=0}\frac{z(v)u(z(v))}{v^3}\,dv
 =\sum_{i\in J_\alpha}(z_i\eta_i+\lambda_i\xi_i+F_{\alpha i}a_i).
\end{equation}
Using \eqref{eq:neck-projection}, $\xi_i=y_i/\sqrt L+O(t/L)$, $\mu_i(dh)=b_\alpha\lambda_i+O(t/L)$ and $y\pi_0=y$, we obtain
\[
 \mathcal B=2\sum_{\alpha\ {\rm odd}}b_\alpha\sum_{i\in J_\alpha}\lambda_i\xi_i+O(t)
 =\frac{2}{\sqrt L}\,y\cdot\mu(dh)+O(t)
 =\frac{2}{L^{3/2}}\,y\cdot r+O(t).
\]
Now $\tfrac12 L^{3/2}\mathcal B=y\cdot r+O(tL^{3/2})=y\cdot r+o(1)$. Thus the two contributions involving $y,s$ add up, modulo~$o(1)$,~to
\[
 \underbrace{|y|^2+\operatorname{Re}(\bar s\,y\cdot r)}_{\text{vertical}}
 +\underbrace{\operatorname{Re}(\bar s\,y\cdot r)}_{\text{horizontal}}
 =|y+sr|^2-|sr|^2 .
\]
Together with the force term this proves \eqref{eq:neck-vertical}. Since the nodes on each sheet stay separated, \eqref{eq:neck-core} ensures uniform convergence of this term on the unit coordinate ball, where all other errors are $O(L^{-1/2}+tL^{3/2})$.
\end{proof}

\begin{proof}[Proof of Theorem~\ref{thm:even}]
For $g\ge4$, applying Theorem~\ref{thm:traizet} to the configuration in Lemma~\ref{lem:four-planes} gives complete embedded minimal surfaces $X_t$ of genus $g$ with four ends. By Lemma~\ref{lem:end-degree}, $d=g+3$ and the total curvature is $-4\pi(g+3)$. Proposition~\ref{prop:neck-inertia} and \eqref{eq:gauss-comparison}--\eqref{eq:gauss-signature} give
\[
 n_x=\Nul_b(X_t)=4,\qquad \sigma_x=0,\qquad \sigma_{\iota\circ x}=g-1.
\]
Since $\sigma_{\iota\circ x}-\sigma_x=g-1=-\chi(\Sigma)/2$, the period term in \eqref{eq:equator-period} cancels the Euler characteristic term. Using \mbox{$\Area(x)=4\pi d$},~we~obtain
\[
 \Ind(X_t)+2=i_x+\tfrac12 n_x
 =2d+\frac{1-g}{2}+\frac{g-1}{2}=2d .
\]
Thus $\Ind(X_t)=2d-2=2g+4$, giving every even integer at least $12$.
\end{proof}

\section*{Statements and Declarations}
\paragraph*{Author contributions}
All authors contributed equally to this work and are listed in alphabetical order by~\mbox{surname}.

\paragraph*{Declaration of competing interest}
The authors have no conflicts to disclose.

\paragraph*{Acknowledgment}
This work is supported by the NSFC (Nos.~12571057, 11871445), the Project of Stable Support for Youth Team in Basic Research Field, CAS (YSBR-001), and the Fundamental Research Funds for the Central Universities (No.~WK0010000081).

\paragraph*{Data availability}
No data were used in this study.

\paragraph*{AI use declaration}
The authors obtained formula~\eqref{eq:energy} for harmonic two-spheres without AI assistance. They made extensive use of ChatGPT (OpenAI) in developing the general formula~\eqref{eq:main-identity} and its applications.\vadjust{\vskip\parskip}
{\hyphenpenalty=10000\relax ChatGPT assisted with mathematical exploration, the development and verification of proof strategies, the search for counterexamples and gaps in the arguments, literature searches and language editing. The authors take full responsibility for the~final~manuscript.\looseness=1\par}

\renewcommand{\bibfont}{\fontsize{9.5}{11}\selectfont}
\setlength{\bibsep}{1.65pt plus .4pt minus .4pt}


\begin{thebibliography}{63}
\frenchspacing
\rightskip=0pt plus 1fil\relax
\hyphenpenalty=10000\relax
\exhyphenpenalty=10000\relax
\interlinepenalty=10000\relax
\newcommand{\journalurl}[5]{\href{#1}{\mbox{#2 #3 (#4) #5}}}
\newcommand{\journalref}[5]{\journalurl{https://doi.org/#1}{#2}{#3}{#4}{#5}}
\newcommand{\preprintref}[3]{preprint, \mbox{\href{#1}{#2} (#3)}}
\newcommand{\arxivref}[2]{\preprintref{https://arxiv.org/abs/#1}{arXiv:#1}{#2}}
\newcommand{\hexagonref}[2]{\preprintref{https://hexagonmath.org/#1}{Hexagon:#1}{#2}}

\bibitem{calabi} E.~Calabi, Minimal immersions of surfaces in Euclidean spheres,
  \journalref{10.4310/jdg/1214427884}{J. Differential Geom.}{1}{1967}{111--125}.
\bibitem{bo} S.~Bando, Y.~Ohnita, Minimal 2-spheres with constant curvature in $P_n(\C)$,
  \journalref{10.2969/jmsj/03930477}{J. Math. Soc. Japan}{39}{1987}{477--487}.
\bibitem{bjrw} J.~Bolton, G.R.~Jensen, M.~Rigoli, L.M.~Woodward, On conformal minimal immersions of $S^2$ into $\CP^n$,
  \journalref{10.1007/BF01458531}{Math. Ann.}{279}{1988}{599--620}.
\bibitem{px} C.~Peng, X.~Xu, Classification of minimal homogeneous two-spheres in the complex Grassmann manifold $G(2,n)$,
  \journalref{10.1016/j.matpur.2014.04.008}{J. Math. Pures Appl.~(9)}{103}{2015}{374--399}.
\bibitem{pwx} C.~Peng, J.~Wang, X.~Xu, Minimal two-spheres with constant curvature in the complex hyperquadric,
  \journalref{10.1016/j.matpur.2016.02.017}{J. Math. Pures Appl.~(9)}{106}{2016}{453--476}.
\bibitem{fpx} J.~Fei, C.~Peng, X.~Xu, Minimal two-spheres with constant curvature in the quaternionic projective space,
  \journalref{10.1007/s11425-018-9348-y}{Sci. China Math.}{63}{2020}{993--1006}.
\bibitem{xu} X.~Xu, Minimal two-spheres with constant curvature in symmetric spaces (in Chinese),
  \journalref{10.1360/SSM-2024-0036}{Sci. Sin. Math.}{55}{2025}{183--196}.
\bibitem{bm} G.~Ball, J.~Madnick, The Morse index of constant curvature 2-spheres,
  \arxivref{2606.06634}{2026}.
\bibitem{cui} H.~Cui, S.~Huang, The Morse index, nullity and Jacobi fields of constant-curvature minimal 2-spheres in complex projective spaces,
  \arxivref{2609.00922}{2026}.
\bibitem{chy} Q.~Chen, S.~Huang, S.~Yi, Morse index, nullity and Jacobi fields of homogeneous minimal two-spheres in complex hyperquadrics,
  \arxivref{2611.16813}{2026}.
\bibitem{chyhp} Q.~Chen, S.~Huang, S.~Yi, Morse index, nullity and Jacobi fields of homogeneous minimal 2-spheres in quaternionic projective spaces, in~preparation.
\bibitem{es18} N.~Ejiri, T.~Shoda, The Morse index of a triply periodic minimal surface,
  \journalref{10.1016/j.difgeo.2018.01.006}{Differential Geom. Appl.}{58}{2018}{177--201}.
\bibitem{es24} N.~Ejiri, T.~Shoda, The existence of hyperelliptic minimal surfaces with even genus and their geometric invariants,
  \journalref{10.2206/kyushujm.78.225}{Kyushu J. Math.}{78}{2024}{225--257}.
\bibitem{ejiri} N.~Ejiri, The boundary of the space of full harmonic maps of $S^2$ into $S^{2m}(1)$ and extra eigenfunctions,
  \journalref{10.4099/math1924.24.83}{Japan. J. Math.~(N.S.)}{24}{1998}{83--121}.
\bibitem{li-rp} X.~Li, Minimal immersions of $\mathbb{RP}^2$ into $\mathbb{RP}^{2m}$,
  \journalref{10.24546/E0003606}{Kobe J. Math.}{11}{1994}{179--186}.
\bibitem{kar} M.~Karpukhin, Index of minimal spheres and isoperimetric eigenvalue inequalities,
  \journalref{10.1007/s00222-020-00992-5}{Invent. Math.}{223}{2021}{335--377}.
\bibitem{ejiri94} N.~Ejiri, Minimal deformation of a non-full minimal surface in $S^4(1)$,
  \journalurl{https://www.numdam.org/item/CM_1994__90_2_183_0/}{Compositio Math.}{90}{1994}{183--209}.
\bibitem{mr} S.~Montiel, A.~Ros, \href{https://doi.org/10.1007/BFb0083639}{Schr\"odinger operators associated to a holomorphic map},
  in: D.~Ferus, U.~Pinkall, U.~Simon, B.~Wegner (Eds.), Global Differential Geometry and Global Analysis (Berlin, 1990), Lecture Notes in Mathematics, vol.~1481, \mbox{Springer-Verlag, Berlin, 1991, pp.~147--174}.
\bibitem{nay} S.~Nayatani, Morse index and Gauss maps of complete minimal surfaces in Euclidean 3-space,
  \journalref{10.1007/BF02565834}{Comment. Math. Helv.}{68}{1993}{511--537}.
\bibitem{saren} Sarenhu, Indices of some meromorphic functions of degree 3 on tori,
  \journalref{10.3836/tjm/1502179375}{Tokyo J. Math.}{46}{2023}{231--253}.
\bibitem{Choe90} J.~Choe, Index, vision number and stability of complete minimal surfaces,
  \journalref{10.1007/BF00375088}{Arch. Rational Mech. Anal.}{109}{1990}{195--212}.
\bibitem{CM} O.~Chodosh, D.~Maximo, On the topology and index of minimal surfaces,
  \journalref{10.4310/jdg/1478138547}{J. Differential Geom.}{104}{2016}{399--418}.
\bibitem{traizet} M.~Traizet, An embedded minimal surface with no symmetries,
  \journalref{10.4310/jdg/1090351085}{J. Differential Geom.}{60}{2002}{103--153}.
\bibitem{helg} S.~Helgason, \href{https://doi.org/10.1090/gsm/034}{Differential Geometry, Lie Groups, and Symmetric Spaces},
  Graduate Studies in Mathematics, vol.~34, \mbox{American Mathematical Society, Providence,~RI,~2001}.
\bibitem{dpw} J.~Dorfmeister, F.~Pedit, H.~Wu, Weierstrass type representation of harmonic maps into symmetric spaces,
  \journalref{10.4310/CAG.1998.v6.n4.a1}{Comm. Anal. Geom.}{6}{1998}{633--668}.
\bibitem{uhl} K.~Uhlenbeck, Harmonic maps into Lie groups (classical solutions of the chiral model),
  \journalref{10.4310/jdg/1214443286}{J. Differential Geom.}{30}{1989}{1--50}.
\bibitem{ef} H.~Eichenherr, M.~Forger, More about non-linear sigma models on symmetric spaces,
  \journalref{10.1016/0550-3213(80)90525-8}{Nucl. Phys. B}{164}{1980}{528--535}, erratum in \journalref{10.1016/0550-3213(87)90706-1}{Nucl. Phys. B}{282}{1987}{745}.
\bibitem{bp} F.E.~Burstall, F.~Pedit, Dressing orbits of harmonic maps,
  \journalref{10.1215/S0012-7094-95-08015-6}{Duke Math. J.}{80}{1995}{353--382}.
\bibitem{apw} A.~Aleman, R.~Pacheco, J.C.~Wood, Harmonic maps and shift-invariant subspaces,
  \journalref{10.1007/s00605-021-01516-w}{Monatsh. Math.}{194}{2021}{625--656}.
\bibitem{emq} J.-H.~Eschenburg, A.-L.~Mare, P.~Quast, Pluriharmonic maps into outer symmetric spaces and a subdivision of Weyl chambers,
  \journalref{10.1112/blms/bdq070}{Bull. Lond. Math. Soc.}{42}{2010}{1121--1133}.
\bibitem{moore} J.D.~Moore, Second variation of energy for minimal surfaces in Riemannian manifolds,
  \journalref{10.21711/231766362007/rmc3310}{Mat. Contemp.}{33}{2007}{215--243}.
\bibitem{bost} J.-B.~Bost, \href{https://doi.org/10.1007/978-3-662-02838-4_2}{Introduction to compact Riemann surfaces, Jacobians, and Abelian varieties},
  in: M.~Waldschmidt, P.~Moussa, J.-M.~Luck, C.~Itzykson (Eds.), From Number Theory to Physics, \mbox{Springer-Verlag, Berlin, 1992, pp.~64--211}.
\bibitem{demailly} J.~Bertin, J.-P.~Demailly, L.~Illusie, C.~Peters, \href{https://smf.emath.fr/node/41913}{Introduction to Hodge Theory},
  SMF/AMS Texts and Monographs, vol.~8, \mbox{American Mathematical Society, Providence,~RI,~2002}.
\bibitem{ms} D.~McDuff, D.~Salamon, \href{https://doi.org/10.1090/coll/052}{$J$-Holomorphic Curves and Symplectic Topology},
  2nd ed., American Mathematical Society Colloquium Publications, vol.~52, \mbox{American Mathematical Society, Providence,~RI,~2012}.
\bibitem{cw83} S.-S.~Chern, J.G.~Wolfson, Minimal surfaces by moving frames,
  \journalref{10.2307/2374381}{Amer. J. Math.}{105}{1983}{59--83}.
\bibitem{oliver} J.~Oliver, The index of harmonic maps from surfaces to complex projective spaces,
  \journalref{10.1142/S0129167X2050069X}{Int. J. Math.}{31}{2020}{2050069}.
\bibitem{aronszajn} N.~Aronszajn, A unique continuation theorem for solutions of elliptic partial differential equations or inequalities of second order,
  \journalurl{https://sites.math.washington.edu/~blwilson/Nodal/Aronszajn.pdf}{J. Math. Pures Appl.~(9)}{36}{1957}{235--249}.
\bibitem{lich} A.~Lichnerowicz, Applications harmoniques et vari\'et\'es k\"ahleriennes,
  \journalref{10.1007/BF02924136}{Rend. Sem. Mat. Fis. Milano}{39}{1969}{186--195}.
\bibitem{chxflag} Q.~Chen, S.~Huang, X.~Xu, Classification of homogeneous two-spheres in the complex flag manifold,
  \journalref{10.1016/j.difgeo.2026.102462}{Differential Geom. Appl.}{105}{2026}{102462}.
\bibitem{oneill} B.~O'Neill, The fundamental equations of a submersion,
  \journalref{10.1307/mmj/1028999604}{Michigan Math. J.}{13}{1966}{459--469}.
\bibitem{su} J.~Sacks, K.~Uhlenbeck, The existence of minimal immersions of 2-spheres,
  \journalref{10.2307/1971131}{Ann. of Math.~(2)}{113}{1981}{1--24}.
\bibitem{em} N.~Ejiri, M.~Micallef, Comparison between second variation of area and second variation of energy of a minimal~surface,
  \journalref{10.1515/ACV.2008.009}{Adv. Calc. Var.}{1}{2008}{223--239}.
\bibitem{bm-general} G.~Ball, J.~Madnick, The second variation of 2-spheres in the $2n$-sphere,
  \arxivref{2609.17887}{2026}.
\bibitem{maeda} A.~Maeda, The space of full harmonic two-spheres in an even-dimensional sphere,
  \hexagonref{2612.06478v1}{2026}.
\bibitem{besse} A.L.~Besse, \href{https://doi.org/10.1007/978-3-642-61876-5}{Manifolds All of Whose Geodesics Are Closed},
  Ergebnisse der Mathematik und ihrer Grenzgebiete, 2.~Folge, vol.~93, \mbox{Springer-Verlag, Berlin,~1978}.
\bibitem{klein} S.~Klein, \href{https://kups.ub.uni-koeln.de/1627/}{The complex quadric from the standpoint of Riemannian geometry},
  Ph.D. thesis, Universit\"at zu K\"oln,~2005.
\bibitem{liu} M.~Liu, Landau levels and the scalar index of harmonic two-spheres,
  \hexagonref{2612.06639v1}{2026}.
\bibitem{gab-rp} R.~Gabdurakhmanov, Spaces of harmonic maps of the projective plane to the four-dimensional sphere,
  \journalref{10.1007/s00022-020-00550-7}{J. Geom.}{111}{2020}{40}.
\bibitem{barbosa} J.L.M.~Barbosa, On minimal immersions of $S^2$ into $S^{2m}$,
  \journalref{10.1090/S0002-9947-1975-0375166-2}{Trans. Amer. Math. Soc.}{210}{1975}{75--106}.
\bibitem{ejiri86} N.~Ejiri, Equivariant minimal immersions of $S^2$ into $S^{2m}(1)$,
  \journalref{10.1090/S0002-9947-1986-0849470-2}{Trans. Amer. Math. Soc.}{297}{1986}{105--124}.
\bibitem{nay92} S.~Nayatani, \href{https://doi.org/10.1142/9789812812773_0015}{Morse index of complete minimal surfaces},
  in: Th.M.~Rassias (Ed.), The Problem of Plateau, \mbox{World Scientific, Singapore, 1992, pp.~181--189}.
\bibitem{morabito} F.~Morabito, Index and nullity of the Gauss map of the Costa--Hoffman--Meeks surfaces,
  \journalref{10.1512/iumj.2009.58.3476}{Indiana Univ. Math. J.}{58}{2009}{677--708}.
\bibitem{ejiri-kotani} N.~Ejiri, M.~Kotani, Index and flat ends of minimal surfaces,
  \journalref{10.3836/tjm/1270128981}{Tokyo J. Math.}{16}{1993}{37--48}.
\bibitem{feehan} P.M.N.~Feehan, Relative energy gap for harmonic maps of Riemann surfaces into real analytic Riemannian manifolds,
  \journalref{10.1090/proc/14013}{Proc. Amer. Math. Soc.}{146}{2018}{3179--3190}.
\bibitem{kotani} M.~Kotani, Harmonic 2-spheres with $r$ pairs of extra eigenfunctions,
  \journalref{10.1090/S0002-9939-97-03771-4}{Proc. Amer. Math. Soc.}{125}{1997}{2083--2092}.
\bibitem{nayatani-shoda} S.~Nayatani, T.~Shoda, Metrics on a closed surface of genus two which maximize the first eigenvalue of the Laplacian,
  \journalref{10.1016/j.crma.2018.11.008}{C. R. Math. Acad. Sci. Paris}{357}{2019}{84--98}.
\bibitem{huber} A.~Huber, On subharmonic functions and differential geometry in the large,
  \journalref{10.1007/BF02564570}{Comment. Math. Helv.}{32}{1957--1958}{13--72}.
\bibitem{osserman} R.~Osserman, Global properties of minimal surfaces in $E^3$ and $E^n$,
  \journalref{10.2307/1970396}{Ann. of Math.~(2)}{80}{1964}{340--364}.
\bibitem{fc} D.~Fischer-Colbrie, On complete minimal surfaces with finite Morse index in three manifolds,
  \journalref{10.1007/BF01394782}{Invent. Math.}{82}{1985}{121--132}.
\bibitem{gack} F.~Gackstatter, \"Uber die Dimension einer Minimalfl\"ache und zur Ungleichung von St.~Cohn-Vossen,
  \journalref{10.1007/BF00249702}{Arch. Rational Mech. Anal.}{61}{1976}{141--152}.
\bibitem{jm} L.P.~Jorge, W.H.~Meeks~III, The topology of complete minimal surfaces of finite total Gaussian curvature,
  \journalref{10.1016/0040-9383(83)90032-0}{Topology}{22}{1983}{203--221}.
\bibitem{HK97} D.~Hoffman, H.~Karcher, \href{https://doi.org/10.1007/978-3-662-03484-2_2}{Complete embedded minimal surfaces of finite total curvature},
  \mbox{in: R.~Osserman (Ed.), Geometry~V: Minimal Surfaces}, Encyclopaedia of Mathematical Sciences, vol.~90, \mbox{Springer-Verlag, Berlin, 1997, pp.~5--93}.
\bibitem{pr} J.~P\'erez, A.~Ros, Some uniqueness and nonexistence theorems for embedded minimal surfaces,
  \journalref{10.1007/BF01444900}{Math. Ann.}{295}{1993}{513--525}.
\end{thebibliography}
\end{document}